\documentclass{amsart}
\usepackage{tikz}
\usepackage{graphicx} % Required for inserting images
\usepackage{amsmath}
\usepackage{amsthm}
\usepackage{amssymb}
\usepackage{color}
\usepackage{ifthen}
\usepackage{amscd}
\usepackage{amsfonts}
\usepackage{orcidlink}
\usepackage{tikz}
\usepackage{tikz-cd}
\usepackage{enumitem}
\usepackage{etoolbox}  
\usetikzlibrary{arrows.meta}
\usetikzlibrary{arrows.meta, calc}
\usepackage{bm}
\usetikzlibrary{shapes.misc}
\usetikzlibrary{calc}

\usepackage{array} 
\usepackage{longtable}
\newcounter{rownum}
\title[Affine arithmetic root systems]{On affine arithmetic root systems}
\author{Istvan Heckenberger}
\address{
Philipps-Universität Marburg, Fachbereich 12 - Mathematik und Informatik,
Hans-Meerwein-Str. 6,
D-35032 Marburg / Germany}
\email{heckenberger@mathematik.uni-marburg.de}

\author{Fengchang Li}
\address{School of Mathematical Sciences, University of Science and Technology of China, Jinzhai Road 96, Hefei, 230026, Anhui Province, China.}
\email{fengchangli@ustc.edu.cn}

\newtheorem{propo}{Proposition}[section]
\newtheorem{corol}[propo]{Corollary}
\newtheorem{theor}[propo]{Theorem}
\newtheorem{lemma}[propo]{Lemma}
\newtheorem{defin}[propo]{Definition}

\newtheorem{remar}[propo]{Remark}

\newcommand{\Aut}{\mathrm{Aut}}
\newcommand{\cA}{\mathcal{A}}
\newcommand{\cG}{\mathcal{G}}
\newcommand{\cM}{\mathcal{M}}
\newcommand{\cX}{\mathcal{X}}
\newcommand{\cW}{\mathcal{W}}
\newcommand{\cZ}{\mathcal{Z}}

\newcommand{\fie}{\Bbbk}
\newcommand{\Hom}{\mathrm{Hom}}
\newcommand{\id}{\mathrm{id}}
\newcommand{\inv}[1]{#1^{-1}}
\newcommand{\md}{\mathcal{D}}

\newcommand{\Nat}{\mathbb{N}}
\newcommand{\ord}[1]{|#1|}

\newcommand{\R}{\mathbb{R}}
\newcommand{\re}{\mathrm{re}}
\newcommand{\tcA}{\widetilde{\mathcal{A}}}
\newcommand{\Z}{\mathbb{Z}}

\newcommand{\tq}{\tilde{q}}
\newcommand{\invv}[1]{#1^{-2}}

\numberwithin{equation}{propo}

\newcommand{\twobar}[3]{
    \begin{tikzpicture}[scale=0.6]
    
        \coordinate (left)  at (-1, 0);
        \coordinate (right) at (1, 0);

        \draw (left) -- node[midway, above] {$#2$} (right);

        \node[circle, draw, fill=white, inner sep=2pt, 
              label={[label distance=1pt]above:{$#1$}}] at (left)  {};
        \node[circle, draw, fill=white, inner sep=2pt, 
              label={[label distance=1pt]above:{$#3$}}] at (right) {};
    \end{tikzpicture}
}

\newcommand{\threebar}[5]{
    \begin{tikzpicture}[scale=0.6]
        \coordinate (A) at (-1, 0);
        \coordinate (B) at (1, 0);
        \coordinate (C) at (3, 0);

        \draw (A) -- node[midway, above] {$#2$} (B)
              -- node[midway, above] {$#4$} (C);

        \node[circle, draw, fill=white, inner sep=2pt,
              label={[label distance=1pt]above:{$#1$}}] at (A) {};
        \node[circle, draw, fill=white, inner sep=2pt,
              label={[label distance=1pt]above:{$#3$}}] at (B) {};
        \node[circle, draw, fill=white, inner sep=2pt,
              label={[label distance=1pt]above:{$#5$}}] at (C) {};
    \end{tikzpicture}
}

\newcommand{\fourbar}[7]{
    \begin{tikzpicture}[scale=0.6]
        \coordinate (A) at (-1, 0);
        \coordinate (B) at (1, 0);
        \coordinate (C) at (3, 0);
        \coordinate (D) at (5, 0);

        \draw (A) -- node[midway, above] {$#2$} (B)
              -- node[midway, above] {$#4$} (C)
              -- node[midway, above] {$#6$} (D);

        \node[circle, draw, fill=white, inner sep=2pt,
              label={[label distance=1pt]above:{$#1$}}] at (A) {};
        \node[circle, draw, fill=white, inner sep=2pt,
              label={[label distance=1pt]above:{$#3$}}] at (B) {};
        \node[circle, draw, fill=white, inner sep=2pt,
              label={[label distance=1pt]above:{$#5$}}] at (C) {};
        \node[circle, draw, fill=white, inner sep=2pt,
              label={[label distance=1pt]above:{$#7$}}] at (D) {};
    \end{tikzpicture}
}

\newcommand{\mytriangle}[6]{
    \begin{tikzpicture}[scale=0.6]
        \coordinate (left)   at (-1.732, 0);   
        \coordinate (top)    at (0, 1);      
        \coordinate (bottom) at (0, -1);       
        \draw (left) -- node[midway, above left] {$#2$} (top);
        \draw (bottom) -- node[midway, below left] {$#6$} (left);

        \ifstrequal{#4}{1}{
        }{
            \draw (top) -- node[midway, right] {$#4$} (bottom);
        }

        \node[circle, draw, fill=white, inner sep=2pt, 
              label=left:{$#1$}] at (left)   {};
        \node[circle, draw, fill=white, inner sep=2pt, 
              label=right:{$#3$}] at (top)    {};
        \node[circle, draw, fill=white, inner sep=2pt, 
              label=right:{$#5$}] at (bottom) {};
    \end{tikzpicture}
}

\newcommand{\mysquare}[8]{
    \begin{tikzpicture}[scale=0.6]
        
        \coordinate (tl) at (-1, 1);   
        \coordinate (bl) at (-1, -1);  
        \coordinate (br) at (1, -1);   
        \coordinate (tr) at (1, 1);    
        \if\detokenize{#5}\detokenize{1}\else
            \draw (tl) -- node[midway, left] {$#5$} (bl);
        \fi
        \if\detokenize{#6}\detokenize{1}\else
            \draw (bl) -- node[midway, below] {$#6$} (br);
        \fi
        \if\detokenize{#7}\detokenize{1}\else
            \draw (br) -- node[midway, right] {$#7$} (tr);
        \fi
        \if\detokenize{#8}\detokenize{1}\else
            \draw (tr) -- node[midway, above] {$#8$} (tl);
        \fi

        \node[circle, draw, fill=white, inner sep=2pt,
              label=above left:{$#1$}] at (tl) {};
        \node[circle, draw, fill=white, inner sep=2pt,
              label=below left:{$#2$}] at (bl) {};
        \node[circle, draw, fill=white, inner sep=2pt,
              label=below right:{$#4$}] at (br) {};  
        \node[circle, draw, fill=white, inner sep=2pt,
              label=above right:{$#3$}] at (tr) {};  
    \end{tikzpicture}
}

\newcommand{\mytrianglethick}[6]{
    \begin{tikzpicture}[scale=0.6, very thick]
        \coordinate (left)   at (-1.732, 0);   
        \coordinate (top)    at (0, 1);        
        \coordinate (bottom) at (0, -1);

        \draw (left) -- node[midway, above left] {$#2$} (top);
        \draw (bottom) -- node[midway, below left] {$#6$} (left);

        \ifstrequal{#4}{1}{
        }{
            \draw (top) -- node[midway, right] {$#4$} (bottom);
        }

        \node[circle, draw, fill=white, inner sep=2pt, 
              label=left:{$#1$}] at (left)   {};
        \node[circle, draw, fill=white, inner sep=2pt, 
              label=right:{$#3$}] at (top)    {};
        \node[circle, draw, fill=white, inner sep=2pt, 
              label=right:{$#5$}] at (bottom) {};
    \end{tikzpicture}%
}

\newcommand{\myTwoTriangles}[9]{
    \begin{tikzpicture}[scale=0.6]
        \coordinate (v1) at (-1.732, 0);
        \coordinate (v2) at (0, 1);
        \coordinate (v3) at (0, -1);
        \coordinate (v4) at (1.732, 0);

        \if\detokenize{#5}\detokenize{1}\else
            \draw (v1) -- node[midway, above left] {$#5$} (v2);
        \fi
        \if\detokenize{#6}\detokenize{1}\else
            \draw (v1) -- node[midway, below left] {$#6$} (v3);
        \fi
        \if\detokenize{#7}\detokenize{1}\else
            \draw (v2) -- node[midway, right] {$#7$} (v3);  
        \fi
        \if\detokenize{#8}\detokenize{1}\else
            \draw (v2) -- node[midway, above right] {$#8$} (v4);
        \fi
        \if\detokenize{#9}\detokenize{1}\else
            \draw (v3) -- node[midway, below right] {$#9$} (v4);
        \fi

        \node[circle, draw, fill=white, inner sep=2pt, label=left:{$#1$}] at (v1) {};
        \node[circle, draw, fill=white, inner sep=2pt, label=above:{$#2$}] at (v2) {};
        \node[circle, draw, fill=white, inner sep=2pt, label=below:{$#3$}] at (v3) {};
        \node[circle, draw, fill=white, inner sep=2pt, label=right:{$#4$}] at (v4) {};
    \end{tikzpicture}
}

\newcommand{\myfourgraph}[9]{
    \begin{tikzpicture}[scale=1.2,every node/.style={font=\small}]
        \coordinate (v1) at (-1.732, 0);
        \coordinate (v2) at (-0.577, 0);
        \coordinate (v3) at (0, 1);
        \coordinate (v4) at (0, -1);

        \if\detokenize{#4}\detokenize{1}\else
            \draw (v1) -- node[midway, above,xshift=5pt] {$#4$} (v2);
        \fi
        \if\detokenize{#5}\detokenize{1}\else
            \draw (v1) -- node[midway, above left] {$#5$} (v3);
        \fi
        \if\detokenize{#6}\detokenize{1}\else
            \draw (v1) -- node[midway, below left] {$#6$} (v4);
        \fi
        \if\detokenize{#7}\detokenize{1}\else
            \draw (v2) -- node[midway, above left,yshift=-5pt] {$#7$} (v3);
        \fi
        \if\detokenize{#8}\detokenize{1}\else
            \draw (v2) -- node[midway, below left,yshift=5pt] {$#8$} (v4);
        \fi
        \if\detokenize{#9}\detokenize{1}\else
            \draw (v3) -- node[midway, right] {$#9$} (v4);
        \fi

        \node[circle, draw, fill=white, inner sep=2pt, label=left:{$-1$}] at (v1) {};
        \node[circle, draw, fill=white, inner sep=2pt, label=right:{$#1$}] at (v2) {};
        \node[circle, draw, fill=white, inner sep=2pt, label=above:{$#2$}] at (v3) {};
        \node[circle, draw, fill=white, inner sep=2pt, label=below:{$#3$}] at (v4) {};
    \end{tikzpicture}
}

\newcommand{\myDfour}[8]{
    \begin{tikzpicture}[scale=0.6]
        
        \coordinate (v1) at (-3.464, 0);
        \coordinate (v2) at (-1.732, 0);
        \coordinate (v3) at (0, 1);
        \coordinate (v4) at (0, -1);

        \if\detokenize{#5}\detokenize{1}\else
            \draw (v1) -- node[midway, above] {$#5$} (v2);
        \fi
        \if\detokenize{#6}\detokenize{1}\else
            \draw (v2) -- node[midway, above left,xshift=9pt] {$#6$} (v3);
        \fi
        \if\detokenize{#7}\detokenize{1}\else
            \draw (v2) -- node[midway, below left] {$#7$} (v4);
        \fi
        \if\detokenize{#8}\detokenize{1}\else
            \draw (v3) -- node[midway, right] {$#8$} (v4);
        \fi

        \node[circle, draw, fill=white, inner sep=2pt, label=above:{$#1$}] at (v1) {};
        \node[circle, draw, fill=white, inner sep=2pt, label=above:{$#2$}] at (v2) {};
        \node[circle, draw, fill=white, inner sep=2pt, label=right:{$#3$}] at (v3) {};
        \node[circle, draw, fill=white, inner sep=2pt, label=right:{$#4$}] at (v4) {};
    \end{tikzpicture}
}

\newcommand{\paththree}[5]{
\begin{tikzpicture}
  \coordinate (v1) at (0,0);
  \coordinate (v2) at (1.25,0);
  \coordinate (v3) at (2.5,0);
  \draw (v1) circle (3pt);
  \draw (v2) circle (3pt);
  \draw (v3) circle (3pt);
  \node at ($(v1)+(0,9pt)$) {$#1$};
  \node at ($(v2)+(0,9pt)$) {$#2$};
  \node at ($(v3)+(0,9pt)$) {$#3$};
  \draw ($(v1)+(3pt,0)$) -- ($(v2)+(-3pt,0)$) node[midway,above] {$#4$};
  \draw ($(v2)+(3pt,0)$) -- ($(v3)+(-3pt,0)$) node[midway,above] {$#5$};
\end{tikzpicture}
}

\newcommand{\mycapsule}[1]{
    \begin{tikzpicture}[baseline=(capsule.center)]
        \node[
            draw,
            rectangle,
            rounded corners=0.4cm,   
            inner sep=4pt,           
            minimum height=0.7cm    
        ] (capsule) {#1};
    \end{tikzpicture}
}

\newcommand{\myring}[1]{
    \begin{tikzpicture}[baseline=(capsule.center)]
        
        \node[
            draw,
            rectangle,
            rounded corners=0.4cm,
            inner sep=4pt,
            minimum height=0.7cm
        ] (capsule) {#1};

        \node[circle, draw, fill=white, inner sep=1.5pt,
              label=above:{$-1$}] (dot) at ($(capsule.north)+(0,0.9)$) {};

        \coordinate (midL) at ($(capsule.west)+(-0.5,0)$);
        \coordinate (midR) at ($(capsule.east)+(0.5,0)$);

        \draw (dot.west) -- (midL) 
              node[pos=0.5, left, xshift=-0.6cm, fill=white, inner sep=1pt] {$q$};
        \draw (midL) -- (capsule.west);

        \draw (dot.east) -- (midR) 
              node[pos=0.5, right, xshift=0.6cm, fill=white, inner sep=1pt] {$q^{-1}$};
        \draw (midR) -- (capsule.east);
    \end{tikzpicture}
}

\newcommand{\myBcapsule}[3]{
    \begin{tikzpicture}[baseline=(capsule.center)]
        
        \node[
            draw,
            rectangle,
            rounded corners=0.4cm,
            inner sep=4pt,
            minimum height=0.7cm
        ] (capsule) {#1};

        \node[circle, draw, fill=white, inner sep=1.5pt,
              label=right:{$#3$}] (dot) at ($(capsule.east)+(1.2,0)$) {};

        \draw (capsule.east) -- node[above] {$#2$} (dot);
    \end{tikzpicture}
}

\newcommand{\myaffcapsule}[5]{
    \begin{tikzpicture}[baseline=(capsule.center)]
        
        \node[
            draw,
            rectangle,
            rounded corners=0.4cm,
            inner sep=4pt,
            minimum height=0.7cm
        ] (capsule) {#3};

        \node[circle, draw, fill=white, inner sep=1.5pt,
              label=above:{$#1$}] (dotL) at ($(capsule.west)+(-1.2,0)$) {};

        \node[circle, draw, fill=white, inner sep=1.5pt,
              label=right:{$#5$}] (dotR) at ($(capsule.east)+(1.2,0)$) {};

        \draw (dotL) -- node[above] {$#2$} (capsule.west);

        \draw (capsule.east) -- node[above] {$#4$} (dotR);
    \end{tikzpicture}
}

\newcommand{\capsuletriangle}[6]{
  \begin{tikzpicture}[scale=0.6]
    
    \node[draw, rectangle, rounded corners=0.35cm, inner sep=4pt, minimum height=0.7cm] (cap) at (0,0) {#1};

    \coordinate (left) at (cap.east);
    \coordinate (top)   at ($(left)+(1.732,1)$);
    \coordinate (bottom) at ($(left)+(1.732,-1)$);

    \draw (left) -- node[midway, above left] {$#2$} (top);
    \draw (bottom) -- node[midway, below left] {$#6$} (left);
    \draw (top) -- node[midway, right] {$#4$} (bottom);

    \fill[black] (left) circle (0.5pt);

    \node[circle, draw, fill=white, inner sep=2pt, label=right:{$#3$}] at (top) {};
    \node[circle, draw, fill=white, inner sep=2pt, label=right:{$#5$}] at (bottom) {};
  \end{tikzpicture}
}

\newcommand{\generalaffine}[8]{
  \begin{tikzpicture}[scale=0.6]
    
    \node[draw, rectangle, rounded corners=0.35cm, inner sep=4pt, minimum height=0.7cm] (cap) at (0,0) {#3};

    \coordinate (leftpoint) at ($(cap.west)+(-2,0)$);
    \draw (leftpoint) -- node[midway, above] {$#2$} (cap.west);   
    \node[circle, draw, fill=white, inner sep=2pt, label=above:{$#1$}] at (leftpoint) {};

    \coordinate (right) at (cap.east);
    \coordinate (top)   at ($(right)+(1.732,1)$);
    \coordinate (bottom) at ($(right)+(1.732,-1)$);

    \draw (right) -- node[midway, above left] {$#4$} (top);
    \draw (bottom) -- node[midway, below left] {$#8$} (right);
    \draw (top) -- node[midway, right] {$#6$} (bottom);

    \fill[black] (right) circle (0.5pt);

    \node[circle, draw, fill=white, inner sep=2pt, label=right:{$#5$}] at (top) {};
    \node[circle, draw, fill=white, inner sep=2pt, label=right:{$#7$}] at (bottom) {};
  \end{tikzpicture}
}

\begin{document}

\begin{abstract}
    We introduce a novel definition of an affine semi-Cartan graph and an affine arithmetic root system. A practical criterion of affineness is given in terms of symmetric bilinear forms, which generalizes Kac's original characterization to the present groupoid context. 
    We classify semi-generic Dynkin diagrams of braided vector spaces of diagonal type admitting all reflections over arbitrary fields. We conclude that the small Cartan graph of any Dynkin diagram admitting all reflections has finitely many points. Moreover, a quantum analog of a theorem of Hoyt holds: Any semi-generic Dynkin diagram admitting all reflections is of Cartan type or has a finite or an affine arithmetic root system.
\end{abstract}

\maketitle

\section{Introduction}
In the last 30 years, Nichols algebras attracted much interest from many branches of mathematics.
In Hopf algebra theory, Nichols algebras play an essential role in the classification of finite-dimensional pointed Hopf algebras; see \cite{AS10}.
There have also been applications of Nichols algebras in algebraic geometry in the work of Kapranov and Schechtman \cite{KS20}, and in 
quantum field theory in the paper of Lentner \cite{Len21}. Additionally, in number theory, Ellenberg, Tran 
and Westerland \cite{ETW23} used Nichols algebras to prove an upper bound in the weak Malle 
conjecture on the distribution of finite extensions of $\mathbb{F}_q(t)$ with specified Galois groups. Nichols algebras also unified many classical algebraic objects, e.g. the positive parts of Lusztig's (small) quantum groups, Yamane's quantum supergroups and all of their multiparameter versions; see e.g. \cite{Lus93}, \cite{Yam94}, \cite{Yam99}.

In the theory of Nichols algebras, many algebraic structures are governed by root system theory. To a braided vector space of diagonal type one can attach a Dynkin diagram and a set of real roots using iterated reflections, see \cite{Hec06}. In many interesting cases these real roots form an arithmetic root system. The construction can be generalized to direct sums of simple Yetter-Drinfeld modules, see \cite{hs-book}, and enjoy regularly new types of applications such as
\cite{AndCarGar15}, \cite{pre:AndHecVen24}, and  \cite{pre:AAHLRV26}.
Over characteristic 0 fields, finite arithmetic root systems were classified in \cite{Hec09}. The corresponding Nichols algebras of diagonal type were studied by Angiono systematically; see \cite{Ang13}, \cite{Ang15}.
Recently, arithmetic root systems appeared in new frameworks. On the one hand,
Angiono et. al. use in \cite{pre:ACEOPS} Cartan graphs (the combinatorial structure defining the root system) to study Lie algebras in symmetric monoidal categories.
Another recent application of arithmetic root systems appears in number theory, see \cite{SW25}. In this work, Sawin and Whitehead obtain a complete classification of multiple Dirichlet series which can be used to compute moments of $L$-functions via established analytic techniques.

In the classical theory of Kac-Moody algebras \cite{Kac90}, three types of root systems appear: finite, affine and indefinite.
The notions have been generalized to Lie superalgebras, and Serganova's odd reflections \cite{Serganova96} became a crucial additional tool.

In view of this development, it is natural to ask for infinite (in particular, affine) arithmetic root systems. The question has also been asked by Sawin and Whitehead in the part of further questions in  \cite{SW25}. There is a definition of affineness by Cuntz, M\"uhlherr and Weigel; see \cite{CMW19}. They define a Tits arrangement to be affine if it is contained in a half space. The corresponding classification of rank 2 arithmetic root systems appeared in \cite{Cun18}.

In Section~2 of our paper we introduce and study affine semi-Cartan graphs in terms of group(oid) actions. We characterize affineness in terms of bilinear forms in Theorem~\ref{th:affine_char}.
We define affine arithmetic root systems in terms of the Cartan graph of a bicharacter, see Definition~\ref{def:affinearithmetic}. In Propositions~\ref{propo:rank2admitall} and \ref{propo:rank3classification} and Theorems~\ref{theor:rank4}, \ref{theor:rank5} and \ref{th:main6} we determine all semi-generic bicharacters admitting all reflections.
The corresponding Dynkin diagrams are listed in Tables~\ref{tab:rank2},
\ref{tab:rank3}, \ref{tab:rank4},
\ref{tab:rank5}, and \ref{tab:rankn}.
With Corollary~\ref{corol:finiteWeylclass} we conclude that Dynkin diagrams admitting all reflections have finitely many points. Moreover, by Theorem~\ref{th:semi-generic} they are of Cartan type or have a finite or an affine arithmetic root system. This is a quantum analog of the main result in \cite{Hoy10} on regular Kac-Moody superalgebras.
Remarkably, the Weyl groupoids of the Dynkin diagrams in our classification contain those of the contragredient Lie superalgebras of finite growth, see \cite{vdL89}, but also some others.

In the last section we compare our notion of an affine arithmetic root system with the definition and the rank two classification \cite{Cun18} of Cuntz.

Throughout we write $|g|$ for the order of an element $g$ of some group.

\section{Definition of affine semi-Cartan graphs}

Let $\cG=\cG(I,\cX,r,A)$ be a semi-Cartan graph in the sense of \cite[Def.\,9.1.1]{hs-book} and let $\cW(\cG)$ be its Weyl groupoid. In geometric terms, the family $\cZ^I=(\Z^I)_{X\in \cX}$ 
carries canonically the structure of a local system of free abelian groups on $\cW(\cG)$. In this spirit, a family $(\delta^X)_{X\in \cX}$ of $\cZ^I$ is called a section.

We say that a tuple $\alpha \in \Z ^I$  is non-negative if $\alpha \in \Nat_0^I$; positive, if $\alpha \in \Nat_0^I\setminus \{0\}$; and strictly positive, if $\alpha \in \Nat ^I$. We say that a section $\alpha=(\alpha^X)_{X\in \cX}$ of $\cZ^I$ is non-negative, positive, and strictly positive, respectively, if $\alpha^X$ has this property for each $X\in \cX$.

\begin{defin}
Let $\delta=(\delta^X)_{X\in \cX}$ be a section of $\cZ^I$.
We say that $\delta$ is
\begin{enumerate}
%  \item real if $\delta^X$ is a standard basis vector of $\Z^I$ (a simple root) for some $X\in \cX$; 
  \item primitive if $\gcd(\delta^X)=1$ for all $X\in \cX$;
  \item a flat section if
  $w(\delta^X) =\delta^Y$ for all morphisms $w\in \Hom(X,Y)$ of $\cW(\cG)$;
  \item clustering if $\delta$ is flat and
    the set $\{\alpha +\Z \delta^X:
    \alpha \in \Delta^{X\,\mathrm{re}}\}\subseteq \Z^I/\Z\delta ^X$ is finite for all $X\in \cX$.
\end{enumerate}
For any flat section $\delta$ of $\cZ^I$ we write $\cZ^I/\Z \delta$ for the local system
$(\Z^I/\Z \delta^X)_{X\in \cX}$ on $\cW(\cG)$.
\end{defin}

Recall from \cite[Def.\,9.1.14]{hs-book} that $\cG$ is finite if and only if the set $\Delta^{X\re}$ of real roots at $X$ is finite for all $X\in \cX$.
Obviously, if $\cG$ is finite then each flat section of $\cZ^I$ is clustering. Similarly, if $\cG$ is finite, connected, and simply connected, then the flat sections correspond to the elements of $\Z^I$.

\begin{defin}\label{def:affine}
An indecomposable connected semi-Cartan graph $\cG(I,\cX,r,A)$ is called \textbf{affine} if it is infinite and
there is a clustering section of $\cZ ^I$.
\end{defin}

\begin{remar}\label{remark:deltanotreal}
(a)
If $\cG$ is connected and has a non-zero flat section $\delta$ of $\cZ^I$, then $g=\gcd(\delta^X)\in \Nat $ is independent of $X$, and $g^{-1}\delta=(g^{-1}\delta^X)_{X\in \cX}$ is primitive.

(b) Assume that $\cG$ is an affine semi-Cartan graph with a clustering section $\delta$. Assume moreover that all real roots are either positive or negative. Then
$$\forall X\in \cX:\quad \delta^X\notin \Delta^{X\  \mathrm{re}}.$$
Indeed, otherwise there exist $Y\in \cX$ and $i\in I$ such that $\delta_Y=\alpha_i$. Since $\delta$ is clustering,
there exists $N\in \mathbb{N}$ such that each positive real root $\beta \in \Delta^{Y\,\mathrm{re}}$
is of the form $\beta=\sum_{j=1}^nk_j\alpha_j$ with $k_j\le N$
for all $j\ne i$. Since $s_i^Y(\beta)$ is positive for $\beta \ne \alpha_i$, the coefficient $k_i$ is also bounded from above, which contradicts to the infiniteness of $\Delta^{Y\,\mathrm{re}}$.  
\end{remar}

%{\color{blue}{

%\begin{propo}
%  Assume that $\cG$ is a connected and infinite with a flat section $\delta$. Moreover, assume that $\cG$ is from a Nichols algebra of a semisimple Yetter-Drinfeld module. Then $\forall X\in \cX,$   $\delta^X\notin \Delta^{X \ \mathrm{re}}.$ 
%\end{propo}
%\begin{proof}
 % By Theorem 14.2.12, \cite{hs-book} 
%\end{proof}

%}}

% \begin{lemma}
% Semi-Cartan graphs $\cG$ with a positive $\cW(\cG)$-invariant family $(\delta^X)_{X\in \cX}$ in $\Z ^I$ are not finite. In particular, affine semi-Cartan graphs are not finite.
% \end{lemma}

% \begin{proof}
% \end{proof}

\begin{lemma} \label{lem:collinear}
Let $S$ be an infinite subset of an infinite abelian group $G$, and let $g,h\in G$ be such that
$\{s+\Z g:s\in S\}\subseteq G/\Z g$ and
$\{s+\Z h:s\in S\}\subseteq G/\Z h$ are finite sets. Then there exist non-zero $m,n\in \Z $ such that $mg=nh$.
\end{lemma}

\begin{proof}
  Let $t\in S$ be such that $|t+\Z g|=\infty$. Such $t$ exists since $S$ is infinite and $\{s+\Z g:s\in S\}$ is finite. In particular, $g$ has infinite order. By the finiteness of $\{s+\Z h:s\in S\cap (t+\Z g)\}$ there exist distinct $a,b\in \Z $ such that $(t+ag)-(t+bg)\in \Z h$. This implies the claim.
\end{proof}

\begin{propo}
  Assume that $\cG$ is infinite and connected. Then for any two primitive clustering sections $\delta,\xi$ of $\cZ ^I$ there is a sign $\epsilon \in \{1,-1\}$ such that
  $\xi^X=\epsilon \delta^X$
  for all $X\in\cX$. 
\end{propo}

\begin{proof}
    Since $\cG$ is infinite, there exists $X\in \cX$ such that
    $\Delta^{X\,\mathrm{re}}$ is infinite. By Lemma~\ref{lem:collinear}, there exist $m,n\in \Z $ such that $m\delta^X=n\xi^X$. Since $\cG$ is connected and $\delta^X$, $\xi^X$ are primitive, it follows that $\xi^X=\epsilon \delta^X$ for some $\epsilon \in \{1,-1\}$. Now the claim follows since $\delta$ and $\xi$ are flat.
\end{proof}

Recall that if $\cG$ is connected then the monodromy group $\cM(\cG)$ of $\cW(\cG)$ is the group $\mathrm{Aut}_{\cW(\cG)}(X)$ of automorphisms of $\Z^I$ of an object $X\in \cX$. It is independent of $X$ up to conjugation.

\begin{propo} \label{pro:clustcrit}
    Assume that $\cG$ is connected. Let $\delta$ be a flat section of $\cZ^I$. Then  there is a natural representation of $\cM(\cG)$ on $\Z^I/\Z \delta$.
    \begin{enumerate}
        \item If $\delta $ is clustering, then the image of $\cM(\cG)$ is a finite group.
        \item If $\cX$ is finite and the image of $\cM(\cG)$ is a finite group, then $\delta$ is clustering.
    \end{enumerate}
\end{propo}

\begin{proof}
  Assume first that $\delta $ is clustering. Let $X\in \cX$. Then the cosets of simple roots in $\Z^I/\Z\delta^X$ have finite orbits under the action of $\Aut_{\cW(\cG)}(X)$. Hence each coset has a finite orbit and the image of $\Aut_{\cW(\cG)}(X)$ is finite.

  Assume now that $\cX$ is finite and the image of $\cM(\cG)$ is finite. Let $X\in \cX$. Then
  $\{\alpha +\Z\delta^X:\alpha \in \Delta^{X\re}\}$ is the union of finitely many $\Aut_{\cW(\cG)}(X)$-orbits and hence it is finite. Hence $\delta$ is clustering.
\end{proof}

\begin{remar}
  The finiteness assumption on $\cX$ in the second part of Proposition~\ref{pro:clustcrit} can not be omitted. 
 Indeed, if $\cG$ is connected and simply connected, then $\cM(\cG)$ is trivial. However, $\delta=0$ is clustering if and only if $\cW(\cG)$ is finite. 
\end{remar}

In the following two theorems we use integral bilinear forms to characterize finiteness and affineness of semi-Cartan graphs. The criterion is an adaptation of a characterization of finite subgroups of $\mathrm{GL}(n,\Z)$ in terms of positive definite bilinear forms, see \cite[Ch.\,IX,\,\S 13]{zbMATH03401090}. We say that a bilinear form $B$ on $\Z^I\otimes_\Z \mathbb{R}$ is integral if $B(u,v)\in \Z$ for all $u,v\in \Z^I$. Similarly, a section of bilinear forms is integral if and only if it is integral at each point.

\begin{theor} \label{th:finiteCG_char}
    Let $\cG=\cG(I,\cX,r,A)$ be a connected semi-Cartan graph such that $\cX$ is finite. Then $\cG$ is finite if and only if there is an integral flat positive definite bilinear form on $\cZ^I\otimes _\Z \mathbb{R}$.
\end{theor}

\begin{proof}
  By assumption, $\cX$ is finite and $\cG$ is connected. Hence $\cG$ is finite if and only if its monodromy group $\cM(\cG)$ is finite. Note that a bilinear form $(B^X)_{X\in \cX}$ on $\cZ^I$ is flat if and only if $B^X$ is invariant under $\Aut_{\cW(\cG)}(X)$ for some (equivalently, all) $X\in \cX$. Hence the theorem follows from the characterization of finite subgroups of $\mathrm{GL}(\Z^I)$ in \cite[Ch.\,IX,\,\S 13]{zbMATH03401090} applied to $\cM(\cG)$.
\end{proof}

\begin{theor} \label{th:affine_char}
    Let $\cG=\cG(I,\cX,r,A)$ be an infinite indecomposable connected semi-Cartan graph such that $\cX$ is finite. Then $\cG$ is affine if and only if there is an integral flat positive semidefinite bilinear form on $\cZ^I\otimes _\Z \mathbb{R}$ with one-dimensional radical $\delta\otimes \mathbb{R}$, $\delta \in \cZ^I\setminus \{0\}$.
\end{theor}

The proof of the theorem is analogous to the proof of Theorem~\ref{th:finiteCG_char}. For convenience, we formulate the proof in detail.

\begin{proof}
  Assume first that $\cG$ is affine. Let $\delta$ be a primitive flat clustering section of $\cZ^I$. Let $X\in \cX$ and let $B$ be an integral positive semidefinite symmetric bilinear form on $\Z^I\otimes _\Z \mathbb{R}$ with radical $\delta^X\otimes  \mathbb{R}$. Then for each $w\in \Aut_{\cW(\cG)}(X)$, the bilinear form $w^*B$ with
  \[ w^*B(u,v)=B(w^{-1}u,w^{-1}v)\quad \text{for all $u,v\in \Z^I$}
  \]
  is integral, symmetric and positive semidefinite on $\Z^I\otimes_\Z\mathbb{R}$ with radical $\delta^X\otimes \mathbb{R}$. By Proposition~\ref{pro:clustcrit} and the affineness of $\cG$, the kernel $A_0$ of the factor representation $\Z^I/\Z\delta^X$ of $A=\Aut_{\cW(\cG)}(X)$ is a finite index normal subgroup of $A$. Hence the finite sum of the $w^*B$ over all representatives $w$ of the $A_0$-cosets $uA_0$, $u\in A$, is a well-defined integral $A$-invariant positive semidefinite symmetric bilinear form on $\Z^I\otimes _\Z \mathbb{R}$ with radical $\delta^X\otimes \mathbb{R}$. The translates of this form give rise to the claimed flat bilinear form on $\cZ^I\otimes _\Z \mathbb{R}$.

  Assume now that there is a flat positive semidefinite symmetric bilinear form $(B^X)_{X\in \cX}$ on $\cZ^I\otimes_\Z\mathbb{R}$ with one-dimensional radical $\delta \otimes \mathbb{R}$, where $\delta \in \cZ^I$ is primitive. Let $X\in \cX$ and $v\in \Z^I$. Then $B^X(w(v),w(v))=B^X(v,v)$ for all $w\in \Aut_{\cW(\cG)}(X)$. Since $B^X$ is positive definite on $\Z^I/\Z\delta^X$, the orbit of $v+\Z\delta^X$ under the action of $\Aut_{\cW(\cG)}(X)$ is finite. Since $\cX$ is finite, $\delta$ is clustering by Proposition~\ref{pro:clustcrit}. Since $\cG$ is infinite, it follows that $\cG$ is affine.
\end{proof}

Next we add a useful tool to check whether a section of symmetric bilinear forms on $\Z^I$ is flat.

\begin{lemma} \label{lem:flatB}
  A section $(B^X)_{X\in \cX}$ of symmetric bilinear forms $B^X$ on $\Z^I$ is flat if and only if
  \begin{align*}
  B^{r_i(X)}(\alpha_i,\alpha_i)&=B^X(\alpha_i,\alpha_i),\\
  B^{r_i(X)}(\alpha_i,\alpha_j)&=
  B^X(\alpha_i,\alpha_i) a^X_{ij}
  -B^X(\alpha_i,\alpha_j),
  \\
  B^{r_i(X)}(\alpha_j,\alpha_k)&=
  B^X(\alpha_j,\alpha_k)
  -B^X(\alpha_i,\alpha_k)a^X_{ij} -B^X(\alpha_i,\alpha_j)a^X_{ik}
  +B^X(\alpha_i,\alpha_i) a^X_{ij}a^X_{ik}
  \end{align*} 
  for all $X\in \cX$ and $i,j,k\in I$ with $j,k\ne i$.
\end{lemma}

\begin{proof}
    The claim follows from the fact that the morphisms of $\cW(\cG)$ are generated by the simple reflections $s_i^X\in \Hom(X,r_i(X))$ and that $a_{ij}^X=a_{ij}^{r_i(X)}$ for all $i,j\in I$.
\end{proof}

\begin{remar} \label{rem:BX}
  For all $X\in \cX$ let $(b^X_{kl})_{k,l\in I}$, $b^X_{kl}=B^X(\alpha_k,\alpha_l)$, be the symmetric matrix corresponding to the bilinear form $B^X$ with respect to the standard basis of $\Z^I$. For all $X\in \cX$ and $j\in I$ we write $b^X_{j*}$ and $a^X_{j*}$ for the $j$-th row of $(b^X_{kl})_{k,l\in I}$ and the $j$-th row of the Cartan matrix $A^X$, respectively.
  
  (1) The equations in Lemma~\ref{lem:flatB} for $X\in \cX$ and $i\in I$ with $r_i(X)=X$ are equivalent to
  \begin{align}
    b^X_{i*} &=\frac{b^X_{ii}}2 a_{i*}^X.
  \end{align}
  In particular, if $\cX=\{X\}$ consists of one point, then $B^X$ is flat if and only if it is a symmetrization of the Cartan matrix $A^X$.
 
  (2) Let $X\in \cX$ and $i\in I$ such that $r_i(X)\ne X$. Then the formulas in Lemma~\ref{lem:flatB} have the following interpretation:
  \begin{enumerate}
      \item $b^{r_i(X)}_{i*}=b^X_{ii} a^X_{i*}-b^X_{i*}$, and
      \item $b^{r_i(X)}_{jk}=b^X_{jk}-b^X_{ji}a^X_{ik}-b^X_{ik}a^X_{ij}+b^X_{ii}a^X_{ij}a^X_{ik}$ for all $j,k\in I\setminus \{i\}$.
      In particular,
      \begin{itemize}
        \item 
        if $a^X_{ij} =b^X_{ij}=0$, then $b^{r_i(X)}_{jk}=b^X_{jk}$; and
        \item 
        if $a^X_{ij} =a^X_{ik}=-1$, then $b^{r_i(X)}_{jk}=b^X_{jk}+b^X_{ji}+b^X_{ik}+b^X_{ii}$.
      \end{itemize}
  \end{enumerate}
  (3) Let $X\in \cX$ and $i\in I$. Then $(b^{r_i(X)}_{kl})_{k,l\in I}
  =S^T(b^X_{kl})_{k,l\in I}S$, where $S$ is the representing matrix of $s_i^X$ with respect to the simple roots $(\alpha_j)_{j\in I}$.
\end{remar}

\section{Semi-generic Nichols algebras of diagonal type admitting all reflections} \label{sec:semigeneric}

Let $I$ be a finite non-empty set. Let $\fie $ be an arbitrary field,  $\fie^\times$ be its group of units, and $\bm{q}=(q_{ij})_{i,j\in I}$ be a square matrix with entries in $\fie ^\times$. One says that $\bm{q}$ is \emph{generic}, see \cite[Def.~8.2.1]{hs-book}, if $q_{ii}$ is not a root of $1$ for all $i$. Following \emph{loc.\,cit.}, $\bm{q}$ is said to be of \emph{Cartan type}, if there is a Cartan matrix $(a_{ij})_{i,j\in I}$ such that $q_{ij}q_{ji} =q_{ii}^{a_{ij}}$ and $0\le -a_{ij}<\ord {q_{ii}}$ for all $i,j\in I$ with $i\ne j$.  We say that $\bm{q}$ is \emph{semi-generic} if the numbers $\tilde q_{ij}=q_{ij}q_{ji}$ obtained from the entries of $\bm{q}$ generate an infinite subgroup of $\fie^\times$.
We also say then that the associated braided vector space of diagonal type and the Dynkin diagram (in the sense of \cite[Def.\,15.1.7]{hs-book}) are semi-generic. 

In this section we provide the classification of semi-generic braided vector spaces of diagonal type admitting all reflections. For the proof we use reflections of Dynkin diagrams and the small Cartan graph (see (15.1.4) and Proposition~15.1.10 in \cite{hs-book}) on the set of Dynkin diagrams labeled by elements of $\fie^\times$. We will prove that all these Nichols algebras have a finite or affine arithmetic root system in the following sense.

\begin{defin}\label{def:affinearithmetic}
  Let $\cG$ be the small Cartan graph of a bicharacter $\chi$ on $\Z^I$ for a finite non-empty set $I$. If $\cG$ is an affine semi-Cartan graph, then the set of real roots at any point of $\cG$ is called an \textbf{affine arithmetic root system}.
\end{defin}

We write $\tcA_n$ (which also depends on $\fie$) for the set of connected semi-generic Dynkin diagrams with $n$ vertices labeled by elements of $\fie ^\times$.
Let $\md \in \tcA _n$ be a Dynkin diagram. We enumerate its vertices by the integers $1,2,\dots,n$, and write $q_{ii}$ for the label of the $i$-th vertex and $\tq_{ij}$ for the label of the edge between vertices $i$ and $j$. We also write $\tq_{ij}=1$ if there is no edge between two different vertices $i$ and $j$. Recall from \cite[Def.\,15.1.4]{hs-book} that $\md$ is $i$-finite if and only if
for all $j\ne i$ there exists $m\in \Nat_0$ such that
\[ (m+1)_{q_{ii}}(q_{ii}^m\tq_{ij}-1)=0, \]
where $(k)_q=\sum_{i=0}^{k-1} q^i$
for all $q\in \fie^\times$, $k\in \Nat_0$.
We define $$a_{ij}=-\min\{m\in \mathbb{N}_0|(m+1)_{q_{ii}}(q_{ii}^m\tq_{ij}-1)=0\}.$$
In this case,
the \emph{$i$-th reflection of $\md$} is
$r_i(\md)\in \tcA_n$ with labels

\begin{align*}
    q_{jj}'&=\begin{cases}
  q_{ii}, & \text{if } j=i, \\
  q_{jj}, & \text{if } j\neq i, q_{ii}^{-a_{ij}}\tq_{ij}=1, \\
 q_{jj}\tq_{ij}^{-a_{ij}}q_{ii}, & \text{if } j\neq i, (1-a_{ij})_{q_{ii}}=0,\end{cases}\\[1ex]
\tq_{jk}'=q'_{jk}q'_{kj}&=\begin{cases}
  \tq_{ik}, & \text{if } j=i,k\neq i, \\
  \tq_{jk}, & \text{if } j,k\neq i,q_{ii}^{-a_{ij}}\tq_{ij}=1,\end{cases}\\
  &\text{if } q_{ii}^{-a_{ik}}\tq_{ik}=1, \text{ and }\\
   \tq_{jk}'=q'_{jk}q'_{kj}&=\begin{cases}
  q_{ii}^2\tq_{ik}^{-1}, & \text{if } j=i, k\neq i, \\
  \tq_{jk}(\tq_{ik}q_{ii}^{-1})^{-a_{ij}}, & \text{if } j,k\neq i, q_{ii}^{-a_{ij}}\tq_{ij}=1, \\
 \tq_{jk}(\tq_{ij})^{-a_{ik}}(\tq_{ik})^{-a_{ij}}q_{ii}, & \text{if } j,k\neq i, (1-a_{ij})_{q_{ii}}=0,\end{cases}\\
 & \text{if } (1-a_{ik})_{q_{ii}}=0.
\end{align*}

%see \cite[Lemma~15.1.8(2)]{hs-book}.

The subset of $\tcA_n$ consisting of the Dynkin diagrams admitting all reflections, see Definition~\,13.6.1 in \cite{hs-book}, will be denoted by
\[ \cA_n. \]

\begin{remar} \label{rem:vertex_enum}
Occasionally we will need an ordering of the vertices of our Dynkin diagrams, especially if we associate matrices to them. For such purposes, we arrange the vertex numbers following the principle of \textbf{prioritizing left-to
right, and then top-to-bottom}, e.g.
\[\mytriangle{q_{11}}{\tq_{12}}{q_{22}}{\tq_{23}}{q_{33}}{\tq_{13}}, \ 
\myDfour{q_{11}}{q_{22}}{q_{33}}{q_{44}}{\tq_{12}}{\tq_{23}}{\tq_{24}}{\tq_{34}},\
\mysquare{q_{11}}{q_{22}}{q_{33}}{q_{44}}{\tq_{12}}{\tq_{24}}{\tq_{34}}{\tq_{13}}
.\] 
\end{remar}

Finally, we discuss a particular family of 
Dynkin diagrams. Following the terminology of \cite[Sect.\,5]{Hec09} (and adapting it to arbitrary fields) we say that
the Dynkin diagram $\md$ of a braided vector space $(V,(q_{ij})_{i,j\in I})$ of diagonal type of dimension $|I|=d\ge 2$ is a \emph{simple chain} if up to permutation of $I$ one has
\begin{align*}
 \tilde q_{ij}&=1 & & \text{for all $1\le i,j\le d$ with $|i-j|\ge 2$,}\\
 \tilde q_{i,i+1}&\not=1 &&
 \text{for all $1\le i<d$,}\\
 \tilde q_{i,i+1}&=q_{ii}^{-1} &&
 \text{for all $1\le i<d$ with $q_{ii}\ne -1$,}\\
 \tilde q_{i-1,i}&=q_{ii}^{-1} &&
 \text{for all $2\le i\le d$ with $q_{ii}\ne -1$, and}\\
 \tilde q_{i-1,i}\tilde q_{i,i+1}&=1 & &\text{for all $1<i<d$ with $q_{ii}=-1$.}
\end{align*}
 It is easy to check that the Cartan matrix of a simple chain is of type $A$, that is, $a_{ij}=-1$ if $|i-j|=1$ and $a_{ij}=0$ if $|i-j|\ge 2$; moreover, reflections of simple chains are simple chains (with respect to the same ordering of $I$), see also \cite[Lemma~17]{Hec09}. In particular, small Cartan graphs of braided vector spaces of diagonal type (see \cite[Proposition\,15.1.10]{hs-book})
 are standard (see \cite[Def.\,9.1.5]{hs-book}) and finite.

 \begin{remar} \label{rem:objects_of_schain}
 In order to quickly list and recognize the objects of the Cartan graph of a simple chain $\md$, it is helpful to extend $\md$ by imaginary edge labels $\tilde q_{01}$ and $\tilde q_{d,d+1}$. Indeed, then simple reflections can be interpreted as permutations of neighboring edge labels. Thus two simple chains are objects of the same connected Cartan graph if and only if their $|I|+1$ edge labels coincide up to their ordering (i.e.\, have the same multisets of edge labels).
 \end{remar}

 For the study of more complicated Dynkin diagrams it is helpful to know explicit flat sections of bilinear forms of small Cartan graphs where the points are simple chains.
 Indeed, since flat sections of bilinear forms induce flat sections on semi-Cartan subgraphs \cite[Def.~9.1.6]{hs-book}, they can be used to find flat sections of many other small Cartan graphs of Dynkin diagrams.

\begin{lemma} \label{lem:simple_chain_BF}
  Let $q\in \fie$ with $q^2\ne 1$, let $\md$ be a simple chain with $\tilde q_{12}\in \{q,q^{-1}\}$ and $\tilde q_{ij}=1$ whenever $|j-i|\ge 2$, and let $\cG=\cG(I,\cX,r,A)$ be the small Cartan graph of a braided vector space of diagonal type with Dynkin diagram $\md$. Then for all $a,b\in \Z$ the following defines a flat symmetric bilinear form $(B^X)_{X\in \cX}$ on $\cZ^I\otimes _\Z \R$: For all objects (Dynkin diagrams) $X$ of the small Cartan graph, let
  \begin{align*}
      b^X_{ii}&=\begin{cases}
          2a & \text{if $q^X_{ii}=q$,}\\
          2b & \text{if $q^X_{ii}=q^{-1}$,}\\
          a+b & \text{if $q^X_{ii}=-1$;}
      \end{cases}
      &
      b^X_{ij} &=b^X_{ji} =\begin{cases}
          0 & \text{if $j\ge i+2$,}\\
          -a & \text{if $j=i+1$, $\tilde q^X_{i i+1}=q^{-1}$, and}\\
          -b & \text{if $j=i+1$, $\tilde q^X_{i i+1}=q$}. 
      \end{cases}
  \end{align*}
  In particular, $b^X_{i,i-1}+b^X_{i,i}+b^X_{i,i+1}=0$ for all $1\le i\le |I|$, where $b^X_{01}$ and $b^X_{|I|,|I|+1}$ are defined using the imaginary edge labels.
\end{lemma}

Here is an example:
$\md=\scalebox{.8}{\fourbar{-1}{\inv q}{q}{\inv q}{-1}{q}{\inv q}}
$, $\begin{pmatrix}
    a+b & -a & 0 & 0\\
    -a & 2a & -a & 0\\
    0 & -a & a+b & -b\\
    0 & 0 & -b & 2b
\end{pmatrix}$.

\begin{proof}
   By definition, the relations $b^X_{ij}=0$, $a^X_{ij}=0$, and $|j-i|\ge 2$ are equivalent.
   We are going to use~Remark~\ref{rem:BX}(1),(2) to conclude the Lemma.
   
    Note first that for all $X\in \cX$ and $i\in I$ with $q_{ii}^X=q$ one has $b^X_{ii}=2a$ and $b^X_{j,j+1}=-a$ for $j\in \{i-1,i\}\cap I$. Hence $b^X_{i*}=\frac{b^X_{ii}}2a^X_{i*}$. Similarly,
    $b^X_{i*} =\frac{b^X_{ii}}2a^X_{i*}$ if $q^X_{ii}=q^{-1}$. Finally, Let $X\in \cX$ and $i\in I$, and assume that $q^X_{ii}=-1$. Then for all $j,k\in I$, a very elementary case by case analysis for all possibilities for the labels of $X$ and $r_i(X)$
    shows that the compatibility conditions  in Remark~\ref{rem:BX}(2) are fulfilled. We indicate the argument on two examples:
    \begin{enumerate}
        \item  if $|j-i|\ge 2$ and $k\ne j$, then $\tilde q^{r_i(X)}_{jk}=\tilde q^X_{jk}$ and $b^{r_i(X)}_{jk}=b^X_{jk}$, as required;
        \item if $i>1$, $j=k=i-1$, and $q_{jj}=-1$, $\tilde q_{ji}=q^{-1}$, then $b^X_{jj}=b^X_{ii}=a+b$, $b^X_{ji}=b^X_{ij}=-a$, $q^{r_i(X)}_{jj} =q^{-1}$, and
        \[ b^{r_i(X)}_{jj}=2b=(a+b)-a-a+(a+b)=b^X_{jj}+b^X_{ij}+b^X_{ji}+b^X_{ii}, \]
        as required.
    \end{enumerate}
\end{proof}

There is a simple method to check positive definiteness of the Gram matrices $B^X$ in Lemma~\ref{lem:simple_chain_BF}.

\begin{lemma} \label{lem:symm_tridiag}
  Let $n\ge 1$ and $w_0,w_1,\dots,w_n\in \R$. Let $B\in \R^{n\times n}$ be a symmetric tridiagonal matrix such that $b_{i,i+1}=-w_i$ for all $1\le i<n$ and $b_{ii}=w_{i-1}+w_i$ for all $1\le i\le n$:
  \[ B=\begin{pmatrix}
      w_0+w_1 & -w_1 & 0 & \cdots  & 0\\
      -w_1 & w_1+w_2 & -w_2 & \\
      \vdots & \ddots &\ddots \\
      0 & & -w_{n-2} & w_{n-2}+w_{n-1} & -w_{n-1}\\
      0 & \cdots & 0 & -w_{n-1} & w_{n-1}+w_n
  \end{pmatrix}
  \]
  Then $\det B=\sum_{i=0}^n \prod_{j\ne i}w_j$. In particular, the matrices $B^X$ in Lemma~\ref{lem:simple_chain_BF} are positive definite for all $a,b>0$.
\end{lemma}

\begin{proof}
  Induction by $n$ and Laplace expansion. Clearly, $\det B>0$ if $w_j>0$ for all $j$.
\end{proof}

\section{Rank 2 and 3 semi-generic Dynkin diagrams admitting all reflections}
\label{sec:rank23}

In this and the following sections we use the setting in Section~\ref{sec:semigeneric}. In particular, $\fie$ is an arbitrary field, and labels of Dynkin diagrams are from $\fie^\times$. We continue with identifying the connected semi-generic Dynkin diagrams of rank at most three which admit all reflections. Recall the definition of $\cA_n$ from Section~\ref{sec:semigeneric}. Additionally, we use the terminology \textit{Weyl equivalence}, which was introduced in  Section 2.4 of \cite{hec07}. There Weyl equivalence of bicharacters on $\Z^I$ has been defined, which yields a corresponding notion for Dynkin diagrams of such bicharacters: Two diagrams $\md$ and $\md'$ are equivalent if $\md'$ can be obtained by applying a sequence of reflections to $\md$.
%Moreover, we allow permutations of indices in this equivalence relation, i.e., it is in the setting of extended Weyl groupoids; see Page 4, \cite{hec07}.}

\begin{propo}\label{propo:rank2admitall}
  The set $\cA_2$ consists of the Cartan type diagrams and the diagrams
displayed in Table~\ref{tab:rank2}. Each of the diagrams in Table~\ref{tab:rank2} has a finite arithmetic root system.
\begin{longtable}{
     >{\centering\arraybackslash}p{0.6cm}
    |>{\raggedright\arraybackslash}p{\dimexpr\linewidth-0.6cm-4\tabcolsep\relax}
    }
    \caption{Diagrams in $\cA_2$
which are not of Cartan type.\\
In each diagram, the labels generate an infinite subgroup of $\fie^\times$.} \label{tab:rank2} \\
\hline 
\text{No.} & \text{Dynkin diagrams}   \\ \hline
\endfirsthead
\hline
\text{No.} & \text{Dynkin diagrams}   \\ \hline
\endhead
\hline
\endlastfoot

\stepcounter{rownum}\therownum &
 \begin{minipage}{.9\linewidth}
\centering
  \twobar{-1}{q^{-2}}{q} \twobar{-1}{\inv{q}}{q} \twobar{-1}{q}{-1}
  \end{minipage} 
\\[0.8em] \hline

\stepcounter{rownum}\therownum &
 \begin{minipage}{.9\linewidth}
\centering
  \twobar{\xi}{\inv{q}}{q} $(3)_\xi=0$
  \end{minipage} 
\\[1.0em] \hline

\end{longtable}
\end{propo}
\begin{proof}
It is straightforward to check that all diagrams in Table~\ref{tab:rank2} admit all reflections. Conversely, let $\md\in \cA_2$ and write $\md$ as $(q_1,q,q_2)$ for convenience.  Since $\md$ is semi-generic, we have $\ord q=\infty$. We also assume that $\md$ is not of Cartan type. Hence without loss of generality $\ord{q_1}< \infty$. Then $\ord{q_2}<\infty$ or $\ord{q_2}=\infty$. We denote them by \emph{Case 1} and \emph{Case 2}, respectively.  Let $m=\min\{k:(k+1)_{q_1}=0,k\in \mathbb{N}\}$.

\emph{Case 1.} We have $r_1(\md)=(q_1,q_1^2q^{-1},q_1q^mq_2)$.
Since $\ord q=\infty$, $2$-finiteness of $r_1(\md)$ implies that $m=1$ and $q_1=-1$; similarly, $q_2=-1$, i.e., $\md =(-1,q,-1)$. 

\emph{Case 2.} By assumption, we have $q_2^kq=1$ for some $k\in \mathbb{N}$. Then $$r_1(\md)=(q_1,q_1^2q^{-1},q_1q^mq_2)=(q_1,q_1^2q_2^{k},q_1q_2^{-km+1}).$$ If $\ord{q_1q_2^{-km+1}}<\infty$, then $k=m=1$, i.e., $\md=(-1,q,\inv{q})$.  If not, by assumption, there exists $n\in \mathbb{N}$ such that $(q_1q_2^{-km+1})^nq_1^2q_2^{k}=1$. Since $\ord{q_2}=\infty$ and $\ord{q_1}<\infty$, it follows that $k+n=kmn$, and hence $m=\frac{k+n}{kn}=\frac 1n+\frac 1k$. The only two possibilities are $m=1$, $k=n=2$ and $m=2$, $k=n=1$, corresponding to $(-1,q_2^{-2},q_2)$ and $(\xi,q_2^{-1},q_2)$ for $(3)_\xi=0$. 
\end{proof}

\begin{remar}
When char $\fie=0$, the object in No.~2, Table~\ref{tab:rank2} was first obtained in \cite{Hec08}.
The Nichols algebras associated to it include the positive part of a so-called $\Z /3\Z $-quantum group; see \cite{Yam07}. A similar object appears in No.~2, Table~\ref{tab:rank3}.  
\end{remar}

\begin{lemma}\label{lemma:rank2positive}
Let $q,r,s\in \fie^\times$ be such that they generate an infinite subgroup of $\fie^\times $, and
the Dynkin diagram $\md=\twobar{q}{s}{r}$ is $1$-finite and $2$-finite. If $q^ar^b=s^c$ for some non-negative integers $a,b,c$, then $s=1$ or $c=0$. 
\end{lemma}

\begin{proof}
  Assume first that $q$ and $r$ are roots of $1$. Then $|s|=\infty$, and the equation $q^ar^b=s^c$ implies that $c=0$.
  
  By symmetry of $\md$ and the $1$- and $2$-finiteness of $\md$, we may now assume that $|q|=\infty$ and $s=q^{-m}$ for some $m\ge 0$. We assume moreover that $s\ne 1$ and $c>0$. Hence $m>0$,
  \begin{align} \label{eq:qsr} r^b=s^cq^{-a}=q^{-mc-a},
  \end{align}
  and $-mc-a<0$. Since $|q|=\infty$, we conclude from \eqref{eq:qsr} that $|r|=\infty$. Then there exists $n\ge 1$ such that $s=r^{-n}$. We conclude that
  \[ q^{-mb}=s^b=r^{-nb}=q^{n(mc+a)}. \]
  This is a contradiction to $mnc>0$ and $a,b\ge 0$. Therefore,
  in contrast to our assumption, one has $s=1$ or $c=0$.
\end{proof}

\begin{propo}\label{propo:rank3classification}
 The set $\cA_3$ consists of the Cartan type diagrams and those displayed in Table~\ref{tab:rank3}. 
 
 \begin{longtable}{
     >{\centering\arraybackslash}p{0.6cm}
    |>{\raggedright\arraybackslash}p{\dimexpr\linewidth-0.6cm-4\tabcolsep\relax}
    }
    \caption{Diagrams in $\cA_3$
which are not of Cartan type.\\
In each diagram, the labels generate an infinite subgroup of $\fie^\times$.\\
The diagrams are sorted by the positions of vertex labels which are roots of $(x+1)(x^2+x+1)$.\\
The second column shows Gram matrices of symmetric bilinear forms giving rise to flat sections. In the last column a characterization of positive (semi)definiteness is given.
\label{tab:rank3} }\\
\hline 
\text{No.} & \makebox[0.4\linewidth]{Dynkin diagrams} 
 \makebox[0.3\linewidth]{symm. bilinear form}
 \makebox[0.25\linewidth]{positivity}
 \\ \hline
\endfirsthead
\hline
\text{No.} &
\makebox[0.4\linewidth]{Dynkin diagrams} 
 \makebox[0.3\linewidth]{symm. bilinear form}
 \makebox[0.25\linewidth]{positivity}\\ \hline
\endhead
\hline
\endlastfoot
\setcounter{rownum}{0}

\stepcounter{rownum}\therownum &
 \begin{minipage}{\linewidth}
\centering
  \begin{minipage}{0.4\linewidth}
    \centering
\paththree {q^m}q{-1}{q^{-m}}{q^{-1}}\\
\small $1\le m\le 3$
%  \end{minipage}
%  \begin{minipage}{0.4\linewidth}
%    \centering
\paththree q{q^2}{-1}{q^{-2}}{q^{-2}}\rule[-3mm]{0pt}{1cm}
  \end{minipage}
  \begin{minipage}{0.3\linewidth}
    \centering
    $\begin{pmatrix}
      2ma & -ma & 0\\
      -ma & 2a & -a\\
      0 & -a & b
    \end{pmatrix}$\\
    $\begin{pmatrix}
      a & -a & 0\\
      -a & 2a & -a\\
      0 & -a & a+b
    \end{pmatrix}$
  \end{minipage}
  \begin{minipage}{.25\linewidth}
  \centering
     {\small $(4-m)b>2a>0$}\\
     {\small (Fin)}\\[\baselineskip]
     {\small $a,b>0$}\\
     {\small (Fin)}
  \end{minipage}
  \end{minipage}
\\[1.5em]
\hline

\stepcounter{rownum}\therownum &
 \begin{minipage}{\linewidth}
\centering
  \begin{minipage}{0.4\linewidth}
    \centering
\paththree{q}{\xi}{r}{q^{-1}}{r^{-1}}
\raisebox{.5ex}{\small $q^2r^2=\xi^2$, $(3)_{\xi}=0$}
  \end{minipage}
  \begin{minipage}{0.3\linewidth}\centering
  $\begin{pmatrix}
      2a & -a & 0\\
      -a & a & -a\\
      0 & -a & 2a
  \end{pmatrix}$
  \end{minipage}
    \begin{minipage}{.25\linewidth}
  \centering
     {\small $a>0$}\\
     {\small (Aff)}
  \end{minipage}

  \end{minipage}
\\[1.5em]
\hline

\stepcounter{rownum}\therownum &
\begin{minipage}{\linewidth}
    \centering
\begin{minipage}{0.4\linewidth}
    \centering
\paththree{q}{-1}{r}{q^{-2}}{r^{-2}}
\\
\small $q^2r^2=1$
%  \end{minipage}
%  \begin{minipage}{0.4\linewidth}
%    \centering
\paththree{-q}{-1}{q^{-m}}{q^{-2}}{q^m}\\
\small $2\le m\le 4$\\
%  \end{minipage}
%  \begin{minipage}{0.4\linewidth}
%    \centering
\paththree{q}{-1}{r}{q^{-1}}{r^{-1}}
\\
\small $(q+1)(3)_q\ne 0$, $(r+1)(3)_r\ne 0$
\rule[-3mm]{0pt}{0.7cm}
\end{minipage}
\begin{minipage}
{0.3\linewidth}\centering
  $\begin{pmatrix}
      a & -a & 0\\
      -a & 2a & -a\\
      0 & -a & a
  \end{pmatrix}$\\
  $\begin{pmatrix}
      2a & -2a & 0\\
      -2a & 2a+2b & -mb\\
      0 & -mb & 2mb
  \end{pmatrix}$\\
  $\begin{pmatrix}
      4a & -2a & 0\\
      -2a & 3a & -2a\\
      0 & -2a & 4a
  \end{pmatrix}$
\end{minipage}
\begin{minipage}{.25\linewidth}
  \centering
     {\small $a>0$}\\
     {\small (Aff)}\\[\baselineskip]
     {\small $a,b>0$}\\
     {\small ($m<4$: Fin)}\\
     {\small ($m=4$: Aff)}\\
     [.5\baselineskip]
     {\small $a>0$}\\
     {\small (Fin)}
  \end{minipage}
\end{minipage}
\\[1.5em]
\hline

\stepcounter{rownum}\therownum &
\begin{minipage}{\linewidth}
    \centering
  \begin{minipage}{0.4\linewidth}
    \centering
\paththree {q^m}{-1}{-1}{q^{-m}}{q} \\
\small $1\le m\le 3$
%  \end{minipage}
%  \begin{minipage}{0.29\linewidth}
%    \centering
\paththree q{-1}{-1}{q^{-2}}{q^2}
%  \end{minipage}
%    \begin{minipage}{0.29\linewidth}
 %   \centering
\paththree{q}{-1}{r}{q^{-1}}{r^{-1}}
\\
\small $(r+1)(3)_r=0$\end{minipage}
\begin{minipage}
{0.3\linewidth}
\centering
    $\begin{pmatrix}
        2ma & -ma & 0\\
        -ma & b & a-b\\
        0 & a-b & b
    \end{pmatrix}$\\
    $\begin{pmatrix}
    a & -a & 0\\
    -a & a+b & -b\\
    0 & -b & a+b
    \end{pmatrix}$\\
    $\begin{pmatrix}
    4a & -2a & 0\\
    -2a & 3a & -2a\\
    0 & -2a & 4a
    \end{pmatrix}$
\end{minipage}
\begin{minipage}{.25\linewidth}
  \centering
     {\small $(4-m)b>2a>0$}\\
     {\small (Fin)}\\[\baselineskip]
     {\small $a,b>0$}\\
     {\small (Fin)}\\
     [\baselineskip]
     {\small $a>0$}\\
     {\small (Fin)}
  \end{minipage}
\end{minipage}
\\[1.5em]
\hline

\stepcounter{rownum}\therownum &
   \begin{minipage}{\linewidth}
    \centering
    \begin{minipage}{0.4\linewidth}
    \centering
\paththree{-1}{q}{-1}{q^{-1}}{q^{-1}}
    \end{minipage}
    \begin{minipage}{0.3\linewidth}
    \centering
    $\begin{pmatrix}
    a+b & -a & 0\\
    -a & 2a & -a\\
    0 & -a & a+b
    \end{pmatrix}$
   \end{minipage}
   \begin{minipage}{.25\linewidth}
  \centering
     {\small $a,b>0$}\\
     {\small (Fin)}
  \end{minipage}
\end{minipage}
\\[1.0em]
\hline

\stepcounter{rownum}\therownum &
   \begin{minipage}{\linewidth}
    \centering
    \begin{minipage}{0.4\linewidth}
    \centering
\paththree{-1}{-1}{-1}{q^{-1}}{q}
    \end{minipage}
    \begin{minipage}{0.3\linewidth}
    \centering
    $\begin{pmatrix}
    a+b & -a & 0\\
    -a & a+b & -b\\
    0 & -b & a+b
    \end{pmatrix}$
    \end{minipage}
   \begin{minipage}{.25\linewidth}
  \centering
     {\small $a,b>0$}\\
     {\small (Fin)}
  \end{minipage}
    \end{minipage}
\\[1.0em]
\hline

\stepcounter{rownum}\therownum &
  \begin{minipage}{\linewidth}
    \centering
  \begin{minipage}{0.4\linewidth}
    \centering
\mytriangle{q}{q^{-l}}{-1}{q^{l+m}}{-1}{q^{-m}}\\
\small $1\le l\le m\le 2$\\
%\end{minipage}
%  \begin{minipage}{0.3\linewidth}
%    \centering
\mytriangle{q}{q^{-1}}{-1}{\pm q}{-1}{q^{-1}}
\end{minipage}
  \begin{minipage}{0.3\linewidth}
    \centering
    $\begin{pmatrix}
        2a & -la & -ma\\
        -la & 2a+b & -c\\
        -ma & -c & 2a+b
    \end{pmatrix}$\\
    $c=b+(2-l-m)a$\\[\baselineskip]
    $\begin{pmatrix}
      2a & -a & -a\\
      -a & a+b & -b\\
      -a & -b & a+b
    \end{pmatrix}$
  \end{minipage}
  \begin{minipage}{0.25\linewidth}
    \centering
    {\small $a>0$}\\
    {\small $b+l'm'a>0$}\\
    {\small $l'=2-l$, $m'=2-m$}\\
    {\small ($l+m<4$: Fin)}\\
    {\small ($l=m=2$: Aff)}\\
[\baselineskip]
    {\small $a,a+2b>0$}\\
    {\small (Aff)}
  \end{minipage}
\end{minipage}
\\[1.5em]
\hline

\stepcounter{rownum}\therownum &
  \begin{minipage}{\linewidth}
    \centering
  \begin{minipage}{0.4\linewidth}
    \centering
\mytriangle{-1}{q}{-1}{r}{-1}{s}\\ \small $qrs=1,\ q,r,s\neq 1$ \rule[-3mm]{0pt}{.71cm}
\end{minipage}
  \begin{minipage}{0.3\linewidth}
    \centering
    $\begin{pmatrix}
        3a & -a & -a \\
        -a & 3a & -a\\
        -a & -a & 3a
    \end{pmatrix}$
\end{minipage}
  \begin{minipage}{0.25\linewidth}
    \centering
    {\small $a>0$}\\
    {\small (Fin)}
    \end{minipage}
\end{minipage}\\[1.5em]
\hline

\end{longtable}
\end{propo}

\begin{proof}
Using the formulas above the definition of $\cA_3$ in Section~\ref{sec:semigeneric} it is straightforward to check that the set of Dynkin diagrams in Table~\ref{tab:rank3} is closed under reflections. We now prove that all diagrams in $\cA_3$ which are not of Cartan type appear in Table~\ref{tab:rank3}. Let $\md\in \cA_3$.

\emph{Step 1.} Assume that three vertex labels of $\md$ have infinite order. Then the diagram is of Cartan type.

\emph{Step 2.} Assume that exactly two vertex labels of $\md$ have infinite order. We call the corresponding vertices the infinite order vertices. We consider several subcases.

\emph{Step 2.1.} Assume that $\md$ is a path and the infinite order vertices are neighbors:
\[ \paththree{r}{q}{z}{q^{-m}}{q^{-n}}
\]
where $\ord q=\ord r=\infty$, $m\ge 1$, and $(z,n)\in \{(\xi ,1),(-1,2),(-1,1)\}$ with $(3)_\xi=0$ because of Proposition~\ref{propo:rank2admitall}.
If $(z,n)\ne (-1,1)$, then $r_3(\md)$ is not $2$-finite. If $(z,n)=(-1,1)$, then
\[ r_3(\md)=\paththree{r}{-1}{-1}{q^{-m}}{q},
\]
and Proposition~\ref{propo:rank2admitall} implies that $rq^{-m}=1$ or $r^2q^{-m}=1$. Moreover,
\[
\raisebox{5ex}{$r_2r_3(\md)=$}
\mytriangle{-q^{-m}r}{q^m}{-1}{q^{-1}}{q}{q^{1-m}}
\raisebox{5ex}{;}
\]
if $rq^{-m}=1$, then $m\in \{1,2,3\}$ due to Proposition~\ref{propo:rank2admitall}, and $\md$ appears in the first row of Table~\ref{tab:rank3}; if $r^2q^{-m}=1$, then $(-q^{-m}r)^2 q =q^{1-m}$, and Lemma~\ref{lemma:rank2positive}, implies that $m=1$ and $r^2=q$. Again $\md$ is in  row 1 of Table~\ref{tab:rank3}.

\emph{Step 2.2.}
Assume that $\md$ is a path, and the infinite order vertices are not neighbors:
\[ \md=\paththree{q}{z}{r}{q^{-m}}{r^{-n}} \]
with $|q|=|r|=\infty$, $m,n\ge 1$, and $|z|<\infty$.
By Proposition~\ref{propo:rank2admitall}, $(z+1)(3)_z=0$. Moreover, if $(3)_z=0$ then $m=n=1$; applying Lemma~\ref{lemma:rank2positive} to $r_2(\md)$ and using that
$(z q^{-1})^6
(z r^{-1})^6= (z^2 q^{-2}r^{-2})^3$ it follows that $z^2q^{-2}r^{-2}=1$, and hence $\md$ appears in row 2 of Table~\ref{tab:rank3}.

If $z=-1$, then $m,n\in \{1,2\}$. If $m=n=2$, then applying again  Lemma~\ref{lemma:rank2positive} to $r_2(\md)$ it follows that $q^2r^2=1$, and hence $\md$ is in row 3 of Table~\ref{tab:rank3}. If $m=n=1$, then $\md$ is in row 3 of Table~\ref{tab:rank3}.

Assume now that $z=-1$, $m=2$, $n=1$. By applying Proposition~\ref{propo:rank2admitall} to $r_2(\md)$ it follows that $q^{-2}r^{-1}=(-q)^m$ for some $m\in \{0,1,2\}$, and hence $r=(-q^{-1})^{m+2}$. In all three cases $\md$ is in row 3 of Table~\ref{tab:rank3}.

\emph{Step 2.3.}
Assume now that $\md$ is a triangle (and there are two infinite order vertices).
If the label of the third vertex is $\xi$ with $(3)_\xi=0$, then
\[
\raisebox{5ex}{$\md=$}
\mytriangle{r}{t}{q}{q^{-1}}{\xi}{r^{-1}}
\]
and $t=q^{-m}$ for some $m\ge 1$. Then 
\[
\raisebox{5ex}{$r_3(\md)=$}
\mytriangle{\xi r^{-1}}{\xi^2r^{-2}q^{-m-2}}{\xi q^{-1}}{\xi^{-1}q}{\xi}{\xi^{-1}r}
\]
and Lemma~\ref{lemma:rank2positive} implies that $r_3(\md)$ is a path. This diagram appeared already previously in the proof.

Assume now that the third vertex label in the triangle $\md$ is $-1$:
\[
\raisebox{5ex}{$\md=$}
\mytriangle{r}{t}{q}{q^{-m}}{-1}{r^{-n}}
\]
with some $m,n\in \{1,2\}$ and $t\in \fie^\times$ such that $t=q^{-a}=r^{-b}$ for some $a,b\ge 1$.
Then
\[
\raisebox{5ex}{$r_3(\md)=$}
\mytriangle{-r^{1-n}}{tr^{-n}q^{-m}}{-q^{1-m}}{q^m}{-1}{r^n}
\]
If $m=n=2$, then Lemma~\ref{lemma:rank2positive} implies that $r_3(\md)$ is not a triangle, and hence it was already considered. If $m=1$ and $n=2$, then Proposition~\ref{propo:rank2admitall} implies that
$tr^{-n}q^{-1} (-r^{1-n})^c=1$ for some $c\in \{0,1,2\}$. Hence
\[ t^2=q^2r^{e} \]
for some $e\ge 0$, and  Lemma~\ref{lemma:rank2positive} implies that $\md$ is not a triangle, a contradiction.
Finally, if $m=n=1$ then
\[
\raisebox{5ex}{$r_1r_3(\md)=$}
\mytriangle{-1}{t^{-1}rq}{tr^{-1}q^{-1}}{t}{r}{r^{-1}}
\]
and the equation $(tr^{-1}q^{-1})^ar^{a+b}
=t^ar^{-a}r^{-b}r^{a+b}=t^a$
together with Lemma~\ref{lemma:rank2positive} imply that $t=1$, which is a contradiction.

\emph{Step 3.} Assume now that $\md$ has exactly one infinite order vertex. There are three subcases.

\emph{Step 3.1.} Assume that $\md$ is a triangle (and there is exactly one infinite order vertex in $\md$).
Then
\[ \raisebox{5ex}{$\md=$}\mytriangle{q}{q^{-m}}{y}{r}{z}{q^{-n}} \]
where $\ord q=\infty$, $m,n\ge 1$, $(y,m),(z,n)\in \{(\xi,1),(-1,2),(-1,1)\}$, and $(3)_\xi=0$. If $(3)_y=0$, then $\ord r<\infty$ by Proposition~\ref{propo:rank2admitall}, and
\[ \raisebox{5ex}{$r_2(\md)=$}
\mytriangle{yq^{-1}}{y^{-1}q}{y}{r'}{z'}{r''q^{-n'}}
\]
for some $r',r'',z'$ of finite order and $n'>n$. This gives a contradiction to Proposition~\ref{propo:rank2admitall}.

Assume now that $(y,m)=(-1,2)$. If $\ord r=\infty$, then $r_2(\md)$ has two infinite order vertices; this case was studied in Step 2. If $\ord r<\infty$, then we obtain a contradiction with $r_2(\md)$ as in the case $(3)_y=0$.

We may now assume that $y=z=-1$ and $m=n=1$. Then
\[ \raisebox{5ex}{$r_2(\md)=$}
\mytriangle{-1}{q}{-1}{r^{-1}}{r}{rq^{-2}}.
\]
If $\ord r=\infty$, then
either $r_2(\md)$ was studied in this step or $rq^{-2}\in \{1,r^{-1}\}$; in the latter case, $\md$ is in row 7 of Table~\ref{tab:rank3}.
If $\ord r<\infty$ then $r_1r_2(\md)$ has two infinite order vertices and hence was studied in Step~2.

\emph{Step 3.2.} Assume that $\md$ is a path and the infinite order vertex is a leaf of $\md$. If the label of the edge connecting the other two vertices has infinite order, then by Proposition~\ref{propo:rank2admitall} these two vertices have label $-1$. Reflection on the vertex which is not a neighbor of the infinite order vertex yields a diagram with two infinite order vertices. Hence it remains to study the case where
\[ \md=\threebar{q}{q^{-m}}{z}{s}{r} \]
with $(z,m)\in \{(\xi,1),(-1,2),(-1,1)\}$, $(3)_\xi=0$, and $\ord r, \ord s<\infty$. The Dynkin diagram $r_2(\md)$ is a triangle. If $(z,m)\ne (-1,1)$, then
$r_2(\md)$ was studied in Step~3.1.
Otherwise $r_1r_2(\md)$ has two infinite order vertices and was studied in Step~2.

\emph{Step 3.3.} Assume that $\md$ is a path and the infinite order vertex is not a leaf of $\md$. Then
\[ \md=\threebar{y}{q^{-m}}{q}{q^{-n}}{z} \]
with $(y,m),(z,n)\in \{(\xi,1),(-1,2),(-1,1)\}$, $(3)_\xi=0$. If $(y,m)\ne (-1,1)$, then $r_1(\md)$ is not 2-finite.  If $(y,m)=(z,n)=-1$, then $\md$ is in row 5 of Table~\ref{tab:rank3}.

\emph{Step 4.} In the last step we deal with the case where $\md$ has no infinite order vertex. Since $\md$ is semi-generic, Proposition~\ref{propo:rank2admitall} implies that there is a subdiagram of $\md$ of the form $\twobar{-1}{q}{-1}$ for some $q\in \fie^\times$ with $\ord q=\infty$. Reflection on one of the two vertices of this subdiagram yields a Dynkin diagram which has an infinite order vertex.
\end{proof}

\begin{remar}
(a)
The objects in No.~2, Table~\ref{tab:rank3}  are of standard type with respect to the affine Cartan matrix $C_2^{(1)}$; see \cite{Kac90}. 
It is also interesting to study the $\Z /3\Z $-quantum groups of them, including their Drinfeld second realization and f.d. irreducible modules, following \cite{Bec94}, \cite{CP91}, etc.

(b) The second diagram in No.~7, Table~\ref{tab:rank3} has the same Weyl groupoid as the affine Lie superalgebra $\mathrm{A}(0,1)^{(1)}$.  However, when $\tq_{23}=-q$, the Nichols algebra is brand new.  It is very likely to share similar properties as $U_v^{+}(\mathrm{A}(0,2)^{(4)})$, which is studied in detail in \cite{Li26}. For example, non-commutativity of certain imaginary root vectors can appear.
\end{remar}

\begin{corol}\label{corol:norank2xisubdiagram}
 Let $\md\in \cA_n$, $n\ge 4$. If $\ord{q_{ii}}<\infty$ for a vertex $i$, and there exists $j\neq i$ such that $\ord{\tq_{ij}}=\infty$, then $q_{ii}=-1$.
\end{corol}

\begin{proof}
By Table~\ref{tab:rank2}, $q_{ii}$ is either $-1$ or $\xi$, $(3)_{\xi}=0$. If $q_{ii}=\xi$, the rank $2$ subdiagram of $\{i,j\}$ is \twobar{\xi}{\tq_{ij}}{\tq_{ij}^{-1}}. By restricting to a connected subdiagram containing vertex $i$, we may assume that $\md \in \cA_4$. All connected rank 3 subdiagrams of $\md$ are as in the second row of Table~\ref{tab:rank3}. Thus no such diagram contains a triangle, and no subpath with 3 vertices has a leaf with label $\xi$. It follows that the diagram is a star with 3 leafs, but then the labels do not fit. 
\end{proof}

%\begin{corol}
%Let $\md\in \cA_4$. Then \twobar{\xi}{\inv{q}}{q}, $(3)_\xi=0$, $\ord q=\infty$ cannot be a subdiagram of $\md$.
%\end{corol}
%\begin{proof}
 %If such a diagram would exist, then all connected rank 3 subdiagrams are as in the second row of the list. Thus no such diagram contains a triangle, and no subpath with 3 vertices has a leaf with label $\xi$. It follows that the diagram is a star with 3 leafs, but then the labels do not fit.   
%\end{proof}

\begin{corol} \label{cor:rank3}
Let $\md$ be a diagram in Table~\ref{tab:rank3}.  Let $i,j,k\in \{1,2,3\}$ be pairwise distinct numbers.
\begin{description}
    \item[(a)] %If $q_{ii}$ is $-1$ and $\tq_{ij}=q^m$, $\tq_{ik}=\pm q^n$, where $q$ is generic and $m,n\in \mathbb{Q}$. Then $m$ and $n$ have different signs. 
    Assume that $\md$ is not Weyl equivalent to No.8 in Table~\ref{tab:rank3}.
    If $q_{ii}=-1$, $\ord{\tq_{ij}}=\ord{\tq_{ik}}=\infty$, then there exist $a,b\in \mathbb{N}$ such that $\tq_{ij}^a\tq_{ik}^b=1$.
    
    \item[(b)] Assume that $\md$ is a triangle. If $\ord{q_{ii}}=\infty$ and $q_{jj}=q_{kk}=-1$, then $\tq_{jk}=\pm q^m$ for some $m\in \mathbb{N}$.

    \item[(c)] If $\md$ is a triangle, then at least two vertex labels are $-1$.
\end{description}
\end{corol}
\begin{proof}
   The claims can be verified directly using Table~\ref{tab:rank3}. 
\end{proof}

%A bit more tedious, but also true: No rank 3 subdiagram
%\[ \paththree q {-1} r {q^{-2}}{r^{-2}},\quad q^2r^2=1. \]
%\textbf{This and the Corollary have an important consequence: There are only two connected non-Cartan diagrams of rank 3 which are not Weyl equivalent
%to one with 2 or more vertices with label $-1$. None of these diagrams appear as subdiagrams of a connected rank 4 diagram. Hence all connected rank 4 non-Cartan diagrams are Weyl equivalent to a diagram with at least two vertices with label $-1$.}

%More tedious, but not too bad: Only one extension of 
% \paththree{q}{-1}{-1}{q^{-2}}{q^2}. 
%using a fourth vertex with label $-1$ and connected to the central and right vertices by an edge label $q^2$ and $q^{-4}$,
%respectively. No fifth vertex is possible.

%Now we can omit to consider the first diagrams in the first and third rows in the above list, as well as the second diagrams in the second and fourth row. (And also the second in row 3 for $a=2$.)

\section{Rank 4 semi-generic Dynkin diagrams admitting all reflections}

In this section, we aim to determine $\cA_4$. 
At first we consider the case that
in the Weyl equivalence class, no diagram contains a triangle subdiagram.

\begin{propo} \label{propo:rank4bar}
  Let $\md\in \cA_4$ be not of Cartan type. Assume that $\md'$ contains no triangle subdiagrams for any $\md'$ Weyl equivalent to $\md$. Then $\md$ is in one of No.~1-7, Table~\ref{tab:rank4}.
\end{propo}

\begin{proof}
It is straightforward to check that all diagrams in No.~1-7, Table~\ref{tab:rank4} admit all reflections. Obviously, the shape of $\md$ will not change under reflections. Then we analyze possibilities in terms of the shape of $\md$. There are three possible shapes: squares, stars, and paths. 
%\mysquare{a}{b}{c}{d}{e}{f}{g}{h}

\emph{Case 1.} $\md$ is a square. %By Corollary~\ref{corol:norank2xisubdiagram}, $\xi$ cannot appear as a vertex, $\ord \xi=3$. Then if the label of a vertex has finite order, then it must be $-1$.

\emph{Case 1.1.} $\md$ has only one finite order vertex. Then by Corollary~\ref{corol:norank2xisubdiagram}, the assumptions and applying $r_1$ to $\md$, the only possibility is \[\mysquare{-1}{q}{\inv{q}}{q_{44}}{\inv{q}}{\inv{q}}{q}{q},\] which is ridiculous for $q_{44}$.

\emph{Case 1.2.} $\md$ has two finite order vertices. If these two vertices are adjacent, then similarly the only possibility is \[\mysquare{-1}{-1}{q}{q}{q}{\inv{q}}{\inv{q}}{\inv{q}},\] which is No.~5, Table~\ref{tab:rank4}. If these two vertices are opposite to each other, then again similarly, the only possibility is 
\[\mysquare{-1}{q}{q^{-1}}{-1}{\inv{q}}{\inv{q}}{q}{q},\] which is No.~6, Table~\ref{tab:rank4}. 

\emph{Case 1.3.} $\md$ has three finite order vertices. It is easy to see that
this is impossible by Corollary~\ref{corol:norank2xisubdiagram} and the assumptions on $\md$.

\emph{Case 1.4.} $\md$ has four finite order vertices. Then similarly, it is easy to see that the only possibility is the second diagram of No. 6, Table~\ref{tab:rank4}.  

\emph{Case 2.} $\md$ is a star. 
Assume that the label of the central vertex has finite order, by Corollary~\ref{corol:norank2xisubdiagram}, $q_{22}=-1$, i.e., $\md$ must be of the following form
\[\myDfour{q_{11}}{-1}{q_{33}}{q_{44}}{q}{\tq_{23}}{\tq_{24}}{1}, \ord q=\infty.\]
Then $q\tq_{23}=\tq_{23}\tq_{24}=q\tq_{24}=1$, which is impossible.

If the label of the center vertex has infinite order, then so are the labels of three edges. By Corollary~\ref{corol:norank2xisubdiagram}, we can assume that $q_{11}=-1$. Moreover, we must have $\tq_{12}q_{22}=1$, by applying $r_1$ to $\md$. However, $r_1(\md)$ has been discussed in the last paragraph.

\emph{Case 3.} $\md$ is a path. In Table~\ref{tab:rank3}, there are five Weyl equivalence classes with only path diagrams. We list five representatives as follows:\\
\threebar{-1}{q}{-1}{\inv{q}}{q} (I), \threebar{-1}{q^2}{-1}{q^{-2}}{q} (II), \threebar{q}{\inv{q}}{-1}{q}{\inv{q}} (III),\\
\threebar{q^{-1}}{q^2}{-1}{q^{-2}}{\pm q} (IV), 
\threebar{q}{\inv{q}}{\xi}{\inv{r}}{r}, $q^2r^2=\xi^2$, $(3)_\xi=0$ (V).

Since $\md$ is semi-generic, then up to Weyl equivalence, $\md$ must contain a subdiagram which is one of (I)-(V). Obviously, (IV) and (V) cannot appear as subdiagrams of $\md$. Then we only need to discuss (I), (II), (III), all of them are of finite type, i.e., in \cite{Hec09}. 

We consider (I). By symmetry we only need to assume that $\md$ is of the form \fourbar{q_{11}}{\tq_{12}}{-1}{q}{-1}{\inv{q}}{q}. Then the subdiagram of $\{1,2,3\}$ must also appear in Weyl equivalence classes of (I), (II), (III). By direct checking Table 2, \cite{Hec09}, $\md$ can be \fourbar{-1}{q^{-1}}{-1}{q}{-1}{\inv{q}}{q}, \fourbar{s}{\inv{q}}{-1}{q}{-1}{\inv{q}}{q} where $s^2=q$, and \fourbar{q}{\inv{q}}{-1}{q}{-1}{\inv{q}}{q} which belongs to No.~2, 3, 1, Table~\ref{tab:rank4}, respectively.

For (II), by the same way as above, $\md$ can be \fourbar{q^2}{q^{-2}}{-1}{q^2}{-1}{q^{-2}}{q},\\ \fourbar{-1}{q^{-2}}{-1}{q^2}{-1}{q^{-2}}{q}, and \fourbar{\pm q}{q^{-2}}{-1}{q^2}{-1}{q^{-2}}{q}. The first two diagrams belong to No.~3, 4 in Table~\ref{tab:rank4},
respectively. The last one corresponds to No.~7, Table~\ref{tab:rank4}.

we consider (III). By the same way we get that $\md$ can belong to No.~2, 4, Table~\ref{tab:rank4}. 
\end{proof}

\begin{lemma}\label{lemma:D0}
 Let $\md\in \cA_4$ be not of Cartan type. Assume that $\md$ contains a triangle subdiagram $\md_0$. Then $\md_0$ is in Table~\ref{tab:rank3}.
\end{lemma}
\begin{proof}
    Without loss of generality, we assume $\md_0$ corresponds to vertices $\{2,3,4\}$ and vertex 1 is connected at least with 2. Assume that all parameters of $\md_0$ have infinite order. Since $\md$ is not of Cartan type, $q_{11}$ must be -1 by Corollary~\ref{corol:norank2xisubdiagram}, and all the other parameters have infinite order or are 1. Moreover, $\tq_{13}$ is either $1$ or $\ord{\tq_{13}}=\infty$, and so is $\tq_{14}$. If two or three triangles appear, then we obtain a contradiction by Corollary~\ref{cor:rank3} (c). If not, by applying $r_1$ to $\md$, it is also easy to obtain a contradiction. Then we assume that all parameters of the diagram of $\{2,3,4\}$ have finite order. By assumptions we can assume that $\ord{ \tq_{12}}=\infty$, denote it by $q$. By Corollary~\ref{corol:norank2xisubdiagram}, $q_{22}=-1$. Then if $\ord{q_{11}}=\infty$, by Table~\ref{tab:rank3}, the only possibility for $\md$ is \[\myDfour{\inv{q}}{-1}{r}{s}{q}{\inv{r}}{\inv{s}}{\tq_{34}},\] where $\ord r,\ord s,\ord{\tq_{34}}<\infty$. Applying $r_2$ to $\md$ and consider the subdiagram of $\{1,3,4\}$, by Table~\ref{tab:rank3}, we obtain a contradiction. If $\ord{q_{11}}<\infty$, then by Table~\ref{tab:rank3}, $q_{ii}=-1$ forall $i\in\{1,2,3,4\}$, and $\md$ is of the form \[\myfourgraph{-1}{-1}{-1}{q}{\inv{(qu)}}{\inv{(qv)}}{u}{v}{\tq_{34}},\] $\ord u,\ord v,\ord{\tq_{34}}<\infty$. But this is impossible since $\tq_{34}\cdot \inv{(qu)}\cdot \inv{(qv)} \neq 1$.
\end{proof}

\begin{propo} \label{propo:rank4triangle}
 Let $\md\in \cA_4$ which is not of Cartan type and contains a triangle subdiagram $\md_0$. Then $\md_0$ is of finite type, i.e., No.~7 for $a=b=1$ or $a=1,b=2$, or No.~8 in Table~\ref{tab:rank3}. 
\end{propo}
\begin{proof}
   Without loss of generality, we assume that $\md_0$ corresponds to $\{2,3,4\}$. By Lemma~\ref{lemma:D0}, we know that $\md_0$ is in Table~\ref{tab:rank3}. We prove by contradiction. We assume that $\md_0$ is one of the following diagrams: \[\mytriangle{q}{\inv{q}}{-1}{\pm q}{-1}{\inv{q}}  \text{(I)}, \mytriangle{q}{q^{-2}}{-1}{q^4}{-1}{q^{-2}}  \text{(II)}.\] We discuss them in \emph{Case 1}, \emph{Case 2} below, respectively.

   \emph{Case 1.} We divide the cases based on the numbers of triangle subdiagrams.

   \emph{Case 1.1.} $\md$ contains only one triangle. Note that the actions of reflections on $\md_0$ are just rotation. Then without loss of generality we assume that $\md{D}$ is \[\myDfour{q_{11}}{-1}{q}{-1}{\tq_{12}}{\inv{q}}{\pm q}{\inv{q}}.\] 
   It is easy to see that applying $r_2$ to $\md$, we get at least two triangle subdiagrams, one of which is still (I). This will be discussed in the next cases.
   
   %By Table~\ref{tab:rank3}, $\ord{\tq_{12}}=\infty$. If $\ord{q_{11}}<\infty$, by Proposition~\ref{propo:rank2admitall}, $q_{11}=-1$, then $\tq_{12}=\pm \inv{q}$, which contradicts to Corollary~\ref{cor:rank3} (a) for the subdiagram of $\{1,2,3\}$.
   %Then $\ord{q_{11}}=\infty$, and by checking Table~\ref{tab:rank3} for the subdiagram of $\{1,2,4\}$, $\tq_{12}=(\pm q)^{n}$ for $n\in \{-1,-2,-3\}$. By checking Table~\ref{tab:rank3} for the subdiagram of $\{1,2,3\}$, we must have $q_{11}\tq_{12}=1$.
   %We denote $q_{11}$ by $r$, then $r=(\pm q)^{n}$ for $n\in \{1,2,3\}$. Use $r_2$ acting on $\md$, the subdiagram of $r_2(\md)$ of $\{1,3,4\}$ is \[\mytriangle{-1}{\inv{r}\inv{q}}{-1}{\inv{q}}{q}{\inv{r}\cdot \pm q}.\] This is impossible by Corollary~\ref{cor:rank3} (a) and (b).

   \emph{Case 1.2.} $\md$ contains two triangles. Then $\md$ can be:
   \[
  \myTwoTriangles{q_{11}}{-1}{-1}{q}{\tq_{12}}{\tq_{13}}{\pm q}{\inv{q}}{\inv{q}} \text{ or } 
  \myTwoTriangles{q_{11}}{q}{-1}{-1}{\tq_{12}}{\tq_{13}}{\inv{q}}{\inv{q}}{\pm q}.\] In the first case, if $\ord{q_{11}}<\infty$, then $q_{11}=-1$. By Corollary~\ref{cor:rank3} (a), either $\tq_{12}=-1$, or there exist $a,b\in \mathbb{N}$ such that $\tq_{12}^a=q^b$. So is $\tq_{13}$. However, by Table~\ref{tab:rank3}, $\tq_{12}\tq_{13}\cdot \pm q=1$, we obtain a contradiction. Then $\ord{q_{11}}=\infty$. Applying $r_2$ to $\md$, the subdiagram of $\{1,2,3\}$ is \[\mytriangle{-\tq_{12}q_{11}}{\inv{\tq_{12}}}{-1}{\pm \inv{q}}{\pm q}{\tq_{12}\tq_{13}\cdot \pm q}.\]
  By Corollary~\ref{cor:rank3} (c), (b), we see that $\tq_{12}q_{11}=1$ and $\inv{\tq_{12}}=\pm q^m$ for some $m\in \mathbb{N}$. Then by applying Corollary~\ref{cor:rank3} (b) to the subdiagram of $\{1,3,4\}$ of $r_2(\md)$, we see a contradiction.
  
 In the second case, by Corollary~\ref{cor:rank3} (c), $q_{11}=-1$. We have $\tq_{13}=\pm \inv{q}$ regarding the subdiagram of $\{1,3,4\}$, but it contradicts to Corollary~\ref{cor:rank3} (b).

  \emph{Case 1.3.} $\md$ contains three triangles.
  Again by Corollary~\ref{cor:rank3} (c), we have $q_{11}=-1$, i.e. $\md{D}$ is of the form 
  \[\myfourgraph{q}{-1}{-1}{\tq_{12}}{\tq_{13}}{\tq_{14}}{\inv{q}}{\inv{q}}{\pm q}.\] Then  $\tq_{13}\tq_{14}\cdot \pm q=1$ by Table~\ref{tab:rank3}, but we obtain a contradiction by applying Corollary~\ref{cor:rank3} (b) to triangle subdiagrams of $\{1,2,3\}$ and $\{1,2,4\}$. 

  \emph{Case 2.} We divide the cases similarly to \emph{Case 1.}

  \emph{Case 2.1.} $\md{D}$ contains only one triangle. i.e.
  \[\myDfour{q_{11}}{q}{-1}{-1}{\tq_{12}}{q^{-2}}{q^{-2}}{q^4} \text{ or } \myDfour{q_{11}}{-1}{q}{-1}{\tq_{12}}{q^{-2}}{q^4}{q^{-2}}.\]
  In the first case, $\ord{\tq_{12}}$ must be $\infty$, then applying $r_3$  to it, we see a contradiction. In the second case, by Corollary~\ref{cor:rank3} (a), we obtain a contradiction on $\tq_{12}$.

  \emph{Case 2.2.} $\md$ contains two triangles i.e.
  \[\myTwoTriangles{q_{11}}{-1}{-1}{q}{\tq_{12}}{\tq_{13}}{q^4}{q^{-2}}{q^{-2}} \text{ or } \myTwoTriangles{q_{11}}{-1}{q}{-1}{\tq_{12}}{\tq_{13}}{q^{-2}}{q^4}{q^{-2}}.\] In the first case, by Corollary~\ref{cor:rank3} (a), there exist $a,b,a',b'\in \mathbb{N}$ such that $\tq_{12}^a=q^{2b}$, $\tq_{13}^{a'}=q^{2b'}$, then by Table~\ref{tab:rank3} it is obvious that $\tq_{12}$, $\tq_{13}$, $q^4$ cannot be labels of edges in the left triangle.
  In the second case, by Corollary~\ref{cor:rank3} (c), $q_{11}=-1$, then by Table~\ref{tab:rank3}, $\tq_{12}=q^{-4}$. By  Corollary~\ref{cor:rank3} (b) this is impossible.

  \emph{Case 2.3.} $\md$ contains three triangles. By Corollary~\ref{cor:rank3} (c),  $q_{11}=-1$,  i.e. $\mathcal{D}$ is of the form 
  \[\myfourgraph{q}{-1}{-1}{\tq_{12}}{\tq_{13}}{\tq_{14}}{q^{-2}}{q^{-2}}{q^4}.\] 
  We have $\tq_{13}\tq_{14}q^4=1$ by Table~\ref{tab:rank3}. Then we obtain a contradiction by applying Corollary~\ref{cor:rank3} (b) to triangles corresponding to $\{1,2,3\}$ and $\{1,2,4\}$.
\end{proof}

\begin{theor}\label{theor:rank4}
The set $\cA_4$ consists of the Cartan type diagrams and those displayed in Table~\ref{tab:rank4}.

\begin{longtable}{
     >{\centering\arraybackslash}p{0.6cm}
    |>{\raggedright\arraybackslash}p{\dimexpr\linewidth - 0.6cm - 3.5cm - 6\tabcolsep\relax}
    |>{\centering\arraybackslash}p{3.5cm}
    }
    \caption{Diagrams in $\cA_4$
which are not of Cartan type.\\
In each diagram, the labels generate an infinite subgroup of $\fie^\times$.\\ Each row is a Weyl equivalence class, for a fixed $\epsilon$ if $\epsilon$ appears.\\
The enumeration of the vertices and the corresponding matrix rows follows the convention in Remark~\ref{rem:vertex_enum}. The symmetric matrix belongs to the first Dynkin diagram in the row.}\label{tab:rank4}  \\
\hline 
\text{No.} & \text{Dynkin diagrams} & \text{symm.~bilinear form} \\ \hline
\endfirsthead
\hline
\text{No.} & \text{Dynkin diagrams} & \text{symm.~bilinear form} \\ \hline
\endhead
\hline
\endlastfoot
\setcounter{rownum}{0}

\stepcounter{rownum}\therownum &
 \begin{minipage}{\linewidth}
 \centering
\fourbar{-1}{\inv{q}}{q}{\inv{q}}{q}{\inv{q}}{q}
\fourbar{-1}{q}{-1}{\inv{q}}{q}{\inv q}{q}
\hspace*{0.05cm} \fourbar{q}{\inv q}{-1}{q}{-1}{\inv{q}}{q}
  \end{minipage} &  \begin{minipage}{\linewidth}\vspace{2pt}
  \centering
$\begin{pmatrix}
a+b & -a & 0 & 0 \\
-a & 2a & -a & 0 \\
0 & -a & 2a & -a \\
0 & 0 & -a & 2a
\end{pmatrix}$\\
$a,a+4b>0$
\text{(Fin)}
\end{minipage}
\\[3em] \hline

\stepcounter{rownum}\therownum &
 \begin{minipage}{\linewidth}
 \centering
\fourbar{\inv q}{q}{-1}{\inv q}{q}{\inv q}{q}
\fourbar{-1}{\inv q}{-1}{q}{-1}{\inv q}{q}
\fourbar{-1}{q}{\inv q}{q}{-1}{\inv q}{q}
\hspace*{0.11cm}\fourbar{-1}{\inv{q}}{q}{\inv q}{-1}{q}{-1}
\hspace*{0.11cm}\fourbar{-1}{\inv q}{q}{\inv q}{q}{\inv q}{-1}
\hspace*{0.11cm}\fourbar{-1}{q}{-1}{\inv q}{-1}{q}{-1}
  \end{minipage} &  \begin{minipage}{\linewidth}\vspace{2pt}
  \centering
$\begin{pmatrix}
2b & -b & 0 & 0 \\
-b & a+b & -a & 0 \\
0 & -a & 2a & -a \\
0 & 0 & -a & 2a
\end{pmatrix}$\\
$a,b>0$ \text{(Fin)}
\end{minipage}
\\[6.7em] \hline

\stepcounter{rownum}\therownum &
 \begin{minipage}{.99\linewidth}
 \centering
\fourbar{-1}{q^{-2}}{q^2}{\invv q}{q^2}{\invv q}{q}
\fourbar{-1}{q^2}{-1}{\invv q}{q^2}{\invv q}{q}
\hspace*{0.08cm}\fourbar{q^2}{\invv q}{-1}{q^2}{-1}{\invv q}{q}
\hspace*{0.41cm}\fourbar{q^2}{\invv q}{q^2}{\invv q}{-1}{q^2}{-\inv q}
  \end{minipage} &  \begin{minipage}{.99\linewidth}\vspace{2pt}
  \centering
$\begin{pmatrix}
a+b & -a & 0 & 0 \\
-a & 2a & -a & 0 \\
0 & -a & 2a & -a \\
0 & 0 & -a & a
\end{pmatrix}$\\
$a,b>0$ \text{(Fin)}
\end{minipage}
\\[4.7em] \hline

\stepcounter{rownum}\therownum &
 \begin{minipage}{.99\linewidth}
 \centering
\fourbar{\invv q}{q^2}{-1}{\invv q}{q^2}{\invv q}{q}
\fourbar{-1}{\invv q}{-1}{q^2}{-1}{\invv q}{q}
\fourbar{-1}{q^2}{\invv q}{q^2}{-1}{\invv q}{q}
\hspace*{0.35cm}\fourbar{-1}{\invv q}{q^2}{\invv q}{-1}{q^2}{-\inv q}
\hspace*{0.37cm}\fourbar{-1}{q^2}{-1}{\invv q}{-1}{q^2}{-\inv q}
\hspace*{0.43cm}\fourbar{q^2}{\invv q}{-1}{q^2}{\invv q}{q^2}{-\inv q}
  \end{minipage} &  \begin{minipage}{.99\linewidth}\vspace{2pt}
  \centering
$\begin{pmatrix}
2b & -b & 0 & 0 \\
-b & a+b & -a & 0 \\
0 & -a & 2a & -a \\
0 & 0 & -a & a
\end{pmatrix}$\\
$a,b>0$ \text{(Fin)}
\end{minipage}
\\[7em] \hline

\stepcounter{rownum}\therownum &
 \begin{minipage}{.99\linewidth}
 \centering
\mysquare{-1}{-1}{q}{q}{q}{\inv{q}}{\inv{q}}{\inv{q}}

  \end{minipage} &  \begin{minipage}{.99\linewidth}\vspace{2pt}
  \centering
$\begin{pmatrix}
a+b & -b & -a & 0 \\
-b & a+b & 0 & -a \\
-a & 0 & 2a & -a \\
0 & -a & -a & 2a
\end{pmatrix}$\\
$a,a+3b>0$ \text{(Aff)}
\end{minipage}
\\[3em] \hline

\stepcounter{rownum}\therownum &
 \begin{minipage}{.99\linewidth}
 \centering
\mysquare{-1}{q}{\inv{q}}{-1}{\inv{q}}{\inv{q}}{q}{q}
\mysquare{-1}{-1}{-1}{-1}{q}{\inv{q}}{q}{\inv{q}}
  \end{minipage} &  \begin{minipage}{.99\linewidth}\vspace{2pt}
  \centering
$\begin{pmatrix}
a+b & -a & -b & 0 \\
-a & 2a & 0 & -a \\
-b & 0 & 2b & -b \\
0 & -a & -b & a+b
\end{pmatrix}$\\
$a,b>0$ \text{(Aff)}
\end{minipage}
\\[3em] \hline

\stepcounter{rownum}\therownum &
 \begin{minipage}{.99\linewidth}
 \centering
\fourbar{\epsilon q}{q^{-2}}{-1}{q^2}{-1}{q^{-2}}{q}
 \hspace*{-0.4cm}\fourbar{ -\epsilon \inv{q}}{q^2}{-1}{q^{-2}}{q^2}{q^{-2}}{q}
 \hspace*{0.24cm}\fourbar{\epsilon  q}{q^{-2}}{q^2}{q^{-2}}{-1}{q^{2}}{-\inv{q}}\\ $\epsilon \in \{1,-1\}$
  \end{minipage} &  \begin{minipage}{.99\linewidth}\vspace{2pt}
  \centering
$\begin{pmatrix}
a & -a & 0 & 0 \\
-a & a+b & -b & 0 \\
0 & -b & a+b & -a \\
0 & 0 & -a & a
\end{pmatrix}$\\
$a,b>0$ \text{(Aff)}
\end{minipage}
\\[4em] \hline

\stepcounter{rownum}\therownum &
 \begin{minipage}{.99\linewidth}
 \centering
\fourbar{-1}{\inv q}{q}{\inv q}{q}{\invv q}{q^2}
\fourbar{-1}{q}{-1}{\inv q}{q}{\invv q}{q^2}
\hspace*{0.18cm}\fourbar{q}{\inv{q}}{-1}{q}{-1}{\invv q}{q^2}
\myDfour{q}{q}{-1}{-1}{\inv q}{\inv q}{\inv q}{q^2}

  \end{minipage} &  \begin{minipage}{.99\linewidth}\vspace{2pt}
  \centering
$\begin{pmatrix}
a+b & -a & 0 & 0 \\
-a & 2a & -a & 0 \\
0 & -a & 2a & -2a \\
0 & 0 & -2a & 4a
\end{pmatrix}$\\
$a,b>0$ \text{(Fin)}
\end{minipage}
\\[4.7em] \hline

\stepcounter{rownum}\therownum &
 \begin{minipage}{.99\linewidth}
 \centering
\fourbar{q^2}{\invv q}{q^2}{\invv q}{q}{\inv q}{-1}
\fourbar{q^2}{\invv q}{q^2}{\invv q}{-1}{q}{-1}
\myDfour{q^2}{-1}{-1}{q}{\invv q}{q^2}{\inv q}{\inv q}
\myDfour{q^2}{-1}{-1}{-1}{\invv q}{q^2}{q}{q^{-3}}
\fourbar{q^2}{\invv q}{q^2}{\invv q}{-1}{q^3}{q^{-3}}
\fourbar{q^2}{\invv q}{q}{\inv q}{-1}{q^3}{q^{-3}}
  \end{minipage} &  \begin{minipage}{.99\linewidth}\vspace{2pt}
  \centering
$\begin{pmatrix}
4a & -2a & 0 & 0 \\
-2a & 4a & -2a & 0 \\
0 & -2a & 2a & -a \\
0 & 0 & -a & a+b
\end{pmatrix}$\\
$2b>a>0$ \text{(Fin)}
\end{minipage}
\\[7.5em] \hline

\stepcounter{rownum}\therownum &
 \begin{minipage}{.99\linewidth}
 \centering
\fourbar{\inv q}{q}{-1}{\inv q}{q}{\invv q}{q^2}
\fourbar{-1}{\inv q}{-1}{q}{-1}{\invv q}{q^2}
\fourbar{-1}{q}{\inv q}{q}{-1}{\invv q}{q^2}

\myDfour{-1}{q}{-1}{-1}{\inv q}{\inv q}{\inv q}{q^2}
\myDfour{-1}{-1}{-1}{-1}{q}{\inv q}{\inv q}{q^2}

\myDfour{q}{-1}{\inv q}{\inv q}{\inv q}{q}{q}{1}
  \end{minipage} &  \begin{minipage}{.99\linewidth}\vspace{2pt}
  \centering
$\begin{pmatrix}
2b & -b & 0 & 0 \\
-b & a+b & -a & 0 \\
0 & -a & 2a & -2a \\
0 & 0 & -2a & 4a
\end{pmatrix}$\\
$a,b>0$ \text{(Fin)}
\end{minipage}
\\[7em] \hline

\stepcounter{rownum}\therownum &
 \begin{minipage}{.99\linewidth}
 \centering
\fourbar{q}{\inv q}{q}{\inv q}{-1}{q^2}{\invv q}\\
\myDfour{q}{-1}{-1}{-1}{\inv q}{q}{q}{\invv q}
\myDfour{-1}{-1}{q}{q}{q}{\inv q}{\inv q}{1}
\myDfour{-1}{q}{q}{q}{\inv q}{\inv q}{\inv q}{1}
  \end{minipage} &  \begin{minipage}{.99\linewidth}\vspace{2pt}
  \centering
$\begin{pmatrix}
2a & -a & 0 & 0 \\
-a & 2a & -a & 0 \\
0 & -a & a+b & -2b \\
0 & 0 & -2b & 4b
\end{pmatrix}$\\
$a,b>0$ \text{(Fin)}
\end{minipage}
\\[6em] \hline

\stepcounter{rownum}\therownum &
 \begin{minipage}{.99\linewidth}
 \centering
\fourbar{q}{\inv q}{q}{\inv q}{-1}{-q}{-\inv q}
\myDfour{q}{-1}{-1}{-1}{\inv q}{q}{-1}{-\inv q}
\myDfour{-\inv q}{-1}{-1}{-1}{-q}{-\inv q}{-1}{q}
\fourbar{q}{\inv q}{-1}{-1}{-1}{-q}{-\inv q}
\hspace*{-0.55cm}\fourbar{-\inv q}{-q}{-\inv q}{-q}{-1}{\inv q}{q}
  \end{minipage} &  \begin{minipage}{.99\linewidth}\vspace{2pt}
  \centering
$\begin{pmatrix}
6a & -3a & 0 & 0 \\
-3a & 6a & -3a & 0 \\
0 & -3a & 2(a+b) & -3b \\
0 & 0 & -3b & 6b
\end{pmatrix}$\\
$a,b>0$ \text{(Fin)}
\end{minipage}
\\[6em] \hline

\stepcounter{rownum}\therownum &
 \begin{minipage}{0.99\linewidth}\centering
    \fourbar{q}{q^{-2}}{-1}{q^2}{-1}{q^{-4}}{q^4}
    \hspace*{-0.33cm}\fourbar{-\inv{q}}{q^2}{-1}{q^{-2}}{q^2}{q^{-4}}{q^4}\\
    \myDfour{q}{q^2}{-1}{-1}{q^{-2}}{q^{-2}}{q^{-2}}{q^4}
  \end{minipage} &  \begin{minipage}{.99\linewidth}\vspace{2pt}
  \centering
$\begin{pmatrix}
a & -a & 0 & 0 \\
-a & a+b & -b & 0 \\
0 & -b & a+b & -2a \\
0 & 0 & -2a & 4a
\end{pmatrix}$\\
$a,b>0$ \text{(Aff)}
\end{minipage}
\\[4em] \hline

\stepcounter{rownum}\therownum &
 \begin{minipage}{0.99\linewidth}\centering
\myDfour{q^2}{q}{-1}{-1}{q^{-2}}{\inv{q}}{\inv{q}}{q^2}\\
    \fourbar{q^2}{q^{-2}}{-1}{q}{-1}{q^{-2}}{q^2}
  \end{minipage} &  \begin{minipage}{.99\linewidth}\vspace{2pt}
  \centering
$\begin{pmatrix}
4a & -2a & 0 & 0 \\
-2a & 2a & -a & -a \\
0 & -a & a+b & a-b \\
0 & -a & a-b & a+b
\end{pmatrix}$\\
$a,b>0$ \text{(Aff)}
\end{minipage}
\\[3.5em] \hline

\stepcounter{rownum}\therownum &
 \begin{minipage}{0.99\linewidth}\centering
    \fourbar{q^2}{q^{-2}}{\epsilon q}{\epsilon \inv{q}}{-1}{\epsilon q^2}{\epsilon q^{-2}} $\epsilon\in \{1,-1\}$\\
 \myTwoTriangles{\epsilon q}{-1}{-1}{q}{\epsilon \inv{q}}{\epsilon\inv{q}}{q^2}{\inv{q}}{\inv{q}}
    \myDfour{q^2}{-1}{-1}{-1}{q^{-2}}{\epsilon q}{q}{\epsilon q^{-2}}
  \end{minipage} &  \begin{minipage}{.99\linewidth}\vspace{2pt}
  \centering
$\begin{pmatrix}
4a & -2a & 0 & 0 \\
-2a & 2a & -a & 0 \\
0 & -a & a+b & -2b \\
0 & 0 & -2b & 4b
\end{pmatrix}$\\
$a,b>0$ \text{(Aff)}
\end{minipage}
\\[4.5em] \hline

\stepcounter{rownum}\therownum &
 \begin{minipage}{0.99\linewidth}\centering
     \hspace*{0.32cm}\fourbar{q^3}{q^{-3}}{q^3}{q^{-3}}{-1}{q^2}{-q^{-1}} 
    \fourbar{q^{-4}}{q^{4}}{-1}{q^{-3}}{q^3}{q^{-3}}{q^3} 
    \fourbar{q^{-4}}{q^4}{-1}{\inv{q}}{q}{q^{-3}}{q^3}
    \\
\myDfour{q^3}{-1}{-1}{q}{q^{-3}}{q^3}{\inv{q}}{q^{-2}}
        \myDfour{q^3}{-1}{-1}{-1}{q^{-3}}{q}{q^{3}}{q^{-4}}
  \end{minipage} &  \begin{minipage}{.99\linewidth}\vspace{2pt}
  \centering
$\begin{pmatrix}
6a & -3a & 0 & 0 \\
-3a & 6a & -3a & 0 \\
0 & -3a & 2a+b & -b \\
0 & 0 & -b & b
\end{pmatrix}$
\\
$a,b>0$ \text{(Aff)}
\end{minipage}
\\[6em] \hline

\stepcounter{rownum}\therownum &
 \begin{minipage}{0.99\linewidth}\centering
      \fourbar{q}{q^{-2}}{q^2}{q^{-2}}{-1}{q^4}{q^{-4}}\\
\myDfour{q}{-1}{-1}{-1}{q^{-2}}{q^2}{q^2}{q^{-4}}
       \myDfour{-q^{-1}}{-1}{q^2}{q^2}{q^{2}}{q^{-2}}{q^{-2}}{1}
  \end{minipage} &  \begin{minipage}{.99\linewidth}\vspace{2pt}
  \centering
$\begin{pmatrix}
a & -a & 0 & 0 \\
-a & 2a & -a & 0 \\
0 & -a & a+b & -2b \\
0 & 0 & -2b & 4b
\end{pmatrix}$\\
$a,b>0$ \text{(Aff)}
\end{minipage}
\\[3.5em] \hline

\stepcounter{rownum}\therownum &
 \begin{minipage}{0.99\linewidth}
\begin{minipage}{0.5\linewidth}
\myfourgraph{-1}{-1}{-1}{r}{\epsilon t}{\epsilon s}{s}{t}{\epsilon r}   
\end{minipage}
\begin{minipage}{0.39\linewidth}
  \myDfour{r}{-1}{s}{t}{\inv{r}}{\inv{s}}{\inv{t}}{1}\\ $rst=\epsilon$\\ $\epsilon\in \{1,-1\}$\\
    $r,s,t,\epsilon r,\epsilon s,\epsilon t\neq 1$  
\end{minipage}
  \end{minipage} &  \begin{minipage}{.99\linewidth}\vspace{2pt}
  \centering
$\begin{pmatrix}
3a & -a & -a & -a \\
-a & 3a & -a & -a \\
-a & -a & 3a & -a \\
-a & -a & -a & 3a \\
\end{pmatrix}$\\
$a>0$ \text{(Aff)}
\end{minipage}
\\[3.5em] \hline

\stepcounter{rownum}\therownum &
 \begin{minipage}{0.99\linewidth}
 \centering
 \myDfour{q^{-1}}{-1}{q}{-1}{q}{\inv{q}}{-1}{1}\\
 \myTwoTriangles{-1}{-1}{-1}{-1}{\inv{q}}{-q}{-1}{q}{-\inv{q}}
 \mysquare{-1}{-q}{\inv{q}}{-1}{-\inv{q}}{-\inv{q}}{q}{q}
  \end{minipage} &  \begin{minipage}{.99\linewidth}\vspace{2pt}
  \centering
$\begin{pmatrix}
2a & -a & 0 & 0 \\
-a & a+b & -a & -2b \\
0 & -a & 2a & 0 \\
0 & -2b & 0 & 4b
\end{pmatrix}$\\
$a,b>0$ \text{(Aff)}
\end{minipage}
\\[3.5em] \hline

\end{longtable}
\end{theor}

\begin{proof} It is straightforward to check that all diagrams in Table~\ref{tab:rank4} admit all reflections. Let $\md$ be a non-Cartan type diagram in $\cA_4$.
Note that if $\md'$ contains no triangle diagrams for any $\md'$ Weyl equivalent to $\md$, then $\md$ has been considered in Proposition~\ref{propo:rank4bar}, i.e., No.~1-7, Table~\ref{tab:rank4}.
 We remain to consider the case that $\md$ has at least one triangle subdiagram.
By Proposition~\ref{propo:rank4triangle}, we only need to consider extensions of  the following three diagrams:
\[
\mytriangle{q}{\inv{q}}{-1}{q^2}{-1}{\inv{q}},
 \mytriangle{q}{\inv{q}}{-1}{q^3}{-1}{q^{-2}},
 \mytriangle{-1}{q}{-1}{r}{-1}{s}, \ord{q}=\infty \text{ and } qrs=1.\] We denote them by \emph{Case 1, 2, 3}, respectively.

 \emph{Case 1.} We divide Case 1 baesd on the numbers of triangles in $\md$.

 \emph{Case 1.1.} $\md$ has only one triangle. At first we look at the case that \[\myDfour{q_{11}}{-1}{-1}{q}{\tq_{12}}{q^2}{\inv{q}}{\inv{q}}.\] By Table~\ref{tab:rank3}, the solutions of $(q_{11},\tq_{12})$ are $(q^r,q^{-r})$, where $r=2,4,6$. When $r=2$, $\md$ belongs to No.~9, Table~\ref{tab:rank4}. When $r=4,6$, apply $r_2$ to $\md$, we get a subdiagram \paththree{q^2}{-1}{-1}{q^{2-r}}{q^{-1-r}}, contradicts to Corollary~\ref{cor:rank3} (a). 
 
 The other possibility is \[\myDfour{q_{11}}{q}{-1}{-1}{\tq_{12}}{\inv{q}}{\inv{q}}{q^2}. \]In this case, the solutions of $(q_{11},\tq_{12})$ are $(-1,\inv{q})$, $(s,\inv{q})$ where $s^2=q$, $(q^r,q^{-r})$ for $r=1,2,3$. When $(q_{11},\tq_{12})=(-1,\inv{q})$, $\md$ belongs to No.~10, Table~\ref{tab:rank4}.
  When $(q_{11},\tq_{12})=(s,\inv{q})$, $\md$ is in No.~13, Table~\ref{tab:rank4}. When $(q_{11},\tq_{12})=(q^r,q^{-r})$ for $r=1$, $\md$ belongs to No.~8, Table~\ref{tab:rank4}. When $r=2$, $\md$ is in No.~14 in Table~\ref{tab:rank4}. When $r=3$, i.e. $\md$ is
  \[\myDfour{q^{3}}{q}{-1}{-1}{q^{-3}}{\inv{q}}{\inv{q}}{q^2},\] by applying $r_1r_2r_3$ to it, we see it does not admit all reflections.

 \emph{Case 1.2.} $\md$ contains two triangles. Then $\md$ is of the form\[ \myTwoTriangles{q_{11}}{-1}{-1}{q}{\tq_{12}}{\tq_{13}}{q^2}{\inv{q}}{\inv{q}}\text{ or } 
 \myTwoTriangles{q_{11}}{-1}{q}{-1}{\tq_{12}}{\tq_{13}}{\inv{q}}{q^2}{\inv{q}}.\]

 In the first case, by Corollary~\ref{cor:rank3} (a)
  $\ord{q_{11}}=\infty$. 
  By Proposition~\ref{propo:rank4triangle} and Corollary~\ref{cor:rank3} (a), the only solution for $(\tq_{12},q_{11},\tq_{13})$ is $(\pm q^{-1},\pm q, \pm q^{-1})$, which is
   No.~15, Table~\ref{tab:rank4}. 
In the second case, by Corollary~\ref{cor:rank3} (c),  $q_{11}=-1$, $\tq_{12}=q^{-2}$, but this is impossible by Corollary~\ref{cor:rank3} (b).

 \emph{Case 1.3.} $\md$ contains three triangles. By Corollary~\ref{cor:rank3} (c), $\ord{q_{11}}<\infty$ and hence $q_{11}=-1$, then by Corollary~\ref{cor:rank3} (b) we obtain that the product of the labels of the three edges of the triangle subdiagram whose labels of vertices are all $-1$ is not $1$, a contradiction.

 \emph{Case 2.} Again, we divide Case 2 based on the numbers of triangles in $\md$.

 \emph{Case 2.1.} $\md{D}$ has only one triangle. We have the following possibilities.\[
 \myDfour{q_{11}}{-1}{-1}{q}{\tq_{12}}{q^3}{\inv{q}}{q^{-2}},
 \myDfour{q_{11}}{-1}{q}{-1}{\tq_{12}}{q^{-2}}{q^3}{\inv{q}},
 \myDfour{q_{11}}{q}{-1}{-1}{\tq_{12}}{\inv{q}}{q^{-2}}{q^{3}}.\]

 In the first case, by Corollary~\ref{cor:rank3} (a), we must have $q_{11}\tq_{12}=1$. Then by Table~\ref{tab:rank3}, the solutions of  $(q_{11},\tq_{12})$ are $(q^{3r},q^{-3r})$, for $r\in \{1,2,3\}$. By applying $r_2$ and consider the subdiagram of $\{1,3,4\}$, we see that only $(q^3,q^{-3})$ works. In this case, $\md$ is in No.~16, Table~\ref{tab:rank4}. 
In the second case, by Corollary~\ref{cor:rank3} (a), it is impossible.
In the third case, it is also impossible by applying $r_4$ to $\md$.

 \emph{Case 2.2 and 2.3.} $\md$ has two or three triangles. Similar to \emph{Case 1.2 and 1.3}, they are impossible.

 \emph{Case 3.} Similarly \emph{Case 3} is also divided by three subcases.

 \emph{Case 3.1.} $\md$ has only one triangle, i.e. $\md$ has the following form \[\myDfour{q_{11}}{-1}{-1}{-1}{\tq_{12}}{r}{s}{\inv{(rs)}}.\]
 Without loss of generality we assume that $\ord r=\infty$. By Table~\ref{tab:rank3}, $(q_{11},\tq_{12})$ can be $(r^n,r^{-n})$ for $n=1,2,3$, and $(u,\inv{r})$ where $u^2=r$, and $(-1,r^{-1})$. 

 \emph{Case 3.1.1.} At first we discuss the case that $(q_{11},\tq_{12})=(r^n,r^{-n})$ for $n=1,2,3$. Assume that $\ord s<\infty$, then $s$ can only be $-1$ by Table~\ref{tab:rank3}. Then apply $r_2$ to $\md$ and consider the subdiagram of $\{1,3,4\}$, it is easy to see that $n$ can only be $1$, i.e. $\md$ is in No.~12, Table~\ref{tab:rank4}.
 
 Then we consider the case that $\ord s=\infty$. 
 When $n=1$, for the same reason we have $r=s$, or $r=s^2$, $r=s^3$, we present the three diagrams by $s$ as follows: \[\myDfour{s}{-1}{-1}{-1}{\inv{s}}{s}{s}{s^{-2}}, \myDfour{s^2}{-1}{-1}{-1}{s^{-2}}{s^2}{s}{s^{-3}}, 
 \myDfour{s^{3}}{-1}{-1}{-1}{s^{-3}}{s^3}{s}{s^{-4}}.\] The first two diagrams belong to No.~11 and No.~9, Table~\ref{tab:rank4}, respectively. The last one is in No.~16, Table~\ref{tab:rank4}.

 When $n=2$, we have the following possibilities: $s=r^2$, $s^2=r^2$ i.e. $s=\pm r$, and $s^3=r^2$. If $s=r^2$, $\md$ belongs to No.~9, Table~\ref{tab:rank4}.
  If $s=\pm r$, $\md$ is in No.~15 in Table~\ref{tab:rank4}.
If $s^3=r^2$, apply $r_2$ to $\md$ and look at the subdiagram corresponding to $\{1,3,4\}$, by Corollary~\ref{cor:rank3} (a), we obtain that it is impossible.

 When $n=3$, we have the following three possibilities: $s=r^3$, $s^2=r^3$ and $s^3=r^3$. If $s=r^3$,  $\md$ has appeared before. When $s^2=r^3$ and $s^3=r^3$, apply $r_2$ to $\md$ and consider the subdiagram corresponding to $\{1,3,4\}$, by Corollary~\ref{cor:rank3} (a), we obtain that they are impossible.

 \emph{Case 3.1.2.} We then discuss the cases $(q_{11},\tq_{12})=(u,r^{-1}),u^2=r$ and $(-1,r^{-1})$. When $(q_{11},\tq_{12})=(u,r^{-1})$, $\ord s$ must be $\infty$, hence $s=r$ by Table~\ref{tab:rank3}. In this case, $\md$ is in No.~17, Table~\ref{tab:rank4}.  When $(q_{11},\tq_{12})=(-1,r^{-1})$, again by Table~\ref{tab:rank3}, $s=r$. In this case, $\md$ belongs to No.~10, Table~\ref{tab:rank4}.

 \emph{Case 3.2.} $\md$ has two triangles. $\md$ has the form \[\myTwoTriangles{q_{11}}{-1}{-1}{-1}{\tq_{12}}{\tq_{13}}{q}{r}{s}, qrs=1.\] Without loss of generality, we assume that $\ord r=\infty$.
 We claim that $\ord {q_{11}}<\infty$.
 If not, the left triangle must be one of the first two triangles in the first paragraph of this proof, and $\ord q=\infty$. If $\ord s=\infty$, by Corollary~\ref{cor:rank3} (a), we have $$\tq_{12}^aq^b=1,\tq_{12}^cr^d=1,\tq_{13}^{a'}q^{b'}=1,\tq_{13}^{c'}s^{d'}=1,\text{ for }a,b,c,d,a',b',c',d'\in \mathbb{N}.$$ Then we have $q^{bc}=r^{da},q^{b'c'}=s^{d'a'}$, i.e., $q^{bcd'a'+b'c'da}=(rs)^{dad'a'}$. Since $qrs=1$, it contradicts to $\ord q=\infty.$ If $\ord s<\infty$, then $s=-1$ by Table~\ref{tab:rank3}, and thus $qr=-1$. Then by Corollary~\ref{cor:rank3} (a), we see a contradiction on $\tq_{12}$.
 Hence $\ord{q_{11}}<\infty$. By Lemma~\ref{lemma:D0}, the left triangle is in Table~\ref{tab:rank3}, thus $q_{11}=-1$.  Then $\tq_{12}=\inv{r}$, hence $\tq_{13}=\inv{q}r$, i.e. $\md$ is \[\myTwoTriangles{-1}{-1}{-1}{-1}{\inv{r}}{\inv{q}r}{q}{r}{\inv{(qr)}}.\] 
 Since $\ord r=\infty$, it is impossible that $\ord{q^{-1}r}<\infty$ and $\ord{\inv{(qr)}}<\infty$ hold at the same time. 
 Then we must have $q^{-1}r\cdot \inv{(qr)}=1$, which means that $q=-1$, i.e., $\md$ is in No.~19, Table~\ref{tab:rank4}.

 \emph{Case 3.3.} $\md$ has three triangles. Note that $\ord{q_{11}}<\infty$, since otherwise, by Corollary~\ref{cor:rank3} (b), we would get a triangle diagram whose labels of vertices are all $-1$ and labels of edges are all of them form $\pm q_{11}^m,\ m\in \mathbb{N}$, a contradiction.
 Then without loss of generality, we assume that $\md$ has the form \[\myfourgraph{-1}{-1}{-1}{q}{\inv{(qr)}}{\inv{(qs)}}{r}
 {s}{\inv{(rs)}},\] and $\ord r=\ord s=\infty$. Obviously at least one of $\inv{(qr)},\inv{(qs)},\inv{(rs)}$ has infinite order. Then $\inv{(qr)}\cdot \inv{(qs)}\cdot \inv{(rs)}=1$, which implies that $(qrs)^2=1$, i.e., $\md$ is No.~18, Table~\ref{tab:rank4}.
\end{proof}

\begin{remar}
  The Nichols algebras of the object in No.~18, Table~\ref{tab:rank4} for $\epsilon=1$ include the positive part of quantum affine superalgebra $\text{D}^{(1)}(2,1;x)$, whose Drinfeld second realization was studied in \cite{HSTY08}.
  When $\epsilon=-1$, similar to the case of the second diagram in No.~7, Table~\ref{tab:rank3}, the subalgebra of the corresponding Nichols algebra generated by all the imaginary root vectors can be noncommutative.
\end{remar}

Then we introduce several technical lemmas which will be very useful for the classification in general cases. 

\begin{lemma}\label{lemma:localinformation}
Assume that $\md \in \cA_n$ for $n\ge 4$. Then the following holds.

\begin{description}
    \item[(a)] Assume that  $\md_0$ is a connected subdiagram of $\md$ and all the parameters of $\md_0$ are roots of unity, then the maximal rank of $\md_0$ is 2.

    \item[(b)] Assume that the following structure 
\[
\begin{tikzpicture}[scale=0.4, node distance=3pt]   % 放大图形，设定标签与线的间距
    \def\rad{6pt}          % 空心圆半径
    \def\len{2.5cm}        % 每条边的长度

    \coordinate (center) at (0,0);

    % 画空心圆点
    \draw (center) circle[radius=\rad];

    % 三条边：从圆周开始，到指定长度结束
    % 使用 auto 自动将标签放在线条左侧（外侧），位于中点，且与线保持 3pt 距离
    \draw (center) ++(0:\rad) -- (0:\len) 
        node[midway, auto] {$t$};
    \draw (center) ++(120:\rad) -- (120:\len) 
        node[midway, auto] {$r$};
    \draw (center) ++(240:\rad) -- (240:\len) 
        node[midway, auto] {$s$};

    % 中心标签 -1：放在圆正上方，贴近但不在圆内，也不碰边
    \node[above=4pt,xshift=1mm] at (center) {$-1$};
\end{tikzpicture}
\]
appears in $\md$, then $\exists\ a,b,c\in \mathbb{N}$ such that $r^as^bt^c=1$.

  \item[(c)] Assume that $n=4$ and $\md$ is a path. Assume that $\md$ contains a subdiagram \paththree{q}{-1}{r}{\inv{q}}{\inv{r}}, $\ord q=\ord r=\infty$, then there exist $a,b\in \mathbb{N}$ such that $q^ar^b=1$.

  \item[(d)] If $\md$ is of the following form, then $\md\notin \cA_4$.
  \[\begin{tikzpicture}[scale=0.6]
        % 等边三角形坐标（边长 = 2，右侧边垂直）
        \coordinate (v1)   at (-3.8, 0);
        \coordinate (v2)   at (-1.732, 0);   % 左顶点
        \coordinate (v3)    at (0, 1);        % 右上顶点
        \coordinate (v4) at (0, -1);       % 右下顶点

        % 绘制左-上边和左-下边（总是绘制），标签自动加 $。
        \draw (v2) -- node[midway, above left, yshift=3pt,xshift=7pt] {$\tq_{23}$} (v3);
        \draw (v2) -- node[midway, below left,xshift=5pt] {$\inv{q}$} (v4);       
            \draw (v1) -- node[midway, above] {$q$} (v2);

        % 绘制三个空心圆顶点，标签放在圆圈外侧，自动加 $。
        \node[circle, draw, fill=white, inner sep=2pt, 
              label=above:{$-1$}] at (v1)   {};
        \node[circle, draw, fill=white, inner sep=2pt, 
              label=above:{$-1$}] at (v2)   {};
        \node[circle, draw, fill=white, inner sep=2pt, 
              label=right:{$q_{33}$}] at (v3)    {};
        \node[circle, draw, fill=white, inner sep=2pt, 
              label=right:{$-1$}] at (v4) {};
    \end{tikzpicture},\ \ord q=\infty.\]
\end{description}
\end{lemma}
\begin{proof}
First, we prove (a). By Table~\ref{tab:rank4}, the rank of $\md_0$ can be 2. Then we assume that the rank of $\md_0$ is at least 3. Since $\md$ is semi-generic and connected, we can get a connected rank $4$ semi-generic subdiagram which contain a rank $3$ connected subdiagram whose parameters are all roots of 1.
However by Table~\ref{tab:rank4}, this is impossible.

For (b), by (a), the subdiagram of these four vertices must be in $\cA_4$. Then (b) follows from  Table~\ref{tab:rank4} directly.

(c) and (d) follow from checking Table~\ref{tab:rank4} directly.
\end{proof}

%\begin{lemma}
 % Let $\md_0$ be a semi-generic  diagram of the form \threebar{q}{\inv{q}}{-1}{\inv{r}}{r}, where for any $a,b\in \mathbb{N}$, $q^ar^b\neq 1$, then $\md_0$ can be extended to a rank 4 connected semi-generic diagram $\md$ admitting all reflections if any only if $\md$ is the one of the following diagrams:
 % \begin{description}
      %\item[(1)] \myDfour{q^{2}}{-1}{-1}{q}{q^{-2}}{q^2}{\inv{q}}{\inv{q}} or 
      %\myDfour{q^{2}}{-1}{-1}{-1}{q^{-2}}{q^2}{q}{q^{-3}}, both of them are from No.~9 in Table Fin4.
      %\item[(2)] \myDfour{q}{-1}{\inv{q}}{\inv{q}}{\inv{q}}{\inv{q}}{\inv{q}}{1},  No.~12 in Table Fin4.
      %\item[(3)] \myDfour{q}{-1}{-1}{-1}{\inv{q}}{q}{-1}{-\inv{q}}, and \fourbar{q}{\inv{q}}{-1}{-1}{-1}{-q}{-\inv{q}}, both of them are from No.~14 in Table Fin4.
 % \end{description}

  %\begin{proof}
   %By checking the classification of rank 4 directly.   
  %\end{proof}

%\end{lemma}

\section{Rank 5 semi-generic Dynkin diagrams admitting all reflections}

In this section we aim to determine $\cA_5$. Again, we proceed with the classification based on the maximal number of triangle subdiagrams of representatives.

\subsection{Weyl equivalence classes where no diagrams have triangle subdiagrams}
In this subsection we aim to classify Weyl equivalence classes where no diagrams have triangle subdiagrams. We use the terminology \textit{simple chain} (see also Section~\ref{sec:semigeneric}) and the  notation $C(d,q;i_1,\cdots,i_j)$ introduced in \cite{Hec09}.
Moreover, we provide the classification for general ranks. 
 
\begin{propo}\label{propo:allranknotriangle}
Assume that $\md\in \cA_d,\ d\ge 4$ and is not of Cartan type.
Assume that $\md'$ contains no triangle subdiagrams for any $\md'$ Weyl equivalent to $\md$. Then $\md$ is Weyl equivalent to the following diagrams. 
\begin{description}
    \item[(1)] \mycapsule{$C(d,q;1,2,\cdots,j)$}, $1\le j\le \frac{d+1}{2}$.

    \item[(2)]
    \myBcapsule{$C(d-1,q^2;1,2,\cdots,j)$}{q^{-2}}{q}, $1\le j \le \frac{d}{2}$.
    
    \item[(3)] \myring{C(d-1,q;1,2,$\cdots, j$)},  $1\le j \le \frac{d}{2}$.

    \item[(4)] \myaffcapsule{\pm \inv{q}}{q^{2}}{C(d-2,$q^2$;1,2,$\cdots,j$)}{q^{-2}}{q}, $1\le j\le \frac{d-1}{2}$.
\end{description}
\end{propo}

\begin{proof}
 Obviously $\md$ is an extension of a rank $d-1$ subdiagram satisfying the same properties.
 Then we prove by induction on $d$. The case of $d=4$ is Proposition~\ref{propo:rank4bar}. Assume that the proposition holds for $d\le k$, we consider the case that $d=k+1$.
We consider all possible extensions of rank $k$ subdiagram $\md_0$, which is in (1), (2), (3), (4). Note that at least two vertices of diagrams in (3) have label $-1$. Then by induction hypothesis, diagrams in (3) are not extendable in the setting of this proposition, since otherwise we would get a proper non-Cartan type subdiagram with a vertex connected by at least three vertices, a contradiction.

We consider the case that $\md_0$ is in (1), (2), (4). We claim that the extra vertex can only be connected with the leftmost or the rightmost vertex of $\md_0$. Note that $-1$ can appear as the label of any vertex in a simple chain, up to Weyl equivalence, then by induction hypothesis the claim holds.
Then it is easy to see that (4) is not extendable in the setting of this proposition.  
 Thus we only need to  consider extensions of diagrams in (1), (2).

 Assume that $\md$ is a path. If $\md_0$ is  \mycapsule{$C(k,q;1,2,\cdots,j)$}, $1\le j\le \frac{k+1}{2}$, by induction hypothesis, either $\md$ is still a simple chain, i.e. in (1), or a diagram in (2). If $\md_0$ is \myBcapsule{$C(k-1,q^2;1,2,\cdots,j)$}{q^{-2}}{q}, $1\le j \le \frac{k}{2}$, then the extra vertex can only be connected with the leftmost vertex. Then by induction hypothesis, either $\md$ is in still in (2), or $\md$ is in (4).

 If $\md$ is a circle, then it is an extension of (1), the only possibility is (3).
\end{proof}

\subsection{Weyl equivalence classes where triangle subdiagrams appear}

At first we obtain that in this setting, triangle subdiagrams must appear in Table~\ref{tab:rank3} by the following proposition.

\begin{propo}\label{propo:onlyconsidertriangle}
Let $\md\in \cA_n$ with $n\ge 4$ be not of Cartan type. If $\md$ has a triangle subdiagram $\md_0$, then $\md_0$ is in Table~\ref{tab:rank3}.
\end{propo}

\begin{proof}
We prove the claim by induction. When $n=4$, it is solved in Lemma~\ref{lemma:D0}. Assume that the proposition holds for $n\le k$, we consider the case that $n=k+1$.
   Assume that $\md_0$ is not in Table~\ref{tab:rank3}, then either all the parameters of $\md_0$ have finite order, or all the parameters of $\md_0$ have infinite order. By Lemma~\ref{lemma:localinformation} (a), all parameters of $\md_0$ must have infinite order. 
   Note that $\md$ must be a triangle with a path, and the label of the vertex farthest from the triangle has finite order, since otherwise, we would get a non-Cartan type diagram in $\cA_{m}$, $m\le k$ with $\md_0$ as a subdiagram, contradicts to the induction hypothesis. 
   Then we get a contradiction by applying the reflection at that vertex to $\md$.
\end{proof}

\begin{defin}
Let $\md\in \cA_n$. We say that $\md$ is extendable if there exists a non-Cartan type diagram $\bar{\md}\in \cA_{n+1}$ such that $\md$ is a subdiagram of $\bar{\md}$. 
\end{defin}

\begin{remar}
 The extendability relies on concrete parameters. For brevity, in this paper, if we say a diagram is not extendable, it means that for all the parameters satisfying the restrictions of this diagram, the non-extendability holds.   
\end{remar}

\begin{lemma}\label{lemma:tetrahedronnotext}
Diagrams in No.~18, Table~\ref{tab:rank4} are not extendable. 
\end{lemma}
\begin{proof}
 We consider the case that $rst=1$, i.e., $t=\inv{(rs)}$. We denote the number of the new vertex by $0$ with label $q_{00}$. By symmetry, we assume that vertex $0$ is connected at least with vertex $1$.

Assume that 0 is only connected with 1, i.e., 
 \[
 \begin{tikzpicture}[scale=1.2,every node/.style={font=\small}]
    \coordinate (v0) at (-2.887, 0);
    \coordinate (v1) at (-1.732, 0);
    \coordinate (v2) at (-0.577, 0);
    \coordinate (v3) at (0, 1);
    \coordinate (v4) at (0, -1);

    \draw (v0) -- node[midway, above] {$\tq_{01}$} (v1);
     \draw (v1) -- node[midway, above,xshift=5pt] {r} (v2);
    \draw (v1) -- node[midway, above left] {$\inv{(rs)}$} (v3);
    % 边 v1--v4：标签 #6=3，画
    \draw (v1) -- node[midway, below left] {$s$} (v4);
    % 边 v2--v3：标签 #7=4，画
    \draw (v2) -- node[midway, above left,yshift=-5pt] {$s$} (v3);
    % 边 v2--v4：标签 #8=5，画
    \draw (v2) -- node[midway, below left, yshift=12pt] {$\inv{(rs)}$} (v4);
    % 边 v3--v4：标签 #9=6，画
    \draw (v3) -- node[midway, right] {r} (v4);

    % 顶点
    \node[circle, draw, fill=white, inner sep=2pt, label=above:{$q_{00}$}] at (v0) {};
    \node[circle, draw, fill=white, inner sep=2pt, label=above:{$-1$}] at (v1) {};
    \node[circle, draw, fill=white, inner sep=2pt, label=right:{$-1$}]  at (v2) {};
    \node[circle, draw, fill=white, inner sep=2pt, label=above:{$-1$}]  at (v3) {};
    \node[circle, draw, fill=white, inner sep=2pt, label=below:{$-1$}]  at (v4) {};
\end{tikzpicture}.\]
Since at least two of $r,s,\inv{(rs)}$ have infinite order, then by Table~\ref{tab:rank3}, $\ord{\tq_{01}}=\infty$.
If none of $r,s,\inv{(rs)}$ is $-1$, by Corollary~\ref{cor:rank3} (a), we know that there exist $a,b,a',b',a'',b''\in \mathbb{N}$, such that
$$\tq_{01}^a(rs)^{-b}=1, \ \tq_{01}^{a'}r^{b'}=1,\ \tq_{01}^{a''}s^{b''}=1.$$
This implies that $\tq_{01}^{ab'b''+a'bb''+a''bb'}=1,$ contradicts to $\ord{\tq_{01}}=\infty$. If one of $r,s,\inv{(rs)}$ is $-1$, by Corollary~\ref{cor:rank3} (a), again we see a contradiction on $\tq_{01}$. Then we get that 0 must be connected with at least one of 2, 3, 4, i.e., we must get a rank 4 subdiagram with at least two triangle subdiagrams and with vertex 1. By Lemma~\ref{lemma:D0}, this subdiagram must be in Table~\ref{tab:rank4}, then $q_{00}=-1$.

 We denote $\tq_{01}$ by $q$ for convenience. 
 By symmetry we assume that vertex $0$ is at least connected by vertex $4$, then $\tq_{04}=\inv{(qs)}$, as follows diagram:
\[
 \begin{tikzpicture}[scale=1.2, every node/.style={font=\small}]
    \coordinate (v0) at (-2.887, 0);
    \coordinate (v1) at (-1.732, 0);
    \coordinate (v2) at (-0.577, 0);
    \coordinate (v3) at (0, 1);
    \coordinate (v4) at (0, -1);

    \draw (v0) -- node[midway, above] {$q$} (v1);
     \draw (v1) -- node[midway, above,xshift=5pt] {r} (v2);
    \draw (v1) -- node[midway, above left] {$\inv{(rs)}$} (v3);
    % 边 v1--v4：标签 #6=3，画
    \draw (v1) -- node[midway, below left] {$s$} (v4);
    % 边 v2--v3：标签 #7=4，画
    \draw (v2) -- node[midway, above left,yshift=-5pt] {$s$} (v3);
    % 边 v2--v4：标签 #8=5，画
    \draw (v2) -- node[midway, below left, yshift=12pt] {$\inv{(rs)}$} (v4);
    % 边 v3--v4：标签 #9=6，画
    \draw (v3) -- node[midway, right] {r} (v4);
    \draw (v0) to[bend right=8] node[midway, below left] {$\inv{(qs)}$} (v4);

    % 顶点
    \node[circle, draw, fill=white, inner sep=2pt, label=above:{$-1$}] at (v0) {};
    \node[circle, draw, fill=white, inner sep=2pt, label=above:{$-1$}] at (v1) {};
    \node[circle, draw, fill=white, inner sep=2pt, label=right:{$-1$}]  at (v2) {};
    \node[circle, draw, fill=white, inner sep=2pt, label=above:{$-1$}]  at (v3) {};
    \node[circle, draw, fill=white, inner sep=2pt, label=below:{$-1$}]  at (v4) {};
\end{tikzpicture}.\]

Assume that $qs=r$, then vertex 0 is not connected with vertex 3, thus we have $q=rs$ regarding the subdiagram of $\{0,1,3\}$. Then we get that $s^2=1$, i.e., $s=-1$ and $q=-r$. Then the subdiagram of $\{0,1,2\}$ must be a triangle since $q=-r$ and $\ord q=\infty$. Thus $\tq_{02}=\inv{(qr)}$. Then we consider the subdiagram corresponding to $\{0,2,3\}$, it implies that $\inv{(qr)}s=1$, then $qr=-1$. This means that $r,s$ are roots of unity, a contradiction. 

Assume that $qs\neq r$, then vertex $0$ is connected with $3$ and the label of this edge is $qsr^{-1}$. By the subdiagram of $\{0,1,3\}$, we have $qsr^{-1}q\inv{(rs)}=1$, which implies that $q=\pm r$. In this case, we have $qr\neq 1$, otherwise we would obtain a rank 3 subdiagram all of whose parameters have finite order. Then consider the subdiagram corresponding to $\{0,2,3\}$ and $\{0,2,4\}$, we get that $\inv{(qr)}sqsr^{-1}=1=\inv{(qr)}\inv{(rs)}\inv{(qs)}$, which imply $s=\pm r,\ qrs=\pm 1$. This means that $r,s$ have finite order, a contradiction. 

It is easy to see that the case of $rst=-1$ can be solved similarly.
\end{proof}

\begin{lemma}\label{lemma:twotrianglesnotext}
Diagrams in No.~19 and 15, Table~\ref{tab:rank4} are not extendable.
\end{lemma}

\begin{proof}
We denote the number of the new vertex again by $0$. We consider No.~19.  
 At first we assume that $0$ is at least connected with $1$, i.e., locally
 \[
 \begin{tikzpicture}[scale=0.6]
   \coordinate (v0) at (-3.464, 0);
    \coordinate (v1) at (-1.732, 0);
    \coordinate (v2) at (0, 1);
    \coordinate (v3) at (0, -1);
    \coordinate (v4) at (1.732, 0);

    % 边 v1--v2 (标签=2)
    \draw (v1) -- node[midway, above left, xshift=10pt] {$\inv{q}$} (v2);
    % 边 v1--v3 (标签=3)
    \draw (v1) -- node[midway, below left] {$-q$} (v3);
    % 边 v2--v3 (标签=4)  -- 垂直边，标签放在右侧
    \draw (v2) -- node[midway, right] {$-1$} (v3);
    % 边 v2--v4 (标签=5)
    \draw (v2) -- node[midway, above right] {$q$} (v4);
    % 边 v3--v4 (标签=6)
    \draw (v3) -- node[midway, below right] {$-\inv{q}$} (v4);
    \draw (v0) -- node[midway, above] {$\tq_{01}$} (v1);

    % 顶点标签
    \node[circle, draw, fill=white, inner sep=2pt, label=above:{$q_{00}$}] at (v0) {};
    \node[circle, draw, fill=white, inner sep=2pt, label=above:{$-1$}] at (v1) {};
    \node[circle, draw, fill=white, inner sep=2pt, label=above:{$-1$}] at (v2) {};
    \node[circle, draw, fill=white, inner sep=2pt, label=below:{$-1$}] at (v3) {};
    \node[circle, draw, fill=white, inner sep=2pt, label=above:{$-1$}] at (v4) {};
\end{tikzpicture}.
\]
By checking diagrams with two triangles in Table~\ref{tab:rank4} or by Lemma~\ref{lemma:tetrahedronnotext},
none of 2, 3 can be connected with 0. Moreover, 0 cannot
be connected with 4, since otherwise we would get two circles of rank
4. They cannot be in $\cA_4$ together, by checking circle diagrams in Table~\ref{tab:rank4}. Thus 0 can only be connected with 1.  Then by Corollary~\ref{cor:rank3} (a), the diagram does not admit all reflections. 

Then vertex 0 can only be connected with vertices 2,3, i.e., by symmetry, the following two possibilities:
 \[
 \begin{tikzpicture}[scale=0.6]
   \coordinate (v0) at (-3.464, 0);
    \coordinate (v1) at (-1.732, 0);
    \coordinate (v2) at (0, 1);
    \coordinate (v3) at (0, -1);
    \coordinate (v4) at (1.732, 0);

    % 边 v1--v2 (标签=2)
    \draw (v1) -- node[midway, above left, xshift=9pt] {$\inv{q}$} (v2);
    % 边 v1--v3 (标签=3)
    \draw (v1) -- node[midway, below left, xshift=1pt, yshift=5pt] {$-q$} (v3);
    % 边 v2--v3 (标签=4)  -- 垂直边，标签放在右侧
    \draw (v2) -- node[midway, right] {$-1$} (v3);
    % 边 v2--v4 (标签=5)
    \draw (v2) -- node[midway, above right] {$q$} (v4);
    % 边 v3--v4 (标签=6)
    \draw (v3) -- node[midway, below right] {$-\inv{q}$} (v4);
     \draw (v0) to[bend right=30] node[midway, below left] {$\tq_{03}$} (v3);
    
    % 顶点标签
    \node[circle, draw, fill=white, inner sep=2pt, label=above:{$q_{00}$}] at (v0) {};
    \node[circle, draw, fill=white, inner sep=2pt, label=left:{$-1$}] at (v1) {};
    \node[circle, draw, fill=white, inner sep=2pt, label=above:{$-1$}] at (v2) {};
    \node[circle, draw, fill=white, inner sep=2pt, label=below:{$-1$}] at (v3) {};
    \node[circle, draw, fill=white, inner sep=2pt, label=right:{$-1$}] at (v4) {};
\end{tikzpicture},\ \text{or}\ 
 \begin{tikzpicture}[scale=0.6]
   \coordinate (v0) at (-3.464, 0);
    \coordinate (v1) at (-1.732, 0);
    \coordinate (v2) at (0, 1);
    \coordinate (v3) at (0, -1);
    \coordinate (v4) at (1.732, 0);

    % 边 v1--v2 (标签=2)
    \draw (v1) -- node[midway, above left, xshift=10pt,yshift=-5pt] {$\inv{q}$} (v2);
    % 边 v1--v3 (标签=3)
    \draw (v1) -- node[midway, below left, xshift=1pt, yshift=5pt] {$-q$} (v3);
    % 边 v2--v3 (标签=4)  -- 垂直边，标签放在右侧
    \draw (v2) -- node[midway, right] {$-1$} (v3);
    % 边 v2--v4 (标签=5)
    \draw (v2) -- node[midway, above right] {$q$} (v4);
    % 边 v3--v4 (标签=6)
    \draw (v3) -- node[midway, below right] {$-\inv{q}$} (v4);
     \draw (v0) to[bend left=30] node[midway, above left] {$\tq_{02}$} (v2);
     \draw (v0) to[bend right=30] node[midway, below left] {$\tq_{03}$} (v3);
    
    % 顶点标签
    \node[circle, draw, fill=white, inner sep=2pt, label=above:{$q_{00}$}] at (v0) {};
    \node[circle, draw, fill=white, inner sep=2pt, label=left:{$-1$}] at (v1) {};
    \node[circle, draw, fill=white, inner sep=2pt, label=above:{$-1$}] at (v2) {};
    \node[circle, draw, fill=white, inner sep=2pt, label=below:{$-1$}] at (v3) {};
    \node[circle, draw, fill=white, inner sep=2pt, label=right:{$-1$}] at (v4) {};
\end{tikzpicture}.
\]
 However, they do not admit all reflections  by
Lemma~\ref{lemma:localinformation} (d).

Then we consider No.~15 in Table~\ref{tab:rank4}. We deal the case that $\epsilon=1$, the case that $\epsilon=-1$ is completely similar. 

Assume that vertex 0 is connected with vertex 1, i.e., locally
\[
 \begin{tikzpicture}[scale=0.6]
   \coordinate (v0) at (-3.464, 0);
    \coordinate (v1) at (-1.732, 0);
    \coordinate (v2) at (0, 1);
    \coordinate (v3) at (0, -1);
    \coordinate (v4) at (1.732, 0);

    % 边 v1--v2 (标签=2)
    \draw (v1) -- node[midway, above left, xshift=10pt] {$\inv{q}$} (v2);
    % 边 v1--v3 (标签=3)
    \draw (v1) -- node[midway, below left] {$\inv{q}$} (v3);
    % 边 v2--v3 (标签=4)  -- 垂直边，标签放在右侧
    \draw (v2) -- node[midway, right] {$q^2$} (v3);
    % 边 v2--v4 (标签=5)
    \draw (v2) -- node[midway, above right] {$q^{-1}$} (v4);
    % 边 v3--v4 (标签=6)
    \draw (v3) -- node[midway, below right] {$\inv{q}$} (v4);
    \draw (v0) -- node[midway, above] {$\tq_{01}$} (v1);

    % 顶点标签
    \node[circle, draw, fill=white, inner sep=2pt, label=above:{$q_{00}$}] at (v0) {};
    \node[circle, draw, fill=white, inner sep=2pt, label=above:{$q$}] at (v1) {};
    \node[circle, draw, fill=white, inner sep=2pt, label=above:{$-1$}] at (v2) {};
    \node[circle, draw, fill=white, inner sep=2pt, label=below:{$-1$}] at (v3) {};
    \node[circle, draw, fill=white, inner sep=2pt, label=above:{$q$}] at (v4) {};
\end{tikzpicture}.
\]
By the same argument as the above case, 0 cannot be connected with any of 2, 3, 4. Thus  0 is only connected with 1, but it contradicts to Lemma~\ref{lemma:localinformation} (c).

Then 0 can only be connected with 2 and 3, i.e., the following possibilities,
\[
 \begin{tikzpicture}[scale=0.6]
   \coordinate (v0) at (-3.464, 0);
    \coordinate (v1) at (-1.732, 0);
    \coordinate (v2) at (0, 1);
    \coordinate (v3) at (0, -1);
    \coordinate (v4) at (1.732, 0);

    % 边 v1--v2 (标签=2)
    \draw (v1) -- node[midway, above left, xshift=7pt] {$\inv{q}$} (v2);
    % 边 v1--v3 (标签=3)
    \draw (v1) -- node[midway, below left, xshift=1pt, yshift=5pt] {$\inv{q}$} (v3);
    % 边 v2--v3 (标签=4)  -- 垂直边，标签放在右侧
    \draw (v2) -- node[midway, right] {$q^2$} (v3);
    % 边 v2--v4 (标签=5)
    \draw (v2) -- node[midway, above right] {$\inv{q}$} (v4);
    % 边 v3--v4 (标签=6)
    \draw (v3) -- node[midway, below right] {$\inv{q}$} (v4);
     \draw (v0) to[bend right=30] node[midway, below left] {$\tq_{03}$} (v3);
    
    % 顶点标签
    \node[circle, draw, fill=white, inner sep=2pt, label=above:{$q_{00}$}] at (v0) {};
    \node[circle, draw, fill=white, inner sep=2pt, label=left:{$q$}] at (v1) {};
    \node[circle, draw, fill=white, inner sep=2pt, label=above:{$-1$}] at (v2) {};
    \node[circle, draw, fill=white, inner sep=2pt, label=below:{$-1$}] at (v3) {};
    \node[circle, draw, fill=white, inner sep=2pt, label=right:{$q$}] at (v4) {};
\end{tikzpicture},\ \text{or}\ 
 \begin{tikzpicture}[scale=0.6]
   \coordinate (v0) at (-3.464, 0);
    \coordinate (v1) at (-1.732, 0);
    \coordinate (v2) at (0, 1);
    \coordinate (v3) at (0, -1);
    \coordinate (v4) at (1.732, 0);

    % 边 v1--v2 (标签=2)
    \draw (v1) -- node[midway, above left, xshift=7pt,yshift=-5pt] {$\inv{q}$} (v2);
    % 边 v1--v3 (标签=3)
    \draw (v1) -- node[midway, below left, xshift=1pt, yshift=5pt] {$\inv{q}$} (v3);
    % 边 v2--v3 (标签=4)  -- 垂直边，标签放在右侧
    \draw (v2) -- node[midway, right] {$q^2$} (v3);
    % 边 v2--v4 (标签=5)
    \draw (v2) -- node[midway, above right] {$\inv{q}$} (v4);
    % 边 v3--v4 (标签=6)
    \draw (v3) -- node[midway, below right] {$\inv{q}$} (v4);
     \draw (v0) to[bend left=30] node[midway, above left] {$\tq_{02}$} (v2);
     \draw (v0) to[bend right=30] node[midway, below left] {$\tq_{03}$} (v3);
    
    % 顶点标签
    \node[circle, draw, fill=white, inner sep=2pt, label=above:{$q_{00}$}] at (v0) {};
    \node[circle, draw, fill=white, inner sep=2pt, label=left:{$q$}] at (v1) {};
    \node[circle, draw, fill=white, inner sep=2pt, label=above:{$-1$}] at (v2) {};
    \node[circle, draw, fill=white, inner sep=2pt, label=below:{$-1$}] at (v3) {};
    \node[circle, draw, fill=white, inner sep=2pt, label=right:{$q$}] at (v4) {};
\end{tikzpicture}.
\]
The left diagram is not in $\cA_5$ by Lemma~\ref{lemma:localinformation} (b) and Corollary ~\ref{cor:rank3} (a). For the right diagram, by checking Table~\ref{tab:rank4} for double triangle diagrams, we have $(\tq_{02},q_{00},\tq_{03})=(\pm \inv{q},\pm q,\pm \inv{q})$, contradicting to Lemma~\ref{lemma:localinformation} (b).
\end{proof}

In the whole paper, when we call a diagram $\md$ \textit{circle}, it means that the shape of $\md$ is a circle and rank $\md\ge 4$, i.e., $\md$ is not a triangle.

\begin{lemma}\label{lemma:4circlenoext}
Let $\md\in \cA_4$ be a circle. Then $\md$ is not extendable.
\end{lemma}
\begin{proof}
By assumption, $\md$ can be of Cartan type, or in No.~5, 6, 19 in Table~\ref{tab:rank4}. By Lemma~\ref{lemma:twotrianglesnotext}, we exclude No.~19.
We denote the new vertex by 0. 
First, we assume that $\md$ is of Cartan type. Then by Corollary~\ref{cor:rank3} (c) and checking circle diagrams in Table~\ref{tab:rank4}, 0 can only be connected with one vertex, say vertex 1. Then  $q_{00}=-1$ and $\tq_{01}q_{11}=1$. Applying $r_0$, we obtain a rank 4 circle subdiagram where $-1$ appear once among the labels of the vertices, a contradiction.

Then we consider No.~5, Table~\ref{tab:rank4}. By checking circle diagrams and double triangle diagrams in Table~\ref{tab:rank4}, it is easy to see that either 0 is connected with only one vertex, or 0 is connected with two adjacent vertices. Then by Weyl equivalence, we have the following three possibilities:
     \[\begin{tikzpicture}[scale=0.6]
        % 四个顶点
        \coordinate (tl) at (-1, 1);
        \coordinate (bl) at (-1,-1);
        \coordinate (br) at ( 1,-1);
        \coordinate (tr) at ( 1, 1);
        \coordinate (v0) at ( 0, 0);

        % 四条边（始终绘制）
        \draw (tl) -- node[midway, left]  {$q$} (bl);
        \draw (bl) -- node[midway, below] {$\inv{q}$} (br);
        \draw (br) -- node[midway, right] {$\inv{q}$} (tr);
        \draw (tr) -- node[midway, above] {$\inv{q}$} (tl);
        \draw (v0) -- node[midway, above] {} (tl);
        
        % 四个顶点（注意 #3 和 #4 对调）
        \node[circle, draw, fill=white, inner sep=2pt,
              label=above left:{$-1$}] at (tl) {};
        \node[circle, draw, fill=white, inner sep=2pt,
              label=below left:{$-1$}] at (bl) {};
        \node[circle, draw, fill=white, inner sep=2pt,
              label=below right:{$q$}] at (br) {};
        \node[circle, draw, fill=white, inner sep=2pt,
              label=above right:{$q$}] at (tr) {};
        \node[circle, draw, fill=white, inner sep=2pt,
              label=above right:{}] at (v0) {};
    \end{tikzpicture},\ \begin{tikzpicture}[scale=0.6]
        % 四个顶点
        \coordinate (tl) at (-1, 1);
        \coordinate (bl) at (-1,-1);
        \coordinate (br) at ( 1,-1);
        \coordinate (tr) at ( 1, 1);
        \coordinate (v0) at ( 0, 0);

        % 四条边（始终绘制）
        \draw (tl) -- node[midway, left]  {$q$} (bl);
        \draw (bl) -- node[midway, below] {$\inv{q}$} (br);
        \draw (br) -- node[midway, right] {$\inv{q}$} (tr);
        \draw (tr) -- node[midway, above] {$\inv{q}$} (tl);
        \draw (v0) -- node[midway, above] {} (tl);
        \draw (v0) -- node[midway, above] {} (bl);
        % 四个顶点（注意 #3 和 #4 对调）
        \node[circle, draw, fill=white, inner sep=2pt,
              label=above left:{$-1$}] at (tl) {};
        \node[circle, draw, fill=white, inner sep=2pt,
              label=below left:{$-1$}] at (bl) {};
        \node[circle, draw, fill=white, inner sep=2pt,
              label=below right:{$q$}] at (br) {};
        \node[circle, draw, fill=white, inner sep=2pt,
              label=above right:{$q$}] at (tr) {};
        \node[circle, draw, fill=white, inner sep=2pt,
              label=above right:{}] at (v0) {};
    \end{tikzpicture},
    \begin{tikzpicture}[scale=0.6]
        % 四个顶点
        \coordinate (tl) at (-1, 1);
        \coordinate (bl) at (-1,-1);
        \coordinate (br) at ( 1,-1);
        \coordinate (tr) at ( 1, 1);
        \coordinate (v0) at ( 0, 0);

        % 四条边（始终绘制）
        \draw (tl) -- node[midway, left]  {$q$} (bl);
        \draw (bl) -- node[midway, below] {$\inv{q}$} (br);
        \draw (br) -- node[midway, right] {$\inv{q}$} (tr);
        \draw (tr) -- node[midway, above] {$\inv{q}$} (tl);
        \draw (v0) -- node[midway, above] {} (tr);
        \draw (v0) -- node[midway, above] {} (br);
        % 四个顶点（注意 #3 和 #4 对调）
        \node[circle, draw, fill=white, inner sep=2pt,
              label=above left:{$-1$}] at (tl) {};
        \node[circle, draw, fill=white, inner sep=2pt,
              label=below left:{$-1$}] at (bl) {};
        \node[circle, draw, fill=white, inner sep=2pt,
              label=below right:{$q$}] at (br) {};
        \node[circle, draw, fill=white, inner sep=2pt,
              label=above right:{$q$}] at (tr) {};
        \node[circle, draw, fill=white, inner sep=2pt,
              label=above right:{}] at (v0) {};
    \end{tikzpicture}.
    \]
    By Proposition~\ref{propo:onlyconsidertriangle} and Corollary~\ref{cor:rank3} (c), we exclude the last one.
    For the first one, if $q_{00}=-1$, then $\tq_{01}\tq_{12}=1$, i.e.,  $\tq_{01}=\inv{q}$, but it contradicts to Corollary~\ref{cor:rank3} (a) for the subdiagram of $\{0,1,3\}$. If $\ord{q_{00}}=\infty$, by Corollary~\ref{cor:rank3} (a), we have $q_{00}\tq_{01}=1$. In this case, the diagram does not admit all reflections by Lemma~\ref{lemma:localinformation} (c). For the middle one, 
    if $\ord{q_{00}}=\infty$,
    checking Table~\ref{tab:rank4} for the subdiagram of $\{0,1,2,3\}$ and $\{0,1,2,4\}$, we see that only one diagram in No.~9, Table~\ref{tab:rank4} fits, however, this contradicts to Lemma~\ref{lemma:localinformation} (c) and $\tq_{01}\tq_{02}q=1$.
    Then $q_{00}=-1$. 
    If one of $\tq_{01}$ and $\tq_{02}$ has finite order, then by Table~\ref{tab:rank4}, the subdiagram of $\{0,1,2,3\}$ must be in No.~12, Table~\ref{tab:rank4}. Meanwhile, so is the diagram of $\{0,1,2,4\}$, but obviously this is impossible. Then $\ord{\tq_{01}}=\ord{\tq_{02}}=\infty$. By Corollary~\ref{cor:rank3}, we have $\tq_{01}^a=q^b,\tq_{02}^{a'}=q^{b'}$, for $a,b,a',b'\in \mathbb{N}$, but then $\tq_{01}\tq_{02}q\neq 1$, a contradiction.

 Then we consider No.~6, Table~\ref{tab:rank4}. Without loss of generality, we choose the second representative in No.~6. By Lemma~\ref{lemma:twotrianglesnotext}, $0$ cannot be connected with three or four vertices of $\md$.
 By Lemma~\ref{lemma:localinformation} (d), $0$ cannot be connected with only one vertex of $\md$, and cannot be connected with two non-adjacent vertices. Then the only possibility is   \[\begin{tikzpicture}[scale=0.6]
        % 四个顶点
        \coordinate (tl) at (-1, 1);
        \coordinate (bl) at (-1,-1);
        \coordinate (br) at ( 1,-1);
        \coordinate (tr) at ( 1, 1);
        \coordinate (v0) at ( 0, 0);

        % 四条边（始终绘制）
        \draw (tl) -- node[midway, left]  {$q$} (bl);
        \draw (bl) -- node[midway, below] {$\inv{q}$} (br);
        \draw (br) -- node[midway, right] {$q$} (tr);
        \draw (tr) -- node[midway, above] {$\inv{q}$} (tl);
        \draw (v0) -- node[midway, above] {} (tl);
        \draw (v0) -- node[midway, above] {} (bl);
        % 四个顶点（注意 #3 和 #4 对调）
        \node[circle, draw, fill=white, inner sep=2pt,
              label=above left:{$-1$}] at (tl) {};
        \node[circle, draw, fill=white, inner sep=2pt,
              label=below left:{$-1$}] at (bl) {};
        \node[circle, draw, fill=white, inner sep=2pt,
              label=below right:{$-1$}] at (br) {};
        \node[circle, draw, fill=white, inner sep=2pt,
              label=above right:{$-1$}] at (tr) {};
        \node[circle, draw, fill=white, inner sep=2pt,
              label=above right:{}] at (v0) {};
    \end{tikzpicture}. \]
    Note that subdiagram of $\{0,1,2,3\}$ and $\{0,1,2,4\}$ have at least three vertices with label $-1$, then by checking Table~\ref{tab:rank4}, both of them must be in No.~10, Table~\ref{tab:rank4},
    which is also impossible.
\end{proof}

\begin{corol}\label{corol:twothreetrianglessquarenotext}
 Assume that $\md\in \cA_4$ has more than one triangle subdiagrams, or $\md$ is a circle, then $\md$ is not extendable.   
\end{corol}
\begin{proof}
  By Proposition~\ref{propo:onlyconsidertriangle}, Lemmas~\ref{lemma:tetrahedronnotext}, \ref{lemma:twotrianglesnotext}, \ref{lemma:4circlenoext} and checking Table~\ref{tab:rank4} directly.  
\end{proof}

\begin{propo}\label{propo:affinenotext4}

Diagrams in No.~13-19 in Table~\ref{tab:rank4} are not extendable.
\end{propo}

\begin{proof}
  By  Corollary~\ref{corol:twothreetrianglessquarenotext}, we still need to consider the following cases:
\[  \myDfour{q}{q^2}{-1}{-1}{q^{-2}}{q^{-2}}{q^{-2}}{q^4}\  \text{(I)},
    \myDfour{q^2}{q}{-1}{-1}{q^{-2}}{\inv{q}}{\inv{q}}{q^2}\ \text{(II)},
\]
\[
\myDfour{q^3}{-1}{-1}{-1}{q^{-3}}{q}{q^3}{q^{-4}}\  \text{(III)},
\myDfour{q}{-1}{-1}{-1}{q^{-2}}{q^2}{q^2}{q^{-4}}\ \text{(IV)}.
\]

  We denote the new vertex by 0. In all cases, by Corollary~\ref{corol:twothreetrianglessquarenotext}, either 0 is connected with only one vertex, or the subdiagram of $\{0,1,2\}$ is a triangle. Meanwhile, 0 cannot be connected only with 2 by checking star diagrams in Table~\ref{tab:rank4}. Furthermore, by Corollary \ref{cor:rank3} (a) and Lemma~\ref{lemma:localinformation} (c), 0 cannot be connected with 3 or 4 in (I), (II). Again by
  Corollary~\ref{cor:rank3} (a), the same holds  in (III) and (IV). It is also obvious that 0 cannot be connected only with 1 for (IV). This is also true for (I) by applying $r_3$.
  Additionally, the subdiagram of $\{0,1,2\}$ cannot be a triangle for (I), (II) by Corollary~\ref{cor:rank3} (c) and Proposition~\ref{propo:onlyconsidertriangle}.
  Then we discuss the remaining cases as follows.

  (II). The remaining case is that 0 is only connected with 1. Applying $r_2r_3$ and by Corollary~\ref{cor:rank3} (a) and Lemma~\ref{lemma:localinformation} (c) we see that this is impossible.

  (III). If 0 is only connected with 1, by checking path diagrams in Table~\ref{tab:rank4} for the subdiagram of $\{0,1,2,3\}$, we see that this is impossible. If the subdiagram of \{0,1,2\} is a triangle, by Corollary~\ref{corol:norank2xisubdiagram} and \ref{cor:rank3} (c), $q_{00}=-1$, then $\tq_{02}=q^{-1}$ by the subdiagram of $\{0,2,3\}$, but it contradicts to Corollary~\ref{cor:rank3} (b).

  (IV). The remaining case is that the subdiagram of $\{0,1,2\}$ is a triangle. By the same argument as the last paragraph, we see that this is not possible.
\end{proof}

 \begin{lemma}\label{lemma:starpossibility}
  Assume that $\md\in \cA_n$ for $n\ge 4$ with a non-Cartan type subdiagram $\md_0\in \cA_4$ and $\md_0$ is a star. Then $\md_0$ is one of the following diagrams.
  \[\myDfour{q}{-1}{\inv{q}}{\inv{q}}{\inv{q}}{q}{q}{1},\myDfour{-1}{-1}{q}{q}{q}{\inv{q}}{\inv{q}}{1},\myDfour{-1}{q}{q}{q}{\inv{q}}{\inv{q}}{\inv{q}}{1}.\]
 \end{lemma}
 \begin{proof}
   Since $\md_0$ is of non-Cartan type, by Lemma~\ref{lemma:localinformation} (a), $\md_0$ is in Table~\ref{tab:rank4}.
   Then the lemma holds by checking the table, and Proposition~\ref{propo:affinenotext4}.  
 \end{proof}

Then we are able to determine $\cA_5$. For brevity, we do not list all the diagrams of $\cA_5$, but we list representatives of all the Weyl equivalence classes. We select an object with the most triangle subdiagrams as the representative for each Weyl equivalence class. When displaying the corresponding symmetric bilinear form, we use here and in the table of
higher rank examples the following
tridiagonal $n\times n$ matrices $T^n_k(a,b)$, $1\le k\le n$
(see also Lemma~\ref{lem:symm_tridiag}):
\begin{align*} T^n_k(a,b)&=\begin{pmatrix}
  2a & -a & 0 & \cdots &&&&&0\\
  -a & 2a & -a &  \\
  & \ddots  & \ddots &
  \ddots\\
   & & -a & 2a & -a & 0 \\
  0 & \cdots & 0 & -a & a+b & -b & 0 & \cdots & 0\\
   & & 0 & 0 & -b & 2b & -b \\
   &&&&&\ddots &\ddots & \ddots & &\\
   &&&&&&-b&2b & -b\\
  0 &&&\cdots &&&0&-b & 2b
\end{pmatrix}\\
&=2a\sum_{i=1}^{k-1}E_{ii}
+(a+b)E_{kk}
+2b\sum_{i=k+1}^nE_{ii}\\
&\qquad -a\sum_{i=1}^{k-1}(E_{i,i+1}+E_{i+1,i})
-b\sum_{i=k+1}^n
(E_{i-1,i}+E_{i,i-1}).
\end{align*}

\begin{theor}
The set $\cA_5$ consists of Cartan type diagrams and diagrams Weyl equivalent to one of those in Table~\ref{tab:rank5}. 
 \label{theor:rank5}

\begin{longtable}{
     >{\centering\arraybackslash}p{0.6cm}
    |>{\raggedright\arraybackslash}p{\dimexpr\linewidth - 0.6cm - 4.5cm - 6\tabcolsep\relax}
    |>{\centering\arraybackslash}p{4.5cm}
    }
    \caption{In each diagram, the labels generate an infinite subgroup of $\fie^\times$. Each diagram in the table for a fixed $j$ is a representative for a Weyl equivalence class. $E_{11}$ denotes a matrix unit.\\
    The enumeration of the vertices and the corresponding matrix rows follows the convention in Remark~\ref{rem:vertex_enum}. The symmetric matrix belongs to the first Dynkin diagram in the row.
    }\label{tab:rank5} \\
\hline 
\text{No.} & \text{Dynkin diagrams} & \text{symm.~bilinear form} \\ \hline
\endfirsthead
\hline
\text{No.} & \text{Dynkin diagrams} & \text{symm.~bilinear form} \\ \hline
\endhead
\hline
\endlastfoot
\setcounter{rownum}{0}

\stepcounter{rownum}\therownum &
 \begin{minipage}{.99\linewidth}
 \centering
 \vspace{0.5cm}
\mycapsule{$C(5,q;1,2,\cdots,j)$}\\ \vspace{0.2cm} $1\le j\le 3$
  \end{minipage} &  \begin{minipage}{.99\linewidth}\vspace{2pt}
  \centering
$T^5_j(b,a)$\\
$a,a+5b>0$ if $j=1$,
$a,b>0$ if $j\in \{2,3\}$
\text{(Fin)}
\end{minipage}
  \\[3em] \hline

\stepcounter{rownum}\therownum &
 \begin{minipage}{.99\linewidth}
 \centering
 \myBcapsule{$C(4,q^2;1,2,\cdots,j)$}{q^{-2}}{q}\\ \vspace{0.2cm} $1\le j \le 2$
  \end{minipage} &  \begin{minipage}{.99\linewidth}\vspace{2pt}
  \centering
  $\left(\begin{array}{c|c}
  T^4_j(b,a) &
  \begin{matrix} 0 \\
  0 \\ 0 \\ -a 
  \end{matrix}\\
  \hline
  0\,0\,0\,-a & a
  \end{array}\right)$
  $a,b>0$ \text{(Fin)}
\end{minipage}
  \\[3.5em] \hline

\stepcounter{rownum}\therownum &
 \begin{minipage}{.99\linewidth}
 \centering
\myring{C(4,q;1,2,$\cdots, j$)}\\ \vspace{0.2cm}  $1\le j \le 2$
  \end{minipage} &  \begin{minipage}{.99\linewidth}\vspace{2pt}
  \centering
$\left(\begin{array}{c|c}
a+b & -b\;0\;0\;-a\\
\hline
\begin{matrix}
  -b\\0\\0\\-a
\end{matrix} & T^4_j(b,a)
\end{array}\right)$
$a,a+4b>0$ if $j=1$, $a,b>0$ if $j=2$ \text{(Aff)}
\end{minipage}
  \\[4.0em] \hline

  \stepcounter{rownum}\therownum &
 \begin{minipage}{.99\linewidth}
 \centering
\myaffcapsule{\pm \inv{q}}{q^{2}}{C(3,$q^2$;1,2,$\cdots,j$)}{q^{-2}}{q}\\ \vspace{0.2cm} $1\le j\le 2$
  \end{minipage} &  \begin{minipage}{.99\linewidth}\vspace{2pt}
  \centering
$\left(\begin{array}{c|c|c}
b & -b \; 0\; 0 & 0\\
\hline
\begin{matrix} -b\\0\\0 \end{matrix}
& T^3_j(b,a) &
\begin{matrix}
  0\\0\\-a  
\end{matrix}\\
\hline
0 & 0\;0\; -a & a
\end{array}\right)$
$a,b>0$ \text{(Aff)}
\end{minipage}
\\[3.5em] \hline

\stepcounter{rownum}\therownum &
 \begin{minipage}{0.99\linewidth}\centering
\capsuletriangle{$C(3,q;1,\cdots, j)$}{\inv{q}}{-1}{q^2}{-1}{\inv{q}}$
0\le j\le 3$
  \end{minipage} &  \begin{minipage}{.99\linewidth}\vspace{2pt}
  \centering
  $\left(\begin{array}{c|cc}
T^3_j(b,a) &
\begin{matrix}
  0\\0\\-a  
\end{matrix} &
\begin{matrix}
  0\\0\\-a  
\end{matrix}
\\
\hline
0\;0\;-a & a+b & a-b\\
0\;0\;-a & a-b & a+b
\end{array}\right)$
($T^3_0(b,a)=T^3_1(a,a)$)\\
$a,b>0$ \text{(Fin)}
\end{minipage}
\\[4.0em] \hline  

\stepcounter{rownum}\therownum &
 \begin{minipage}{0.99\linewidth}\centering
 \begin{tikzpicture}[scale=0.6]
  % 定义三角形顶点（等边三角形，边长 = 2）
  \coordinate (v3) at (0,0);          % 左顶点
  \coordinate (v4) at (1.732,1);      % 上顶点
  \coordinate (v5) at (1.732,-1);     % 下顶点

  % 在 L 左侧添加两个顶点，水平分布，间距 1.732
  \coordinate (v2) at (-1.732,0);     % 中间点
  \coordinate (v1) at (-3.464,0);     % 最左点

  % ---- 绘制三角形三条边 ----
  \draw (v3) -- node[midway, above left,xshift=10pt,yshift=2pt] {$\inv{q}$} (v4);
  \draw (v5) -- node[midway, below left] {$\inv{q}$} (v3);
  \draw (v4) -- node[midway, right] {$q^2$} (v5);

  % ---- 绘制水平路径（Q-P-L）的两条边 ----
  \draw (v1) -- node[midway, above] {$q^{-2}$} (v2);
  \draw (v2) -- node[midway, above] {$\inv{q}$} (v3);

  % ---- 绘制所有顶点（空心圆 + 标签） ----
  \node[circle, draw, fill=white, inner sep=2pt, label=above:{$q^2$}]  at (v1) {};
  \node[circle, draw, fill=white, inner sep=2pt, label=above:{$q$}] at (v2) {};
  \node[circle, draw, fill=white, inner sep=2pt, label=above:{$q$}]  at (v3) {};
  \node[circle, draw, fill=white, inner sep=2pt, label=right:{$-1$}] at (v4) {};
  \node[circle, draw, fill=white, inner sep=2pt, label=right:{$-1$}] at (v5) {};
\end{tikzpicture}
  \end{minipage} &  \begin{minipage}{.99\linewidth}\vspace{2pt}
  \centering
$\begin{pmatrix}
4a & -2a & 0 & 0 & 0\\
-2a & 2a & -a & 0 & 0\\
0 & -a & 2a & -a & -a\\
0 & 0 & -a & a+b & a-b\\
0 & 0 & -a & a-b & a+b
\end{pmatrix}$
$a,b>0$ \text{(Aff)}
\end{minipage}
\\[3.5em] \hline  

\stepcounter{rownum}\therownum &
 \begin{minipage}{0.99\linewidth}\centering
\generalaffine{q^{-\epsilon}}{q^{2\epsilon}}{$C(2,q^2;1,\cdots,j)$}{q^{-2}}{-1}{q^4}{-1}{q^{-2}} $0\le j\le 2,\ \epsilon=(-1)^{\delta_{0,j}}$
  \end{minipage} &  \begin{minipage}{.99\linewidth}\vspace{2pt}
  \centering
$\left(\begin{array}{c|cc}
\begin{matrix}
    T^3_{j+1}(b,a)\\-bE_{11}
\end{matrix} &
\begin{matrix}
    0\\0\\-a
\end{matrix} &
\begin{matrix}
    0\\0\\-a
\end{matrix}
\\
\hline
0\;0\;-a & a+b & a-b \\
0\;0\;-a & a-b & a+b \end{array}\right)$
$a,b>0$ \text{(Aff)}
\end{minipage}
\\[3.5em] \hline  

\stepcounter{rownum}\therownum &
 \begin{minipage}{0.99\linewidth}\centering
 \begin{tikzpicture}[scale=0.6]
\coordinate (v0) at (-3.464, -1);
   \coordinate (v1) at (-3.464, 1);
    \coordinate (v2) at (-1.732, 0);
    \coordinate (v3) at (0, 1);
    \coordinate (v4) at (0, -1);

    % 边 v1--v2 (标签=2)
    \draw (v2) -- node[midway, above left, xshift=7pt] {$q^{-1}$} (v3);
    % 边 v1--v3 (标签=3)
    \draw (v2) -- node[midway, below left,xshift=6pt] {$q^{-1}$} (v4);
    % 边 v2--v3 (标签=4)  -- 垂直边，标签放在右侧
    \draw (v3) -- node[midway, right] {$q^{2}$} (v4);
    % 边 v2--v4 (标签=5)
    \draw (v1) -- node[midway, above,xshift=5pt] {$q^{-1}$} (v2);
\draw (v0) -- node[midway, below,xshift=5pt] {$q^{-1}$} (v2);
    % 顶点标签
    \node[circle, draw, fill=white, inner sep=2pt, label=left:{$q$}] at (v0) {};
    \node[circle, draw, fill=white, inner sep=2pt, label=left:{$q$}] at (v1) {};
    \node[circle, draw, fill=white, inner sep=2pt, label=above:{$q$}] at (v2) {};
    \node[circle, draw, fill=white, inner sep=2pt, label=right:{$-1$}] at (v3) {};
    \node[circle, draw, fill=white, inner sep=2pt, label=right:{$-1$}] at (v4) {};
\end{tikzpicture}
  \end{minipage} &  \begin{minipage}{.99\linewidth}\vspace{2pt}
  \centering
$\begin{pmatrix}
 2a & 0 & -a & 0 & 0\\
 0 & 2a & -a & 0 & 0\\
 -a & -a & 2a & -a & -a \\
 0 & 0 & -a & a+b & a-b \\
 0 & 0 & -a & a-b & a+b
\end{pmatrix}$
$a,b>0$ \text{(Aff)}
\end{minipage}
\\[3.5em] \hline

\stepcounter{rownum}\therownum &
 \begin{minipage}{0.99\linewidth}\centering
\begin{tikzpicture}[scale=0.6]
\coordinate (v0) at (-3.464, -1);
   \coordinate (v1) at (-3.464, 1);
    \coordinate (v2) at (-1.732, 0);
    \coordinate (v3) at (0, 1);
    \coordinate (v4) at (0, -1);

    % 边 v1--v2 (标签=2)
    \draw (v2) -- node[midway, above left, xshift=10pt] {$q^{-1}$} (v3);
    % 边 v1--v3 (标签=3)
    \draw (v2) -- node[midway, below left,xshift=6pt] {$q^{-1}$} (v4);
    % 边 v2--v3 (标签=4)  -- 垂直边，标签放在右侧
    \draw (v3) -- node[midway, right] {$q^{2}$} (v4);
    % 边 v2--v4 (标签=5)
    \draw (v1) -- node[midway, above,xshift=5pt] {$q$} (v2);
\draw (v0) -- node[midway, below,xshift=5pt] {$q$} (v2);

    % 顶点标签
    \node[circle, draw, fill=white, inner sep=2pt, label=left:{$\inv{q}$}] at (v0) {};
    \node[circle, draw, fill=white, inner sep=2pt, label=left:{$\inv{q}$}] at (v1) {};
    \node[circle, draw, fill=white, inner sep=2pt, label=above:{$-1$}] at (v2) {};
    \node[circle, draw, fill=white, inner sep=2pt, label=right:{$-1$}] at (v3) {};
    \node[circle, draw, fill=white, inner sep=2pt, label=right:{$-1$}] at (v4) {};
\end{tikzpicture}
  \end{minipage} &  \begin{minipage}{.99\linewidth}\vspace{2pt}
  \centering
$\begin{pmatrix}
 2b & 0 & -b & 0 & 0\\
 0 & 2b & -b & 0 & 0\\
 -b & -b & a+b & -a & -a \\
 0 & 0 & -a & a+b & a-b \\
 0 & 0 & -a & a-b & a+b
\end{pmatrix}$
$a,b>0$ (Aff)
\end{minipage}
\\[3.5em] \hline

\stepcounter{rownum}\therownum &
 \begin{minipage}{0.99\linewidth}\centering
 \begin{tikzpicture}[scale=0.8]
  % 四个水平点，间距设为 2（单位长度）
  \coordinate (A) at (0,0);
  \coordinate (B) at (2,0);
  \coordinate (C) at (4,0);
  \coordinate (D) at (6,0);

  % 等边三角形 B-C-E，边长 = 2，E 在 B、C 中垂线下方
  \coordinate (E) at (3, 1.2);  % 高度 √3 ≈ 1.732

  % ---- 水平路径的三条边 ----
  \draw (A) -- node[midway, above] {$q^{-1}$} (B);
  \draw (B) -- node[midway, above] {$-1$} (C);
  \draw (C) -- node[midway, above] {$-q$} (D);

  % ---- 等边三角形的两条斜边 ----
  \draw (B) -- node[midway, above left,xshift=3pt]  {$q$} (E);
  \draw (E) -- node[midway, above right,xshift=-5pt] {$-\inv{q}$} (C);

  % ---- 所有顶点（空心圆 + 标签） ----
  \node[circle, draw, fill=white, inner sep=2pt, label=above:{$q$}] at (A) {};
  \node[circle, draw, fill=white, inner sep=2pt, label=above:{$-1$}] at (B) {};
  \node[circle, draw, fill=white, inner sep=2pt, label=above:{$-1$}] at (C) {};
  \node[circle, draw, fill=white, inner sep=2pt, label={above:{$-q^{-1}$}}] at (D) {};
  \node[circle, draw, fill=white, inner sep=2pt, label=above:{$-1$}] at (E) {};
\end{tikzpicture}
  \end{minipage} &  \begin{minipage}{.99\linewidth}\vspace{2pt}
  \centering
 \scalebox{.7}{  $\begin{pmatrix}
 6a & -3a & 0 & 0 & 0\\
 -3a & 2(a+b) & a-2b & -a-b & 0\\
 0 & a-2b & 2(a+b) & b-2a & 0\\
 0 & -a-b & b-2a & 2(a+b) & -3b\\
 0 & 0 & 0 & -3b & 6b
\end{pmatrix}$}
$a,b>0$ (Aff)
\end{minipage}
\\[2.8em] \hline

\stepcounter{rownum}\therownum &
 \begin{minipage}{0.99\linewidth}\centering
\begin{tikzpicture}[scale=0.8]
  % 四个水平点，间距设为 2（单位长度）
  \coordinate (A) at (0,0);
  \coordinate (B) at (2,0);
  \coordinate (C) at (4,0);
  \coordinate (D) at (6,0);

  % 等边三角形 B-C-E，边长 = 2，E 在 B、C 中垂线下方
  \coordinate (E) at (3, 1.2);  % 高度 √3 ≈ 1.732

  % ---- 水平路径的三条边 ----
  \draw (A) -- node[midway, above] {$q^{-2}$} (B);
  \draw (B) -- node[midway, above] {$q^2$} (C);
  \draw (C) -- node[midway, above] {$q^{-2}$} (D);

  % ---- 等边三角形的两条斜边 ----
  \draw (B) -- node[midway, above left,xshift=5pt]  {$\inv{q}$} (E);
  \draw (E) -- node[midway, above right] {$\inv{q}$} (C);

  % ---- 所有顶点（空心圆 + 标签） ----
  \node[circle, draw, fill=white, inner sep=2pt, label=above:{$q^2$}] at (A) {};
  \node[circle, draw, fill=white, inner sep=2pt, label=above:{$-1$}] at (B) {};
  \node[circle, draw, fill=white, inner sep=2pt, label=above:{$-1$}] at (C) {};
  \node[circle, draw, fill=white, inner sep=2pt, label=above:{$q^2$}] at (D) {};
  \node[circle, draw, fill=white, inner sep=2pt, label=above:{$q$}] at (E) {};
\end{tikzpicture}
  \end{minipage} &  \begin{minipage}{.99\linewidth}\vspace{2pt}
  \centering
  \scalebox{.7}{
  $\begin{pmatrix}
 8a & -4a & 0 & 0 & 0\\
 -4a & 3a+3b & -2a & a-3b & 0\\
 0 & -2a & 4a & -2a & 0\\
 0 & a-3b & -2a & 3a+3b & -4a\\
 0 & 0 & 0 & -4a & 8a
\end{pmatrix}$}
$a,b>0$ (Aff)
\end{minipage}
\\[2.8em] \hline

\stepcounter{rownum}\therownum &
 \begin{minipage}{0.99\linewidth}\centering
  \begin{tikzpicture}[scale=0.6]
\coordinate (v0) at (-3.464, -1);
   \coordinate (v1) at (-3.464, 1);
    \coordinate (v2) at (-1.732, 0);
    \coordinate (v3) at (0, 1);
    \coordinate (v4) at (0, -1);

    % 边 v1--v2 (标签=2)
    \draw (v2) -- node[midway, above left, xshift=11pt] {$q^{-1}$} (v3);
    % 边 v1--v3 (标签=3)
    \draw (v2) -- node[midway, below left,xshift=6pt] {$q^{-1}$} (v4);
    % 边 v2--v3 (标签=4)  -- 垂直边，标签放在右侧
    \draw (v3) -- node[midway, right] {$q^{2}$} (v4);
    % 边 v2--v4 (标签=5)
    \draw (v1) -- node[midway, above,xshift=5pt] {$q$} (v2);
\draw (v0) -- node[midway, below,xshift=5pt] {$q$} (v2);
\draw (v0) -- node[midway, left] {$q^{-2}$} (v1);
    % 顶点标签
    \node[circle, draw, fill=white, inner sep=2pt, label=left:{$-1$}] at (v0) {};
    \node[circle, draw, fill=white, inner sep=2pt, label=left:{$-1$}] at (v1) {};
    \node[circle, draw, fill=white, inner sep=2pt, label=above:{$-1$}] at (v2) {};
    \node[circle, draw, fill=white, inner sep=2pt, label=right:{$-1$}] at (v3) {};
    \node[circle, draw, fill=white, inner sep=2pt, label=right:{$-1$}] at (v4) {};
\end{tikzpicture} 

  \end{minipage} &  \begin{minipage}{.99\linewidth}\vspace{2pt}
  \centering
  \scalebox{.7}{
  $\begin{pmatrix}
 a+b & b-a & -b & 0 & 0\\
 b-a & a+b & -b & 0 & 0\\
 -b & -b & a+b & -a & -a\\
 0 & 0 & -a & a+b & a-b\\
 0 & 0 & -a & a-b & a+b
\end{pmatrix}$}
$a,b>0$ (Aff)
\end{minipage}
\\[2.8em] \hline

\stepcounter{rownum}\therownum &
 \begin{minipage}{0.99\linewidth}\centering

\begin{tikzpicture}[scale=0.6]
\coordinate (v0) at (-3.464, -1);
   \coordinate (v1) at (-3.464, 1);
    \coordinate (v2) at (-1.732, 0);
    \coordinate (v3) at (0, 1);
    \coordinate (v4) at (0, -1);

    % 边 v1--v2 (标签=2)
    \draw (v2) -- node[midway, above left, xshift=7pt] {$q^{-1}$} (v3);
    % 边 v1--v3 (标签=3)
    \draw (v2) -- node[midway, below left,xshift=6pt] {$q^{-1}$} (v4);
    % 边 v2--v3 (标签=4)  -- 垂直边，标签放在右侧
    \draw (v3) -- node[midway, right] {$q^{2}$} (v4);
    % 边 v2--v4 (标签=5)
    \draw (v1) -- node[midway, above,xshift=5pt] {$q^{-1}$} (v2);
\draw (v0) -- node[midway, below,xshift=5pt] {$q^{-1}$} (v2);
\draw (v0) -- node[midway, left] {$q^{2}$} (v1);
    % 顶点标签
    \node[circle, draw, fill=white, inner sep=2pt, label=left:{$-1$}] at (v0) {};
    \node[circle, draw, fill=white, inner sep=2pt, label=left:{$-1$}] at (v1) {};
    \node[circle, draw, fill=white, inner sep=2pt, label=above:{$q$}] at (v2) {};
    \node[circle, draw, fill=white, inner sep=2pt, label=right:{$-1$}] at (v3) {};
    \node[circle, draw, fill=white, inner sep=2pt, label=right:{$-1$}] at (v4) {};
\end{tikzpicture}

  \end{minipage} &  \begin{minipage}{.99\linewidth}\vspace{2pt}
  \centering
  \scalebox{.7}{
  $\begin{pmatrix}
 a+b & a-b & -a & 0 & 0\\
 a-b & a+b & -a & 0 & 0\\
 -a & -a & 2a & -a & -a\\
 0 & 0 & -a & a+b & a-b\\
 0 & 0 & -a & a-b & a+b
\end{pmatrix}
$}
$a,b>0$ (Aff)
\end{minipage}
\\[2.8em] \hline  
\end{longtable}    
\end{theor}

% {\color{red} bilinear forms for row 7, $j=0$, with different Dynkin diagrams:

% $j=0$, diagram with a triangle,
% two $-1$ labels (at vertices 4 and 5):
% \[ \begin{pmatrix} a & -a & 0 & 0 & 0 \\
% -a & 2a & -a & 0 & 0\\
% 0 & -a & 2a & -a & -a \\
% 0 & 0 & -a &  a+b & a-b \\
% 0 & 0 & -a & a-b & a+b
% \end{pmatrix}
% \]
% $j=0$, chain diagram with two $-1$ labels (at vertices 3 and 4):
% \[ \begin{pmatrix}
% a & -a & 0 & 0 & 0 \\
% -a & 2a & -a & 0 & 0\\
% 0 & -a & a+b & -b & 0 \\
% 0 & 0 & -b &  a+b & -2a \\
% 0 & 0 & 0 & -2a & 4a
% \end{pmatrix}
% \]
% $j=0$, chain diagram with two $-1$ labels (at vertices 2 and 3):
% \[ \begin{pmatrix}
% a & -a & 0 & 0 & 0 \\
% -a & a+b & -b & 0 & 0\\
% 0 & -b & a+b & -a & 0 \\
% 0 & 0 & -a &  2a & -2a \\
% 0 & 0 & 0 & -2a & 4a
% \end{pmatrix}
% \]
% $j=0$, chain diagram with exactly one $-1$ label (at vertex 2):
% \[ \begin{pmatrix}
% b & -b & 0 & 0 & 0 \\
% -b & a+b & -a & 0 & 0\\
% 0 & -a & 2a & -a & 0 \\
% 0 & 0 & -a &  2a & -2a \\
% 0 & 0 & 0 & -2a & 4a
% \end{pmatrix}
% \]

% $j=1$, chain diagram with exactly one $-1$ label (at vertex 3):
% \[ \begin{pmatrix}
% b & -b & 0 & 0 & 0 \\
% -b & 2b & -b & 0 & 0\\
% 0 & -b & a+b & -a & 0 \\
% 0 & 0 & -a &  2a & -2a \\
% 0 & 0 & 0 & -2a & 4a
% \end{pmatrix}
% \]

% }

\begin{proof}
It is straightforward to check that all diagrams in Table~\ref{tab:rank5} are in $\cA_5$. Let $\md$ be a non-Cartan type diagram in $\md$. If $\md'$ contains no triangle subdiagram for any $\md'$ Weyl equivalent to $\md$, then $\md$ is in Proposition~\ref{propo:allranknotriangle}, i.e., No.~1-4 in Table~\ref{tab:rank5}. Then
 by Proposition~\ref{propo:affinenotext4} and Proposition~\ref{propo:onlyconsidertriangle}, we only need to consider extensions of diagrams in Table~\ref{tab:rank4}, which are of finite type and not in the list of Proposition~\ref{propo:allranknotriangle}, i.e.,   
 \[\myDfour{q}{q}{-1}{-1}{\inv{q}}{\inv{q}}{\inv{q}}{q^2}\ \text{(I)},\myDfour{-1}{q}{-1}{-1}{\inv{q}}{\inv{q}}{\inv{q}}{q^2}\ \text{(II)},\myDfour{q^{-1}}{-1}{-1}{-1}{q}{q^{-1}}{q^{-1}}{q^2}\ \text{(III)},
 \]
 \[
 \myDfour{q}{-1}{-1}{-1}{\inv{q}}{q}{-1}{-\inv{q}}\ \text{(IV)},\myDfour{q^2}{-1}{-1}{q}{q^{-2}}{q^2}{\inv{q}}{\inv{q}} \ \text{(V)}.\]
 
 Again we denote the new vertex by 0. By Corollary~\ref{corol:twothreetrianglessquarenotext}, either 0 is connected with only one vertex, or the subdiagram of $\{0,1,2\}$ is a triangle. By Corollary~\ref{cor:rank3} (a) and Lemma~\ref{lemma:localinformation} (c), for diagrams in (I) to (III), 0 cannot be connected with 3 or 4. By Lemma~\ref{lemma:starpossibility}, 0 cannot only be connected with 2 for diagrams in (II), (IV), (V). Then we consider the remaining possibilities.

 (I). By Proposition~\ref{propo:onlyconsidertriangle} and Corollary~\ref{corol:norank2xisubdiagram},~\ref{cor:rank3} (c), the subdiagram of $\{0,1,2\}$ cannot be a triangle. If  1 is only connected with 2, then by Lemma~\ref{lemma:starpossibility}, $(q_{00},\tq_{02})=(q,\inv{q})$, i.e., $\md$ is in No.~8, Table~\ref{tab:rank5}. Then the remaining possibility is that 0 is only connected by 1. By checking Table~\ref{tab:rank4} for the subdiagram of $\{0,1,2,3\}$, we obtain that there are the following possibilities for $(q_{00},\tq_{01})$: $(q^2,q^{-2})$, $(q,\inv{q})$, $(s,\inv{q})$ where $s^2=q$, $(-1,\inv{q})$. They correspond to No.~6, No.~5 for $j=0$, No.~7 for $j=0$, No.~5 for $j=1$, respectively.

(II). If the subdiagram of $\{0,1,2\}$ is a triangle, by Corollary~\ref{cor:rank3} (c), $q_{00}=-1$.  By Proposition~\ref{propo:affinenotext4}, we only need to check Table 3, \cite{Hec09} for the possibility of the subdiagram of $\{0,2,3,4\}$. We see that the only possibility is  No.~13, Table~\ref{tab:rank5}.
 Assume that 0 is only connected with 1. Then by checking Table~\ref{tab:rank4}, $(q_{00},\tq_{01})$ can be $(q^{-2},q^{2})$, $(q^{-1},q)$,  $(s,q)$ where $s^2=q^{-1}$, $(-1,q)$.
 They correspond to the first diagram in No.~12 (up to Weyl equivalence), No.~5 for $j=2$, No.~7 for $j=1$, No.~5 for $j=1$ (up to Weyl equivalence),
 respectively.

(III). When the subdiagram of $\{0,1,2\}$ is a triangle, similar to the above case,  $q_{00}=-1$, then we see that it is impossible by Corollary~\ref{cor:rank3} (b) and Lemma~\ref{lemma:localinformation} (b). If 0 is only connected with 2, by Lemma~\ref{lemma:starpossibility}, the only possibility is in No.~9, Table~\ref{tab:rank5}.
Then  0 is only connected with 1. Similar to above cases, there are the following possibilities for $(q_{00},\tq_{01})$: $(q^{-2},q^{2})$, $(\inv{q},q)$, $(s,q)$ where $s^2=q^{-1}$, $(-1,q)$. They correspond to No.~8 (up to Weyl equivalence and replacing $q$ by $\inv{q}$), No.~5 for $j=3$, No.~7 for $j=2$, No.~5 for $j=2$ (up to Weyl equivalence), respectively.

(IV). If the subdiagram of $\{0,1,2\}$ is an triangle, then similarly $q_{00}=-1$, but by checking Table~\ref{tab:rank4}, none of the objects fits the subdiagram of $\{0,2,3,4\}$. By Corollary~\ref{cor:rank3} (a), 0 cannot be connected with 3. If 0 is connected with 1, 
the subdiagram of $\{0,1,2,4\}$ has an edge with a finite order label, by checking Table~\ref{tab:rank4}, obviously this is impossible. If 0 is connected with 4, by checking Table~\ref{tab:rank4} it is easy to see that the only possibility is No.~10.

(V). If the subdiagram of $\{0,1,2\}$ is a triangle, similarly  $q_{00}=-1$. Considering the subdiagram of $\{0,2,3\}$ we have $\tq_{02}=q^{-2}$, but this is impossible by Corollary~\ref{cor:rank3} (b). Assume that 0 is connected with 1, by applying $r_2$ and Corollary~\ref{cor:rank3} (a), we see that this is impossible. By Lemma~\ref{lemma:localinformation} (c), 0 cannot be connected with 4. The remaining case is that 0 is connected with 3. Checking Table~\ref{tab:rank4} for the subdiagram of $\{0,2,3,4\}$, the only possibility is No.~11.
\end{proof}

\begin{corol}\label{corol:rank5}
 Among non-Cartan type diagrams in $\cA_5$, the four diagrams in No.~8, 9, 12, 13 are the only ones which have a vertex connected by four edges. The diagrams in No.~12, 13 are the only ones with two triangle subdiagrams. The diagrams in No.~8, 9 are the only ones of that shape.
\end{corol}

\begin{proof}
 This result is obtained directly when determining the reflections of the Dynkin diagrams in Table~\ref{tab:rank5} for the proof of Theorem~\ref{theor:rank5}.   
\end{proof}

\begin{lemma}\label{lemma:F(5)(1)notext}
Diagrams in No.~8-13, Table~\ref{tab:rank5} are not extendable.  
\end{lemma}
\begin{proof}
We denote the extra vertex by 0.
First, we consider No.~10. By the proof of Theorem~\ref{theor:rank5}, the only possible extension of the subdiagram of $\{1,2,3,4\}$ is No.~10 itself, but considering the extension of the subdiagram of $\{2,3,4,5\}$, for the same reason,  we obtain a contradiction. The case of No.~11 is the same.

 Then we deal with the two diagrams in No.~12, 13 together. By Corollary~\ref{corol:twothreetrianglessquarenotext}, 0 can only be connected with one vertex. By the same argument as the proof of Proposition~\ref{propo:affinenotext4}, 0 cannot be connected with 1, 2, 4, 5. By Lemma~\ref{lemma:starpossibility}, 0 cannot be connected with 3. 

Finally, we consider the two diagrams in No.~8, 9. By Corollary~\ref{corol:twothreetrianglessquarenotext} and \ref{corol:rank5}, 0 can only be connected with one vertex. For both diagrams, similar to the proof of Proposition~\ref{propo:affinenotext4}, 0 cannot be connected with 4, 5. For No.~8, applying $r_3r_4$ and similarly, 0 cannot be connected with 1, 2. By Lemma~\ref{lemma:starpossibility}, if 0 is connected with 3, the only solution for $(q_{00},\tq_{03})$ is $(q,\inv{q})$. Applying $r_4$ and Lemma~\ref{lemma:localinformation} (b), we see that this is impossible. For No.~9,  by Lemma~\ref{lemma:localinformation} (c), 0 cannot be connected with 1, 2. By Lemma~\ref{lemma:starpossibility}, if 0 is connected with 3, the only solution for $(q_{00},\tq_{03})$ is $(\inv{q},q)$, but we get a contradiction by  Lemma~\ref{lemma:localinformation} (b).
\end{proof}

\begin{lemma}\label{lemma:ge5circlenotext}
Let $\md\in \cA_n,n\ge 5$ be a circle, then $\md$ is not extendable.    
\end{lemma}
\begin{proof} 
 We claim that either $\md$ is of Cartan type or in Proposition~\ref{propo:allranknotriangle} (3). The case of $n=5$ follows from direct checking Weyl equivalence classes in Theorem \ref{theor:rank5}. Generally if not, then after certain reflections, we must get a triangle subdiagram with three consecutive vertices on the circle. Then by Corollary~\ref{corol:rank5} and Lemma~\ref{lemma:F(5)(1)notext}, we obtain a contradiction.

 Assume that $\md$ is extendable, denote the extra vertex by 0, the extended diagram by $\bar{\md}$. 
 If $\md$ is of Cartan type, then by the above claim and the same argument as the proof of Lemma~\ref{lemma:4circlenoext}, $\md$ is not extendable. Then $\md$ is in Proposition~\ref{propo:allranknotriangle}. By Proposition~\ref{propo:onlyconsidertriangle}, Corollary~\ref{corol:twothreetrianglessquarenotext} and Lemma~\ref{lemma:F(5)(1)notext}, no triangle subdiagram can appear in $\bar{\md}$.  If 0 is connected with only one vertex, then by Proposition~\ref{propo:allranknotriangle}, up to Weyl equivalence at least one triangle subdiagram must appear, similarly, we see a contradiction. Otherwise, some smaller circle subdiagram will appear, then the lemma follows from an induction. 
\end{proof}
 
\begin{propo}\label{propo:nocirclesubdiagram}
 Assume that $\md\in \cA_n$ for $n\ge 5$ and is not of Cartan type, then $\md$ cannot have a proper circle subdiagram. 
\end{propo}
\begin{proof}
 Take $d\in \mathbb{N}$ and $d\ge 4$. Assume that $\md_0$ is a rank $d$ circle diagram, $\md\in \cA_n$ for some $n>d$ is a non-Cartan type diagram with $\md_0$ as a subdiagram. If $\md_0$ is not of Cartan type, then by Lemma~\ref{lemma:4circlenoext} and \ref{lemma:ge5circlenotext}, the proposition holds. The we consider the case that $\md_0$ is of Cartan type. By the same induction on $n$ as Proposition~\ref{propo:onlyconsidertriangle}, we see this is impossible.  
\end{proof}

\section{General rank semi-generic Dynkin diagrams
admitting all reflections}

In this section, we aim to determine $\cA_n$, $n\ge 6$. 

\begin{lemma}\label{lemma:affine5notext}
  Diagrams in No.~6, 7, Table~\ref{tab:rank5} are not extendable. 
\end{lemma}
\begin{proof}
Denote the extra vertex by 0.
First, by Corollary~\ref{corol:twothreetrianglessquarenotext} and Proposition~\ref{propo:nocirclesubdiagram}, either 0 is connected with two adjacent vertices among $\{1,2,3\}$, or 0  is  connected with only one vertex. If 0 is connected with two adjacent vertices, by Corollary~\ref{corol:rank5} and Lemma~\ref{lemma:F(5)(1)notext}, 0 can only be connected with 1, 2 together.
Meanwhile, similar to the argument in Proposition~\ref{propo:affinenotext4}, 0 cannot be connected with 4 or 5. By Corollary~\ref{corol:rank5} and Lemma~\ref{lemma:F(5)(1)notext}, 0 cannot be connected with 3. In summary, 0 can be connected with 1 or 2, or both. If the subdiagram of $\{0,1,2\}$ is a triangle, 
then the subdiagram of $\{0,1,2,3\}$ must be of finite type in Table~\ref{tab:rank4}. It is easy to see that this is impossible.
If 0 is only connected with 1. Obviously, for the diagram in No.~7 this is impossible. For the diagram in No.~6, after several reflections we would get a diagram which is bilaterally symmetric with the original, thus 0 cannot be connected with 1. If 0 is only connected with 2, by Lemma~\ref{lemma:starpossibility} and by applying $r_4$ if needed, we see it is impossible.
\end{proof}

Then we are going to study $\cA_n$, $n\ge 6$. Before this, we introduce three notation on the shape of diagrams. Assume that $\md$ is a rank $n,n\ge 6$ diagram. If $\md$ has the same shape as the left diagram (middle, right) below, then we say that $\md$ is of type I (II, III), respectively. Here, $\cdots \cdots$ denotes a subdiagram which is a path. 
\[
\begin{tikzpicture}[scale=0.4]
    % 中间省略号（无边框）
    \node (cap) at (0,0) {$\cdots\cdots$};

    % 右侧三角形（保持不变）
    \coordinate (right) at (cap.east);
    \coordinate (righttop) at ($(right)+(1.732,1)$);
    \coordinate (rightbottom) at ($(right)+(1.732,-1)$);
    \draw (right) -- (righttop);
    \draw (rightbottom) -- (right);
    \draw (righttop) -- (rightbottom);
    \fill[black] (right) circle (0.5pt);
    \node[circle, draw, fill=white, inner sep=2pt] at (righttop) {};
    \node[circle, draw, fill=white, inner sep=2pt] at (rightbottom) {};
\end{tikzpicture}\ \ \ 
\begin{tikzpicture}[scale=0.4]
    % 中间节点改为省略号（无框）
    \node (cap) at (0,0) {$\cdots \cdots$};

    % 左侧两个点（上下对称）
    \coordinate (lefttop) at ($(cap.west)+(-1.732,1)$);
    \coordinate (leftbottom) at ($(cap.west)+(-1.732,-1)$);
    \draw (cap.west) -- (lefttop);
    \draw (leftbottom) -- (cap.west);
    \node[circle, draw, fill=white, inner sep=2pt] at (lefttop) {};
    \node[circle, draw, fill=white, inner sep=2pt] at (leftbottom) {};

    % 右侧三角形
    \coordinate (right) at (cap.east);
    \coordinate (righttop) at ($(right)+(1.732,1)$);
    \coordinate (rightbottom) at ($(right)+(1.732,-1)$);
    \draw (right) -- (righttop);
    \draw (rightbottom) -- (right);
    \draw (righttop) -- (rightbottom);
    \fill[black] (right) circle (0.5pt);
    \node[circle, draw, fill=white, inner sep=2pt] at (righttop) {};
    \node[circle, draw, fill=white, inner sep=2pt] at (rightbottom) {};
\end{tikzpicture}\ \ \ 
\begin{tikzpicture}[scale=0.4]
    % 中间省略号（无边框）
    \node (cap) at (0,0) {$\cdots \cdots$};

    % 左侧两个点（上下对称）
    \coordinate (lefttop) at ($(cap.west)+(-1.732,1)$);
    \coordinate (leftbottom) at ($(cap.west)+(-1.732,-1)$);
    \draw (cap.west) -- (lefttop);
    \draw (leftbottom) -- (cap.west);
    \draw (lefttop) -- (leftbottom);   % 新增：左侧两点相连，形成三角形
    \node[circle, draw, fill=white, inner sep=2pt] at (lefttop) {};
    \node[circle, draw, fill=white, inner sep=2pt] at (leftbottom) {};

    % 右侧三角形（保持不变）
    \coordinate (right) at (cap.east);
    \coordinate (righttop) at ($(right)+(1.732,1)$);
    \coordinate (rightbottom) at ($(right)+(1.732,-1)$);
    \draw (right) -- (righttop);
    \draw (rightbottom) -- (right);
    \draw (righttop) -- (rightbottom);
    \fill[black] (right) circle (0.5pt);
    \node[circle, draw, fill=white, inner sep=2pt] at (righttop) {};
    \node[circle, draw, fill=white, inner sep=2pt] at (rightbottom) {};
\end{tikzpicture}
\]
Denote the Weyl equivalence class of $\md$ by $\mathfrak{D}$. We say $\mathfrak{D}$ is of type III if in $\mathfrak{D}$ there exists a diagram of type III.
We say $\mathfrak{D}$ is of type II if in $\mathfrak{D}$ there exists a diagram of type II and no diagrams are of type III. We say $\mathfrak{D}$ is of type I if in $\mathfrak{D}$ there exists a diagram of type I and no diagrams are of type II or III. 

%In addition, 
%assume that a diagram $\md$ is Weyl equivalent to one of the diagrams in No.~2-8, and $\md$ has at least one triangle subdiagram, then it is straightforward to check that $\md$ is of Type I, II, or III.

\begin{theor} \label{th:main6}
   Let $n\in \mathbb{N}$ and $n\ge 6$. The set $\cA_n$ consists of Cartan type diagrams and diagrams Weyl equivalent to one of those in Table~\ref{tab:rankn}. Moreover, diagrams in No.~6-12 are not extendable.

\begin{longtable}{
     >{\centering\arraybackslash}p{0.6cm}
    |>{\raggedright\arraybackslash}p{\dimexpr\linewidth - 0.6cm - 3.5cm - 6\tabcolsep\relax}
    |>{\centering\arraybackslash}p{3.5cm}
    }
    \caption{In each diagram, the labels generate an infinite subgroup of $\fie^{\times}$. Each diagram in the table for a fixed $j$ is a representative of a Weyl equivalence class and of the same type as its Weyl equivalence class.}\label{tab:rankn}  \\
\hline 
\text{No.} & \text{Dynkin diagrams and the type} & \text{symm.~bilinear form} \\ \hline
\endfirsthead
\hline
\text{No.} & \text{Dynkin diagrams and the type} & \text{symm.~bilinear form} \\ \hline
\endhead
\hline
\endlastfoot
\setcounter{rownum}{0}

\stepcounter{rownum}\therownum &
 \begin{minipage}{.99\linewidth}\vspace{8pt}
 \centering
 \mycapsule{$C(n,q;1,2,\cdots,j)$}\\
 \vspace{0.2cm}$1\le j\le \frac{n+1}{2}$
  \end{minipage} &  $\begin{matrix}    
  T^n_j(b,a)\\
  j=1:a,a+nb>0;\\
  j>1:a,b>0\\
  \text{(Fin)}
  \end{matrix}$
  \\[2em] \hline

\stepcounter{rownum}\therownum &
 \begin{minipage}{.99\linewidth}\vspace{5pt}
 \centering
\myBcapsule{$C(n-1,q^2;1,2,\cdots,j)$}{q^{-2}}{q}\\ \vspace{0.2cm} $1\le j \le \frac{n}{2}$
  \end{minipage} &
  $\left(\begin{array}{c|c}
  T^{n-1}_j(b,a) &
  \begin{matrix} 0 \\
  \vdots \\ 0 \\ -a 
  \end{matrix}\\
  \hline
  0\cdots 0\,-a & a
  \end{array}\right)$
  $a,b>0$ (Fin)
  \\[2.5em] \hline
  \stepcounter{rownum}\therownum &
 \begin{minipage}{.99\linewidth}\vspace{8pt}
 \centering
\myring{C(n-1,q;1,2,$\cdots, j$)} \\ \vspace{0.2cm} $1\le j \le \frac{n}{2}$
  \end{minipage} &  
$\left(\begin{array}{c|c}
a+b & -b\,0\,\cdots \, 0 \,-a\\
\hline
\begin{matrix}
  -b\\0\\ \vdots \\0\\-a
\end{matrix} & T^{n-1}_j(b,a)
\end{array}\right)$
$j=1:a,a+nb-b>0$;
$j\ne 1:a,b>0$ (Aff)
  \\[6.0em] \hline

\stepcounter{rownum}\therownum &
 \begin{minipage}{.99\linewidth}\vspace{8pt}
 \centering
 \myaffcapsule{\pm \inv{q}}{q^{2}}{C(n-2,$q^2$;1,2,$\cdots,j$)}{q^{-2}}{q}\\ \vspace{0.2cm} $1\le j\le \frac{n-1}{2}$
  \end{minipage} & 
  \scalebox{.7}{
  $\left(\begin{array}{c|c|c}
  b & -b\;0\cdots 0 & 0\\
  \hline
  \begin{matrix} -b \\ 0 \\
  \vdots \\ 0 \end{matrix}
  & T^{n-2}_j(b,a) &
  \begin{matrix} 0 \\
  \vdots \\ 0 \\ -a 
  \end{matrix}\\
  \hline
  0 & 0\cdots 0\,-a & a
  \end{array}\right)$
  }
  $a,b>0$ (Aff)
  \\[3.5em] \hline

\stepcounter{rownum}\therownum &
 \begin{minipage}{0.99\linewidth}\centering
\capsuletriangle{$C(n-2,q;1,\cdots, j)$}{\inv{q}}{-1}{q^2}{-1}{\inv{q}} $0\le j\le n-2$, $\mathrm{Type \ I}$
  \end{minipage} &  
  \scalebox{.7}{
  $\left(\begin{array}{c|cc}
   T^{n-2}_j(b,a) & \begin{matrix}
       0\\ \vdots \\ 0 \\ -a
   \end{matrix} &
   \begin{matrix}
       0\\ \vdots \\ 0 \\ -a
   \end{matrix}\\
   \hline
   0\cdots 0\,-a & a+b & a-b\\
   0\cdots 0\,-a & a-b & a+b
  \end{array}\right)$}
  $a,b>0$ (Fin)
\\[3.5em] \hline

\stepcounter{rownum}\therownum &
 \begin{minipage}{0.99\linewidth}\centering
\generalaffine{q^2}{q^{-2}}{$C(n-3,q;)$}{\inv{q}}{-1}{q^2}{-1}{\inv{q}}\\ $\mathrm{Type \ I}$
  \end{minipage} &  \begin{minipage}{.99\linewidth}\vspace{2pt}
  \centering
\scalebox{.7}{
$\left(
\begin{array}{c|c|cc}
  4a & -2a \;0\cdots 0 & 0 & 0
  \\
  \hline
  \begin{matrix}
      -2a \\ 0\\
      \vdots \\ 0
  \end{matrix}
  & T^{n-3}_1(a,a) &
  \begin{matrix}
    0\\ \vdots \\ 0 \\ -a
  \end{matrix}
  &
  \begin{matrix}
    0\\ \vdots \\ 0 \\ -a
  \end{matrix}
  \\
  \hline 
  0 & 0 \cdots 0\;-a & a+b &
  a-b\\
  0 & 0 \cdots 0\;-a & a-b &
  a+b
\end{array}
\right)$}
$a,b>0$ (Aff)
\end{minipage}
\\[3.5em] \hline

\stepcounter{rownum}\therownum &
 \begin{minipage}{0.99\linewidth}\centering
\generalaffine{q^{-\epsilon}}{q^{2\epsilon}}{$C(n-3,q^2;1,\cdots, j)$}{q^{-2}}{-1}{q^4}{-1}{q^{-2}} $0\le j\le n-3,\ \epsilon=(-1)^{\delta_{0,j}}$,
$\mathrm{Type \ I}$
  \end{minipage} &  \begin{minipage}{.99\linewidth}\vspace{2pt}
  \centering
\scalebox{.7}{
$\left(
\begin{array}{c|cc}
  \begin{matrix}    
  T^{n-2}_{j+1}(b,a)\\
  -bE_{11}
  \end{matrix}
  &
  \begin{matrix}
    0\\ \vdots \\ 0 \\ -a
  \end{matrix}
  &
  \begin{matrix}
    0\\ \vdots \\ 0 \\ -a
  \end{matrix}
  \\
  \hline 
  0 \cdots 0\;-a & a+b &
  a-b\\
  0 \cdots 0\;-a & a-b &
  a+b
\end{array}
\right)$}
$a,b>0$ (Aff)
\end{minipage}
\\[3.3em] \hline

\stepcounter{rownum}\therownum &
 \begin{minipage}{0.99\linewidth}\centering
\begin{tikzpicture}[scale=0.6]
    \node[draw, rectangle, rounded corners=0.35cm, inner sep=4pt, minimum height=0.7cm] (cap) at (0,0) {$C(n-4,q;1,\cdots,n-4)$};

    % ---- 左侧两个点（上下对称） ----
    \coordinate (lefttop) at ($(cap.west)+(-1.732,1)$);
    \coordinate (leftbottom) at ($(cap.west)+(-1.732,-1)$);

    % 两条斜边
    \draw (cap.west) -- node[midway, above] {$q$} (lefttop);
    \draw (leftbottom) -- node[midway, below] {$q$} (cap.west);

    % 两个点（空心圆 + 左侧标签）
    \node[circle, draw, fill=white, inner sep=2pt, label=left:{$\inv{q}$}] at (lefttop) {};
    \node[circle, draw, fill=white, inner sep=2pt, label=left:{$\inv{q}$}] at (leftbottom) {};

    % ---- 右侧三角形（与原来相同） ----
    \coordinate (right) at (cap.east);
    \coordinate (righttop) at ($(right)+(1.732,1)$);
    \coordinate (rightbottom) at ($(right)+(1.732,-1)$);

    \draw (right) -- node[midway, above left] {$\inv{q}$} (righttop);
    \draw (rightbottom) -- node[midway, below left] {$\inv{q}$} (right);
    \draw (righttop) -- node[midway, right] {$q^2$} (rightbottom);

    % 右顶点（实心点）
    \fill[black] (right) circle (0.5pt);
    % 右上、右下点（空心圆 + 右侧标签）
    \node[circle, draw, fill=white, inner sep=2pt, label=right:{$-1$}] at (righttop) {};
    \node[circle, draw, fill=white, inner sep=2pt, label=right:{$-1$}] at (rightbottom) {};
  \end{tikzpicture}
$\mathrm{Type \ II}$
  \end{minipage} &  \begin{minipage}{.99\linewidth}\vspace{2pt}
  \centering
\scalebox{.7}{
$\left(
\begin{array}{c|c|cc}
  2b & 0\,-b\,0\cdots 0 & 0 & 0
  \\
  \hline
  \begin{matrix}
      0\\-b\\ 0\\
      \vdots \\ 0
  \end{matrix}
  & T^{n-3}_{n-3}(b,a) &
  \begin{matrix}
    0\\0\\ \vdots \\ 0 \\ -a
  \end{matrix}
  &
  \begin{matrix}
   0\\ 0\\ \vdots \\ 0 \\ -a
  \end{matrix}
  \\
  \hline 
  0 & 0 \cdots 0\,0\,-a & a+b &
  a-b\\
  0 & 0 \cdots 0\,0\,-a & a-b &
  a+b
\end{array}
\right)$}
$a,b>0$ (Aff)
\end{minipage}
\\[3.9em] \hline

\stepcounter{rownum}\therownum &
 \begin{minipage}{0.99\linewidth}\centering
\begin{tikzpicture}[scale=0.6]
    \node[draw, rectangle, rounded corners=0.35cm, inner sep=4pt, minimum height=0.7cm] (cap) at (0,0) {$C(n-4,q;)$};

    % ---- 左侧两个点（上下对称） ----
    \coordinate (lefttop) at ($(cap.west)+(-1.732,1)$);
    \coordinate (leftbottom) at ($(cap.west)+(-1.732,-1)$);

    % 两条斜边
    \draw (cap.west) -- node[midway, above, xshift=5pt] {$\inv{q}$} (lefttop);
    \draw (leftbottom) -- node[midway, below, xshift=5pt] {$\inv{q}$} (cap.west);

    % 两个点（空心圆 + 左侧标签）
    \node[circle, draw, fill=white, inner sep=2pt, label=left:{$q$}] at (lefttop) {};
    \node[circle, draw, fill=white, inner sep=2pt, label=left:{$q$}] at (leftbottom) {};

    % ---- 右侧三角形（与原来相同） ----
    \coordinate (right) at (cap.east);
    \coordinate (righttop) at ($(right)+(1.732,1)$);
    \coordinate (rightbottom) at ($(right)+(1.732,-1)$);

    \draw (right) -- node[midway, above left] {$\inv{q}$} (righttop);
    \draw (rightbottom) -- node[midway, below left] {$\inv{q}$} (right);
    \draw (righttop) -- node[midway, right] {$q^2$} (rightbottom);

    % 右顶点（实心点）
    \fill[black] (right) circle (0.5pt);
    % 右上、右下点（空心圆 + 右侧标签）
    \node[circle, draw, fill=white, inner sep=2pt, label=right:{$-1$}] at (righttop) {};
    \node[circle, draw, fill=white, inner sep=2pt, label=right:{$-1$}] at (rightbottom) {};
  \end{tikzpicture}\\
$\mathrm{Type \ II}$
  \end{minipage} &  \begin{minipage}{.99\linewidth}\vspace{2pt}
  \centering
\scalebox{.7}{
$\left(
\begin{array}{c|c|cc}
  2a & 0\,-a\,0\cdots 0 & 0 & 0
  \\
  \hline
  \begin{matrix}
      0\\-a\\ 0\\
      \vdots \\ 0
  \end{matrix}
  & T^{n-3}_1(a,a) &
  \begin{matrix}
    0\\0\\ \vdots \\ 0 \\ -a
  \end{matrix}
  &
  \begin{matrix}
   0\\ 0\\ \vdots \\ 0 \\ -a
  \end{matrix}
  \\
  \hline 
  0 & 0 \cdots 0\,0\,-a & a+b &
  a-b\\
  0 & 0 \cdots 0\,0\,-a & a-b &
  a+b
\end{array}
\right)$}
$a,b>0$ (Aff)
\end{minipage}
\\[3.9em] \hline

\stepcounter{rownum}\therownum &
 \begin{minipage}{0.99\linewidth}\centering
\begin{tikzpicture}[scale=0.6]
    \node[draw, rectangle, rounded corners=0.35cm, inner sep=4pt, minimum height=0.7cm] (cap) at (0,0) {$C(n-4,q;1,\cdots, j)$};

    % ---- 左侧 ----
    \coordinate (left) at (cap.west);
    \coordinate (lefttop) at ($(left)+(-1.732,1)$);
    \coordinate (leftbottom) at ($(left)+(-1.732,-1)$);

    % 三条边先画
    \draw (cap.west) -- node[midway, above right] {$q$} (lefttop);
    \draw (leftbottom) -- node[midway, below right] {$q$} (cap.west);
    \draw (lefttop) --node[midway, left]{$q^{-2}$} (leftbottom);

    % 圆点后画（fill=white 会自然遮住线段端点）
    \node[circle, draw, fill=white, inner sep=2pt, label=left:{$-1$}] at (lefttop) {};
    \node[circle, draw, fill=white, inner sep=2pt, label=left:{$-1$}] at (leftbottom) {};

    % ---- 右侧 ----
    \coordinate (right) at (cap.east);
    \coordinate (righttop) at ($(right)+(1.732,1)$);
    \coordinate (rightbottom) at ($(right)+(1.732,-1)$);

    \draw (right) -- node[midway, above left] {$\inv{q}$} (righttop);
    \draw (rightbottom) -- node[midway, below left] {$\inv{q}$}(right);
    \draw (righttop) --node[midway, right] {$q^2$} (rightbottom);

    \fill[black] (left)  circle (0.5pt);
    \fill[black] (right) circle (0.5pt);

    \node[circle, draw, fill=white, inner sep=2pt, label=right:{$-1$}] at (righttop) {};
    \node[circle, draw, fill=white, inner sep=2pt, label=right:{$-1$}] at (rightbottom) {};
\end{tikzpicture} $1\le j\le \frac{n-3}{2}$,
$\mathrm{Type \ III}$
  \end{minipage} &  \begin{minipage}{.99\linewidth}\vspace{2pt}
  \centering
\scalebox{.7}{
$\left(
\begin{array}{cc|c|cc}
  a+b & b-a & -b\,0\cdots 0 & 0 & 0
  \\
  b-a & a+b & -b\,0\cdots 0 & 0 & 0
  \\
  \hline
  \begin{matrix}
      -b\\ 0\\
      \vdots \\ 0
  \end{matrix}
&
  \begin{matrix}
      -b\\ 0\\
      \vdots \\ 0
  \end{matrix}
  & T^{n-4}_j(b,a) &
  \begin{matrix}
    0\\0\\ \vdots \\ 0 \\ -a
  \end{matrix}
  &
  \begin{matrix}
   0\\ 0\\ \vdots \\ 0 \\ -a
  \end{matrix}
  \\
  \hline 
  0 & 0 & 0 \cdots 0\,-a & a+b &
  a-b\\
  0 & 0 & 0 \cdots 0\,-a & a-b &
  a+b
\end{array}
\right)$}
$a,b>0$ (Aff)
\end{minipage}
\\[4.5em] \hline

\stepcounter{rownum}\therownum &
 \begin{minipage}{0.99\linewidth}\centering
\begin{tikzpicture}[scale=0.6]
    \node[draw, rectangle, rounded corners=0.35cm, inner sep=4pt, minimum height=0.7cm] (cap) at (0,0) {$C(n-4,q;)$};

    % ---- 左侧 ----
    \coordinate (left) at (cap.west);
    \coordinate (lefttop) at ($(left)+(-1.732,1)$);
    \coordinate (leftbottom) at ($(left)+(-1.732,-1)$);

    % 三条边先画
    \draw (cap.west) -- node[midway, above right] {$\inv{q}$} (lefttop);
    \draw (leftbottom) -- node[midway, below right] {$\inv{q}$} (cap.west);
    \draw (lefttop) --node[midway, left]{$q^{2}$} (leftbottom);

    % 圆点后画（fill=white 会自然遮住线段端点）
    \node[circle, draw, fill=white, inner sep=2pt, label=left:{$-1$}] at (lefttop) {};
    \node[circle, draw, fill=white, inner sep=2pt, label=left:{$-1$}] at (leftbottom) {};

    % ---- 右侧 ----
    \coordinate (right) at (cap.east);
    \coordinate (righttop) at ($(right)+(1.732,1)$);
    \coordinate (rightbottom) at ($(right)+(1.732,-1)$);

    \draw (right) -- node[midway, above left] {$\inv{q}$} (righttop);
    \draw (rightbottom) -- node[midway, below left] {$\inv{q}$}(right);
    \draw (righttop) --node[midway, right] {$q^2$} (rightbottom);

    \fill[black] (left)  circle (0.5pt);
    \fill[black] (right) circle (0.5pt);

    \node[circle, draw, fill=white, inner sep=2pt, label=right:{$-1$}] at (righttop) {};
    \node[circle, draw, fill=white, inner sep=2pt, label=right:{$-1$}] at (rightbottom) {};
\end{tikzpicture}\\
$\mathrm{Type \ III}$
  \end{minipage} &  \begin{minipage}{.99\linewidth}\vspace{2pt}
  \centering
\scalebox{.7}{
$\left(
\begin{array}{cc|c|cc}
  a+b & a-b & -a\,0\cdots 0 & 0 & 0
  \\
  a-b & a+b & -a\,0\cdots 0 & 0 & 0
  \\
  \hline
  \begin{matrix}
      -a\\ 0\\
      \vdots \\ 0
  \end{matrix}
&
  \begin{matrix}
      -a\\ 0\\
      \vdots \\ 0
  \end{matrix}
  & T^{n-4}_1(a,a) &
  \begin{matrix}
    0\\0\\ \vdots \\ 0 \\ -a
  \end{matrix}
  &
  \begin{matrix}
   0\\ 0\\ \vdots \\ 0 \\ -a
  \end{matrix}
  \\
  \hline 
  0 & 0 & 0 \cdots 0\,-a & a+b &
  a-b\\
  0 & 0 & 0 \cdots 0\,-a & a-b &
  a+b
\end{array}
\right)$}
$a,b>0$ (Aff)
\end{minipage}
\\[4.5em] \hline  

\stepcounter{rownum}\therownum &
 \begin{minipage}{0.99\linewidth}\centering
\begin{tikzpicture}[scale=0.6]
    \node[draw, rectangle, rounded corners=0.35cm, inner sep=4pt, minimum height=0.7cm] (cap) at (0,0) {$C(n-4,q;2,\cdots, j)$};

    % ---- 左侧 ----
    \coordinate (left) at (cap.west);
    \coordinate (lefttop) at ($(left)+(-1.732,1)$);
    \coordinate (leftbottom) at ($(left)+(-1.732,-1)$);

    % 三条边先画
    \draw (cap.west) -- node[midway, above right] {$\inv{q}$} (lefttop);
    \draw (leftbottom) -- node[midway, below right] {$\inv{q}$} (cap.west);
    \draw (lefttop) --node[midway, left]{$q^{2}$} (leftbottom);

    % 圆点后画（fill=white 会自然遮住线段端点）
    \node[circle, draw, fill=white, inner sep=2pt, label=left:{$-1$}] at (lefttop) {};
    \node[circle, draw, fill=white, inner sep=2pt, label=left:{$-1$}] at (leftbottom) {};

    % ---- 右侧 ----
    \coordinate (right) at (cap.east);
    \coordinate (righttop) at ($(right)+(1.732,1)$);
    \coordinate (rightbottom) at ($(right)+(1.732,-1)$);

    \draw (right) -- node[midway, above left] {$\inv{q}$} (righttop);
    \draw (rightbottom) -- node[midway, below left] {$\inv{q}$}(right);
    \draw (righttop) --node[midway, right] {$q^2$} (rightbottom);

    \fill[black] (left)  circle (0.5pt);
    \fill[black] (right) circle (0.5pt);

    \node[circle, draw, fill=white, inner sep=2pt, label=right:{$-1$}] at (righttop) {};
    \node[circle, draw, fill=white, inner sep=2pt, label=right:{$-1$}] at (rightbottom) {};
\end{tikzpicture} $2\le j\le n-4$,
$\mathrm{Type \ III}$
  \end{minipage} &  \begin{minipage}{.99\linewidth}\vspace{2pt}
  \centering
\scalebox{.7}{
$\left(
\begin{array}{ccc|c|cc}
  c_+ & c_- & -a & 0\cdots 0 & 0 & 0
  \\
  c_- & c_+ & -a & 0\cdots 0 & 0 & 0
  \\
  -a & -a & c_+ & -b\;0\cdots 0 & 0 & 0
  \\
  \hline
  \begin{matrix}
      0 \\ 0 \\
      \vdots \\ 0
  \end{matrix}
&
  \begin{matrix}
      0 \\ 0\\
      \vdots \\ 0
  \end{matrix}
  &
  \begin{matrix}
      -b \\ 0\\
      \vdots \\ 0
  \end{matrix}
  & T^{n-5}_{j-1}(b,a) &
  \begin{matrix}
    0\\ \vdots \\ 0 \\ -a
  \end{matrix}
  &
  \begin{matrix}
   0\\ \vdots \\ 0 \\ -a
  \end{matrix}
  \\
  \hline 
  0 & 0 & 0 & 0 \cdots 0\,-a & c_+ &
  c_-\\
  0 & 0 & 0 & 0 \cdots 0\,-a & c_- &
  c_+
\end{array}
\right)$}
$a,b>0$, $c_+=a+b$, $c_-=a-b$ (Aff)
\end{minipage}
\\[5.0em] \hline 
\end{longtable}    

  \end{theor}
\begin{proof}
 It is straightforward to check that the listed diagrams are in $\cA_n$. Moreover, it is straightforward to check that if a diagram is Weyl equivalent to one of the diagrams in No.~5-12 and with a triangle subdiagram, then it must be of Type I or II or III.
 Assume that $\md$ is a non-Cartan type diagram in $\cA_n$. If $\md'$ contains no subdiagram for any $\md'$ Weyl equivalent to $\md$, then $\md$ is considered in Proposition~\ref{propo:allranknotriangle}, i.e., No~1-4 in Table~\ref{tab:rankn}.

 We prove the theorem by induction.
First, we study the case of $n=6$, as the starting point of induction.

 \textit{The case of n=6}. By Proposition~\ref{propo:onlyconsidertriangle}, Theorem~\ref{theor:rank5}, Lemma~\ref{lemma:F(5)(1)notext} and Lemma~\ref{lemma:affine5notext}, all non-Cartan type diagrams in $\cA_6$ and not in Proposition~\ref{propo:allranknotriangle} are extensions of No.~2 in Table~\ref{tab:rank5}, i.e., 
 \[\capsuletriangle{$C(3,q;1,\cdots, k)$}{\inv{q}}{-1}{q^2}{-1}{\inv{q}},\ 0\le k\le 3.\]
 We denote the extra vertex by 0 and study all the possible extensions. By the same argument as in Lemma~\ref{lemma:affine5notext}, 0 can only be connected with 1 or 2, or both.

   \textit{Case 1.} 0 is only connected with 1. Note that the subdiagram of $\{0,1,2,3,4\}$ must be in $\cA_5$, by direct checking, we see that either the subdiagram of $\{0,1,2,3\}$ is still a simple chain, or $(q_{00},\tq_{01})=(s,q^{\epsilon})$ for $s^2=q^{-\epsilon}$, or $(q^{ -2\epsilon},q^{2\epsilon })$, where $\epsilon=(-1)^{\delta_{0,k}}$. If $(q_{00},\tq_{01})\neq (q^{ -2\epsilon},q^{2\epsilon })$, they correspond to No.~5, No.~7, respectively. Then we discuss the case that $(q_{00},\tq_{01})=(q^{ -2\epsilon},q^{2\epsilon })$. If $k=0$, it is No.~6. If $k=1,2$, it is Weyl equivalent to No.~10 for $j=1,2$, respectively. However, they are the same up to a flip and replacing $q$ by $\inv{q}$. If $k=3$, it is Weyl equivalent to No.~9, replacing $q$ by $\inv{q}$.

  \textit{Case 2.} The subdiagram of $\{0,1,2\}$ is a triangle. By Corollary~\ref{cor:rank3} (c), this is only possible if $k=1$ or $k=2$, and we have $q_{00}=-1$. Moreover, the subdiagram of $\{0,1,2,3,4\}$ should be in No.~5, Table~\ref{tab:rank5}, then the only possibility is that $k=1$,
     $\tq_{01}=q^{2}$, $\tq_{02}=\inv{q}$, which is No.~11.

  \textit{Case 3.}  0 is only connected with 2. The subdiagram of $\{0,1,2,3,4\}$ must be Weyl equivalent to  No.~5, Table~\ref{tab:rank5}. Checking the Weyl equivalence class of it, we see that $(q_{00},\tq_{02})=(q_{11},\tq_{12})$ and moreover $\ord{q_{00}}=\infty$. Thus in this setting we exclude $k=1$. If $k=0$, we get No.~9. If $k=2$, it is Weyl equivalent to No.~12 for $j=2$. If $k=3$, we get No.~8. Then the work for $\cA_6$ is done.

     Then we prove that for $n=6$, the diagrams in No.~6-12 are not extendable. 
     By Corollary~\ref{corol:twothreetrianglessquarenotext} and Proposition~\ref{propo:nocirclesubdiagram}, either 0 is connected with only one vertex, or the subdiagram of 0 and two adjacent vertices is a triangle, and this triangle
     does not share any edge with the other triangles.  By Lemma~\ref{lemma:F(5)(1)notext}, it is easy to see that No.~10, 11, 12 are not extendable. Then We consider No.~6-9.
    
      Assume that 0 is connected with more than one vertex. Then again by and the non-extendability of No.~10, 11, 12, we see this is impossible for No.~8, 9. For No.~6, 7, similarly, the only possibility is that the subdiagram of $\{0,1,2\}$ is a triangle. But this is impossible by the same argument in the proof of Lemma~\ref{lemma:affine5notext}.

     Assume that 0 is only connected with one vertex. Similarly, 0 can only be connected with 1 or 2, or additionally 3 for No.~8, 9. For No.~8, 9, after several reflections, it is easy to see that $-1$ will appear as the label of vertex 3, and then by Lemma~\ref{lemma:localinformation}  (c), 0 cannot be connected with 1 or 2. If 0 is connected with 3, by a similar argument as \textit{Case 3}, we have $(q_{00},\tq_{03})=(q_{11},\tq_{13})$, but by Lemma~\ref{lemma:localinformation} (b), we see a contradiction, and moreover, this argument can also be applied for No.~6, 7.

     %Again by Lemma~\ref{lemma:F(5)(1)notext}, it is impossible for type III in (c).
    %For type II, similarly, the only possibility is that 0 is connected with 1 or 2 or 3. It is easy to see that after applying several reflections, $q_{33}$ will be $-1$. Then by Lemma~\ref{lemma:localinformation} (d), 0 cannot be connected with 1 or 2. Then we assume that 0 is connected with 3. It is easy to see that in $\cA_6$, if a subdiagram is of the form
    %\begin{tikzpicture}[scale=0.5]
    %\node (cap) at (0,0) {$\cdots\cdots$};

    %\coordinate (righttop)    at ($(cap.east)+(1.2, 0.5)$);
    %\coordinate (rightbottom) at ($(cap.east)+(1.2,-0.5)$);

    %\draw (cap.east) -- (righttop);
    %\draw (cap.east) -- (rightbottom);

    %\node[circle, draw, fill=white, inner sep=2pt] at (righttop) {};
    %\node[circle, draw, fill=white, inner sep=2pt] at (rightbottom) {};
%\end{tikzpicture}, then it must be vertically symmetric, i.e. $(q_{00},\tq_{03})=(q_{11},\tq_{13})=(q_{22},\tq_{23})$.
    %Then again by applying several reflections such that $q_{33}=-1$, and Lemma~\ref{lemma:localinformation} (b), we see a contradiction. 
     %For type I, obviously 0 can only be connected with 1 or 2. 
     %First assume that 0 is connected with 1. Then it is easy to see that for the first two diagrams this is impossible. For the third one, by checking $\cA_6$ for the subdiagram of $\{0,1,2,3,4,5\}$, we see that it is also impossible.  
     %Then consider the subdiagram of $\{0,1,2,3,4,5\}$ and comparing $\cA_6$, we see this is impossible.

    Then assume that the theorem holds for $n=k$, we consider $n=k+1$. By Proposition~\ref{propo:onlyconsidertriangle} and induction hypothesis, all non-Cartan type diagrams in $\cA_{k+1}$ and not in Proposition~\ref{propo:allranknotriangle} are extensions of No.~5 for $n=k$.
    Then by the same arguments as the case $n=6$, we can get No.~5-12 for $n=k+1$.
     Again by induction hypothesis and the same arguments as the non-extendability of No.~6-12 for $n=6$, we can get the non-extendability of No.~6-12 for $n=k+1$.
\end{proof}

Based on the classification of Dynkin diagrams in $\cA_n$, $n\ge 2$, we are now able to determine all connected semi-generic Dynkin diagrams with affine arithmetic root system. We start with an observation following from the classification.

\begin{corol}\label{corol:finiteWeylclass}
 Let $\md$ be the Dynkin diagram of a finite-dimensional braided vector space of diagonal type. If $\md$ admits all reflections, then
 the small Cartan graph of $\md$ has finitely many points.
\end{corol}

\begin{proof}
Without loss of generality, $\md$ is connected.
  If all parameters of $\md$ have finite order, then there exists $N\in \Nat$ such that $q_{ii}^N=1$ and $\tilde q_{ij}^N=1$ for all $i,j\in I$. By the formulas in Section~\ref{sec:semigeneric} it follows that all reflections of $\md$ have vertex and edge labels $q$ with $q^N=1$. Thus the small Cartan graph of $\md$ has finitely many (at most $N^{n(n+1)/2}$, where $n$ is the number of vertices of $\md$,) points.
  
  Assume now that $\md$ is semi-generic. If $\md$ is of Cartan type, then the small Cartan graph has only one point. Otherwise $\md$ is Weyl equivalent to one of the diagrams in Tables~\ref{tab:rank2}, \ref{tab:rank3},  \ref{tab:rank4}, \ref{tab:rank5}, and \ref{tab:rankn}. In the proofs of the corresponding Propositions and Theorems we had to check that the arising Dynkin diagrams admit all reflections. In each case, this calculation resulted in finitely many diagrams. Therefore the corollary holds.
\end{proof}

\begin{theor}  \label{th:semi-generic}
 Any connected semi-generic Dynkin diagram admitting all reflections is of Cartan type or has a finite or an affine arithmetic root system.
\end{theor}

\begin{proof}
  Let $\md$ be a connected semi-generic Dynkin diagram admitting all reflections, and let $\cG$ be its small Cartan graph. Then $\cG$ is indecomposable since $\md$ is connected. Assume that $\md$ is not of Cartan type. Then $\md$ has rank at least two. By Propositions~\ref{propo:rank2admitall}, \ref{propo:rank3classification}, and Theorems~\ref{theor:rank4}, \ref{theor:rank5}, and \ref{th:main6}, one point of $\cG$ (which can be assumed to be $\md$) appears in one of Tables~\ref{tab:rank2}, \ref{tab:rank3},  \ref{tab:rank4}, \ref{tab:rank5}, and \ref{tab:rankn}. By Corollary~\ref{corol:finiteWeylclass}, $\cG$ has finitely many points. The diagrams in Table~\ref{tab:rank2} are known to have a finite arithmetic root system. Assume now that the rank of $\md$ is at least three. By Theorems~\ref{th:finiteCG_char} and \ref{th:affine_char}, it suffices to prove that $\cG$ admits an integral flat positive definite bilinear form (to prove that $\md$ has an arithmetic root system) or a positive semidefinite bilinear form on $\cZ^I\otimes_\Z \R$ with one-dimensional radical (and then $\md$ has an affine arithmetic root system).
  Now take the bilinear form attached to the Gram matrix which is displayed next to $\md$ in the table, and use Remark~\ref{rem:BX} to extend it to a flat section on $\cG$. If $\md$ is a simple chain (or it contains a subdiagram which is a simple chain), then (parts of) the calculation can be omitted due to Lemma~\ref{lem:simple_chain_BF}. Positive (semi)definiteness can be checked using standard tools of linear algebra; in particular, in case of affine diagrams, one can find easily the radical of the form. In special cases, Lemma~\ref{lem:symm_tridiag} can also be helpful.
\end{proof}

\section{On another definition of affineness and Cuntz's classification of rank 2 affine Nichols algebras}

Another definition of affineness was introduced in \cite{CMW19}, where roughly speaking, a rank $n$ Cartan graph $\cG$ is affine if the corresponding Tits arrangement is a half space. This is a nice generalization of Proposition~5.8, \cite{Kac90}. 
We can also consider this definition in the dual space. By viewing real roots as points in the real projective space $\mathbb{RP}^n$, this definition of affineness becomes equivalent to the following:
a rank $n$ Cartan graph $\cG$ is affine if and only if for all points $X$ of the Cartan graph the set of points $\R \alpha$, $\alpha \in \Delta^{X\ \mathrm{re}}$, has exactly one accumulation point in $\mathbb{RP}^n$. 
Under this definition, the classification of rank 2 affine Nichols algebras was obtained by Cuntz; see \cite{Cun18}.
Obviously if a Cartan graph $\cG$ is affine under Definition~\ref{def:affine}, then it is also affine under the definition discussed in this section. We study the inverse direction for the case of rank 2.

\begin{propo}\label{pro:rank2Cuntz}
 Let $\cG$ be a rank two Cartan graph with finitely many points. Assume that for all $X\in \cX$, $\Delta^{X\ \mathrm{re}}$ has exactly one accumulation point in $\mathbb{RP}^2$. Then $\cG$ is affine under Definition~\ref{def:affine}.
\end{propo}

\begin{proof}
 By the uniqueness of the accumulation point in $\Delta^{X\ \mathrm{re}}$, we are able to choose a flat section $\delta=(\delta^X)_{X\in \cX}$. Here for any $X\in \cX$, $\delta^X$ is the same as the accumulation point in $\Delta^{X\ \mathrm{re}}$ in $\mathbb{RP}^2$. Then we are going to prove that $\delta$ is clustering. 

Note that we attach to any semi-Cartan graph an exchange graph; see Definition~9.1.3, \cite{hs-book}.
 Since the rank of $\cG$ is two and its set $\cX$ of points is finite, the exchange graph of $\cG$ is either a path or a circle.
 Assume that the exchange graph is a path, and $X$ is a point with $r_1(X)=X$. Then $\mathrm{Aut}_{\cW(\cG)}(X)$ is generated by $s_1^X$ and $\id_X (s_1s_2)^k$ for some $k\in \mathbb{N}_0$. By the flatness of $\delta$, for all $w\in \mathrm{Aut}_{\cW(\cG)}(X)$, we have $w(\delta^X)=\delta^X$. By Remark~\ref{remark:deltanotreal}, $\delta^X$ is not a simple root, and hence $\{\alpha_1,\delta^X\}$ is a basis of $\mathbb{Z}^2\otimes_{\mathbb{Z}} \mathbb{R}$. Moreover, 
$(s_1s_2)^k(\delta^X)=\delta^X$ and $(s_1s_2)^k(\alpha_1)\in \alpha_1+\R \delta^X$. Then by Proposition~\ref{pro:clustcrit}, $\delta$ is clustering.

If the exchange graph of $\cG$ is a circle, then $\mathrm{Aut}_{\cW(\cG)}(X)$ is generated by $(s_1s_2)^{k'}$ for some $k'\ge 2$. Then similarly $\delta$ is also clustering.
\end{proof}

\begin{corol}
  Each Dynkin diagram of the classification in \cite{Cun18} has an affine arithmetic root system.  
\end{corol}

\begin{proof}
 By Corollary~\ref{corol:finiteWeylclass} and Proposition~\ref{pro:rank2Cuntz}.
\end{proof}

\subsection*{AI disclosure}
For the preprint we used the free AI's DeepSeek V4.1 Flash and Claude Sonnet 5.5 to improve the presentations of the tables, Dynkin diagrams, and some matrices.

\bibliographystyle{amsalpha}
\bibliography{affine}

\end{document}